\documentclass[preprint,12pt,a4paper]{elsarticle}
\usepackage[top=0.8in, bottom=0.8in,left=0.5in, right=0.5in]{geometry}
\usepackage{indentfirst}
\usepackage{array}
\usepackage{caption}
\usepackage{adjustbox}
\usepackage{booktabs}
\usepackage{makecell}
\usepackage{float}
\usepackage{subcaption}
\usepackage{amssymb}
\usepackage{amsmath}
\usepackage{amsthm}
\usepackage{algorithm}
\usepackage{algorithmic}
\usepackage{hyperref}
\usepackage{lineno}
\usepackage{xcolor}
\usepackage{subeqnarray}
\usepackage{cases,comment}
\usepackage{exscale,relsize}
\usepackage{mathrsfs}
\usepackage{etoolbox}

\graphicspath{{figures/}}

\def\p{\partial}
\def\q{\quad}  
\def\O{\Omega}
\def\G{\Gamma}
\def\div{\nabla\cdot\,}
\def\grad{\nabla\,}

\def\bxi{{\boldsymbol{\xi}}}
\def\eps{\varepsilon}

\def\mbc{\mathbf{c}}
\def\mbu{\mathbf{u}}

\def\bbZ{\mathbb{Z}}
\def\bnu{\boldsymbol{\nu}}

\def\beq{\begin{eqnarray}}    \def\eeq{\end{eqnarray}}
\def\bes{\begin{eqnarray*}}   \def\ees{\end{eqnarray*}}
\def\bse{\begin{subeqnarray}}    \def\ese{\end{subeqnarray}}
\def\bss{\begin{subeqnarray*}}   \def\ess{\end{subeqnarray*}}

\makeatletter
\def\thm@space@setup{
  \thm@preskip=\parskip
  \thm@postskip=\parskip
}
\makeatother

\newtheorem{remark}{Remark}[section]

\newtheorem{theorem}{Theorem}[section]
\newtheorem{step}{Step}
\numberwithin{equation}{section}
\DeclareCaptionLabelFormat{mylabel}{Fig.~#2}
\makeatletter
\def\ps@pprintTitle{%
  \let\@oddhead\@empty
  \let\@evenhead\@empty
  \let\@oddfoot\@empty
  \let\@evenfoot\@empty
}
\makeatother

\title{Structure-preserving scheme of a multi-component electro-hydro-thermodynamic model: energy stability, mass conservation, and hyperplane-link preservation\tnoteref{tn1}}
\tnotetext[tn1]{This work is supported by the Tianyuan Fund for Mathematics of NSFC (Grant No. 12326102), NSFC (Grant No. 12471392), the Fundamental
Research Funds for the Central Universities ( Nos. 2025CDJ-IAISYB-009, 2025CDJZKPT-09) and the Natural Science Foundation of Chongqing (Grant No. 2024NSCQ-MSX0221).}

\author[1]{Haiyan Su}
\ead{shymath@126.com}
\author[2,3]{Kun Wang\corref{cor1}}
\ead{kunwang@cqu.edu.cn}
\author[1]{Qihao You}
\ead{youqh215@163.com}
\cortext[cor1]{Corresponding author.}

\address[1]{College of Mathematics and System Sciences, Xinjiang University, Urumqi 830046, P.R. China}
\address[2]{College of Mathematics and Statistics, Chongqing University, Chongqing 401331, P.R. China}
\address[3]{Key Laboratory of Nonlinear Analysis and its Applications (Chongqing University), Ministry of Education, Chongqing 401331, P.R. China}

\begin{document}

\begin{frontmatter}

\begin{abstract}
We develop a first-order, linear, block-decoupled time discretization for the multi-component electro-hydro-thermodynamic (EHTD) model of leaky dielectric fluids. The scheme combines stabilized phase-field and charge-transport updates with pressure correction for the incompressible flow. It preserves each component mass and the pointwise hyperplane-link constraint at the time-discrete level, without a time-step restriction. Under equal component permittivities, homogeneous electric-potential boundary data, nonnegative conductivity, and a suitable stabilization bound based on the bulk-energy curvature along the numerical trajectory, we establish a modified discrete energy dissipation inequality for arbitrary time-step sizes for which these hypotheses hold. The inequality retains nonnegative temporal-increment and force-splitting terms. Two- and three-dimensional finite-element experiments illustrate the proposed scheme. The source code for the numerical examples in this paper is available at the following URL:
\url{https://github.com/Provence-qh/semi/tree/master/SEMI}.
\end{abstract}


\end{frontmatter}

\section{Introduction}

Electrohydrodynamics (EHD) is concerned with the interaction mechanisms between electric fields and fluid motion, and constitutes a fundamental theoretical framework for fluid manipulation in microfluidics, lab-on-a-chip devices, and electrochemical systems~\cite{Bazant2015, Yuan2010, Mani2020}.
From a physical standpoint, the electric field acts upon charges within the fluid via the Coulomb force, thereby driving the fluid motion; conversely, the fluid motion redistributes the charge and modifies the electric field, resulting in a strongly nonlinear coupling~\cite{R.CHICON1997}.
This mechanism involves factors including electrical conductivity, charge transport, and interfacial polarization, which give rise to a wide range of phenomena, such as electroosmosis~\cite{Boyko2020}, electrophoresis~\cite{Ghosal}, electric-field-induced instabilities~\cite{Papageorgiou2019, Wang2021}, and electrothermal flows~\cite{ACastellanos2003, Antonio2010}.
The Taylor--Melcher leaky-dielectric theory~\cite{taylor1966studies,melcher1969electrohydrodynamics} provides a classical description of electric stresses and interfacial circulation in droplets. In the small-deformation regime, the equilibrium shape depends on the ratios of permittivity, conductivity and viscosity. More general numerical descriptions are needed to investigate large interfacial deformations, breakup, coalescence and electrically driven pattern formation.

Single-fluid charge-transport EHD models couple incompressible flow, electrostatics and a charge-balance equation, with constitutive relations for the electric current~\cite{stratton2007electromagnetic,saville1997electrohydrodynamics}. Different models may include Ohmic conduction, charge diffusion and variable density. Wang, Liu, and Zheng~\cite{wang2024decoupled} devised first- and second-order linear, decoupled, unconditionally energy-stable least-squares finite-element schemes with positivity preservation of the fluid density. He and Chen~\cite{he2023decoupled} used auxiliary variables and splitting to construct linear, decoupled finite-element schemes with solvability and energy-stability results. He, Chen, and Chen~\cite{he2023stability} studied first- and second-order SAV time discretizations, and established density bounds and optimal temporal error estimates for their first-order scheme in two dimensions. Pan et al.~\cite{pan2023linear} constructed a second-order linear, unconditionally energy-stable scheme for variable density and conductivity, while Zhu et al.~\cite{zhu2024decoupled} developed a second-order decoupled energy-stable method with variable conductivity. For a three-dimensional EHD system with charge diffusion, Zhang, Zhang, and Huangfu~\cite{zhang2025convergence} analyzed a fully discrete semi-implicit finite-element scheme, proving unique solvability, charge conservation, energy dissipation and convergence to a weak solution. These results concern charge and fluid variables, rather than a collection of constrained phase-field variables.

For two-phase EHD flows, interface-capturing methods include volume-of-fluid formulations~\cite{tomar2007two,zu2009numerical}, the conservative level-set approach~\cite{lin2013two}, and diffuse-interface phase-field models. Lin, Skjetne, and Carlson~\cite{lin2012phase} proposed a two-phase phase-field model for electrically driven flows. Yang, Li, and Ding~\cite{yang20133d} implemented a three-dimensional phase-field model using explicit finite differences, and Tian et al.~\cite{tian2013numerical} applied a phase-field formulation of dielectrophoresis to micro- and nanopatterning. Diffuse-interface simulations have also been used for EHD jet printing~\cite{wang2022phase}. Liu, Chai, and Shi~\cite{liu2019phase} developed a lattice-Boltzmann method based on Allen--Cahn, Poisson and Navier--Stokes equations for two-phase EHD; Chai and Shi~\cite{chai2007simulation} considered the different problem of electro-osmotic transport in a microchannel. Nochetto, Salgado, and Walker~\cite{nochetto2014diffuse} studied a two-phase electrowetting model with charge transport, electrostatics and moving contact lines, deriving energy estimates and investigating numerical discretizations.

Multi-component phase-field hydrodynamics in the absence of electrical coupling provides another important numerical foundation. Boyer and Minjeaud~\cite{M2AN_2011__45_4_697_0} investigated energy-dissipating time discretizations for a ternary Cahn--Hilliard model, including existence and convergence analysis. Minjeaud~\cite{Minjeaud} constructed an unconditionally stable scheme separating the Cahn--Hilliard and Navier--Stokes subproblems, proved existence of discrete solutions and studied convergence for equal phase densities. Yang~\cite{yang2021efficient} combined stabilization, invariant energy quadratization and projection to obtain a linear second-order energy-stable scheme. Yang, Wang, Tan, and Kim~\cite{yang2023efficientIMEX} developed IMEX strategies with energy relaxation and separate linear elliptic solves. More recently, Yang, Han, Liu, and Zuo~\cite{Junxiang2024} investigated a second-order energy-stable method for ternary incompressible flows. These studies address constrained multi-component phase fields and hydrodynamic interactions, but not the additional Ohmic charge-transport and electrostatic coupling considered here.

Zhang, Wang, and Nestler~\cite{zhang2024multi} derived a thermodynamically consistent multi-component EHTD model encompassing leaky and perfect dielectrics. The free-energy formulation incorporates electrical terms into the chemical potentials and momentum balance, and their study includes ternary droplet coalescence and phase separation. Related work investigates field-induced phase separation and dielectric breakdown~\cite{zhang2024electric}, interfacial adsorption and depletion~\cite{zhang2024wetting}, charge regulation in surfactant-stabilized films~\cite{dimitrova2025charge}, suppression of oil-film splitting in electrowetting displays~\cite{wang2025polarity}, electromagnetic-field/mass-transport coupling~\cite{wang2024coupling}, and electrically assisted phase separation in microchannels~\cite{wang2025high}. Cai et al.~\cite{cai2024chemo} formulated chemo-elasto-electro free energies for nonuniform systems, while Zhao et al.~\cite{zhao2025simulating} employed a hybrid pseudopotential lattice-Boltzmann and finite-difference formulation for multi-component multiphase EHD flows. These works have different physical and numerical objectives and are not all direct extensions of the model in~\cite{zhang2024multi}.

The focus of the present work is the time discretization of the established EHTD model. In this model, the electric energy enters the chemical potentials through the composition-dependent permittivity, whereas the charge flux and Coulomb force couple the electric and fluid variables. The phase fields must additionally satisfy component-wise mass conservation and the pointwise constraint $\sum_{i=1}^N c_i=1$. Thus, independently lagging all couplings to obtain linear algebraic subproblems can destroy the cancellations underlying the continuous energy law, and conservation of the sum of the component masses alone does not ensure the pointwise constraint. The numerical challenge is to separate the physical subproblems while retaining these cancellations and constraints at the discrete level.

To address this challenge, we reformulate the conservative phase-field convection using the initial mean component fractions, together with a corresponding pressure redefinition. We combine this formulation with a weighted chemical-potential relation, a semi-implicit stabilization of the bulk energy, and force-based stabilizing fluxes in the phase-field and charge equations. The resulting first-order scheme separates the phase-field, electric, intermediate-velocity and pressure-correction stages without introducing auxiliary energy variables. The $N$ phase-field--chemical-potential pairs remain coupled within their own stage; this stage may equivalently be described using $N-1$ pairs. The mass conservation and pointwise hyperplane-link properties are established directly for the time-discrete equations. Under the additional equal-permittivity, homogeneous electrical boundary and coefficient hypotheses, together with an upper bound on the bulk-energy curvature, we derive a modified energy inequality retaining the nonnegative phase-field and electric-potential gradient increments and the force-splitting residuals. The theoretical results concern time discretization, whereas the finite-element implementation is used for numerical illustration.

The remainder of this paper is organized as follows. Section~\ref{section2} is devoted to the formulation of the multi-component EHTD model and the derivation of its energy dissipation law.
In Section~\ref{section3}, we elaborate on the construction of the proposed numerical scheme and provide a detailed account of its algorithmic implementation.
Section~\ref{section4} presents a series of numerical experiments, encompassing both two- and three-dimensional test cases, which illustrate the computational behavior of the implementation.
Finally, we summarize the main contributions and draw conclusions in Section~\ref{section5}.

 \section{Multi-component EHTD model}
   \label{section2}
\begin{figure}[htbp]
        \centering
        \includegraphics[width=0.42\textwidth]{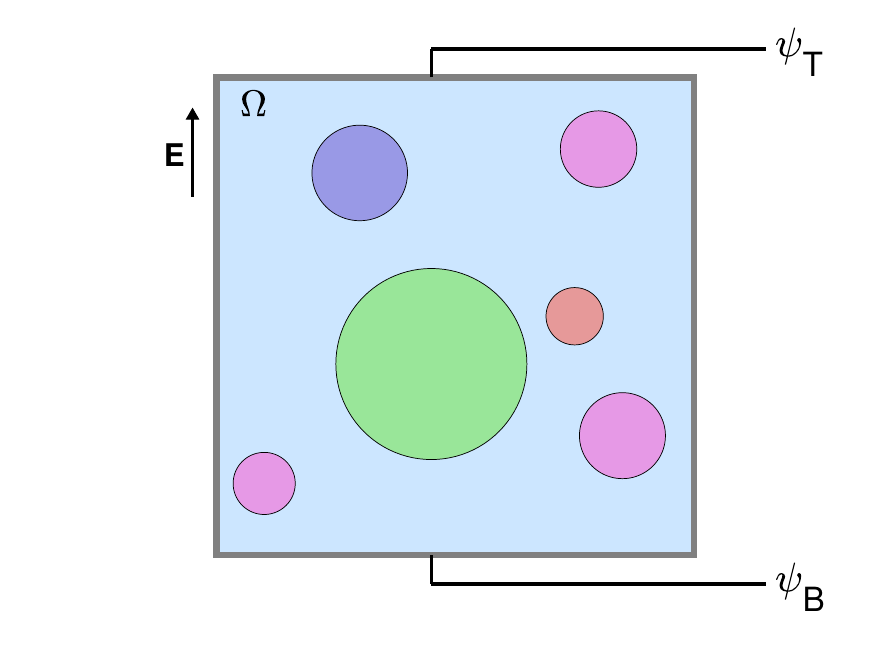}
        \caption{The schematic diagram of multi-component fluid system in the inner domain $ \O$ of electric field $\mathbf{E}$.}
        \label{figure1}
    \end{figure}

   Let $\O\subset\mathbb{R}^d$ ($d=2,3$) be a bounded domain with a sufficiently smooth boundary $\partial\O=\Gamma_N\cup\Gamma_D$, where $\Gamma_D=\Gamma_T\cup\Gamma_B$ as depicted in Fig.~\ref{figure1}.
    The domain is subject to an electric field $\mathbf{E}$, with the electric potential taking the values $\psi_T$ and $\psi_B$ on the top and bottom boundaries, respectively.
    Let the phase-field variable $c_i$ $(i=1,2,\ldots,N)$ denote the volume fraction of the $i$-th species in the multi-component mixture, which serves as the order parameter. Defined for $\mathbf{x}\in\O$ and $t\in(0,T]$, the phase-field variable takes the following limiting values in pure-phase regions
\begin{equation}
    c_{i}(\mathbf{x},t)=
    \begin{cases}
    1&\text{in the pure $i$-th phase,}\\
    0&\text{in any other pure phase.}
    \end{cases}
    \label{2.1}
\end{equation}
   The transition between pure phases is regularized by a diffuse interface layer of characteristic thickness $\epsilon$.
    Assuming volume additivity, the component volume fractions $\mbc=(c_1,c_2,\ldots,c_N)^\top$ satisfy the hyperplane-link constraint:
    \begin{equation}       \label{2.2}
        c_1(\mathbf{x},t)+c_2(\mathbf{x},t)+c_3(\mathbf{x},t)+\cdots+c_N(\mathbf{x},t)=1.
     \end{equation}

  The chemical free energy of the mixture within $\O$ is characterized by the functional $E_c$, which is defined as the summation of the bulk free energy density and an interfacial contribution accounting for gradient effects \cite{M2AN_2011__45_4_697_0}:
      \begin{equation}
        E_c=
         {\frac{1}{We}\int_{\O}\left[\frac{1}{\epsilon}F(\mbc)+ \frac{\epsilon}{2} \sum_{i=1}^{N}\kappa_i\left|\nabla c_{i}\right|^{2}\right]\mathrm{d}\mathbf{x}},
        \label{2.3}
    \end{equation}
    where the bulk free energy density $F(\mbc)$ is given by
    $F(\mbc)=\frac{1}{4}\sum\limits_{i=1}^{N}\kappa_i c^{2}_{i}\left(1-c_i\right)^{2}$ and $\kappa_i>0$ is the interfacial-energy coefficient for component $i$~\cite{yang2021efficient}.

 The kinetic energy $E_{\mbu}$  is given by the macroscopic flow velocity $\mbu$ as follows:
    \begin{equation}
        E_{\mbu}=
            \frac12 \int_{\O}  |\mbu|^2\,\mathrm{d}\mathbf{x}.
        \label{2.4}
    \end{equation}

The electrostatic energy functional $E_{\psi}$ of the system, associated with the electric field $\mathbf{E}$, is given by
\begin{equation*}
    E_{\psi}=
    \frac{Ca_E}{We}\int_{\O} \left[-\frac{1 }{2}|\sqrt{\eps(\mbc)}\nabla \psi |^2+\rho_e \psi \right]\mathrm{d}\mathbf{x},
\end{equation*}
 where $\psi$ and $\rho_e$ denote the electric potential and free-charge density, respectively, $\mathbf E=-\nabla\psi$, and $\eps(\mbc)=\sum_{i=1}^N\eps_i c_i$ is the material permittivity. By Gauss's law,
$\rho_e+\nabla\cdot(\eps(\mbc)\nabla\psi)=0$, and integration by parts, if
$\psi=0$ on $\Gamma_D$ and $\partial_{\nu}\psi=0$ on $\Gamma_N$, then the boundary term vanishes and
\begin{align}    \label{2.5}
 E_{\psi}=\frac{Ca_E}{We}\int_\Omega\left[-\frac12\eps(\mbc)|\nabla\psi|^2+\rho_e\psi\right]\,d\mathbf{x}
=\frac{Ca_E}{2We}\int_\Omega\eps(\mbc)|\nabla\psi|^2\,d\mathbf{x}.
\end{align}
For nonzero prescribed Dirichlet data, an electrical boundary-work contribution must be retained; the energy law below is therefore stated for homogeneous electric-potential boundary data.

 The total energy of the system is characterized by the functional $E$, which is composed of the chemical free energy $E_c$, the macroscopic kinetic energy $E_{\mbu}$, and the electric energy $E_{\psi}$ \cite{zhang2024multi}:
\begin{eqnarray*}
E = E_c + E_{\mbu}+ E_{\psi}.
\end{eqnarray*}
By taking the variation of these functionals, the multi-component Cahn-Hilliard-Navier-Stokes-Gauss (CHNSG) EHTD model~\cite{zhang2024multi} for the leaky dielectric materials fulfills
component transport, the definition of the chemical potentials $\mu_i$, momentum balance, incompressibility, Gauss's law, and charge transport, respectively:
    \begin{subeqnarray}
      \frac{\p c_{i}}{\p t} + \nabla\cdot(\mbu c_{i}) - \nabla \cdot
      (  \mathcal{M}_{i} \nabla \mu_{i}) &=&\div \bxi_{c_i},\,i=1,\cdots,N, \slabel{2.7} \\
         \frac{1}{\epsilon}\frac{\p F(\mbc)}{\p c_{i}} - \kappa_i \epsilon \Delta c_{i} +\beta_{L} - \frac{Ca_E}{2} \frac{\p \eps(\mbc)}{\p c_{i}} \left| \nabla \psi \right|^{2} &=&\mu_{i},\,i=1,\cdots,N,\slabel{2.8} \\
      \frac{\p \mbu}{\p t} + (\mbu \cdot \nabla) \mbu - \frac1{Re}{\nabla \cdot (\eta D(\mbu))}  +\frac1{We}{\nabla p} && \nonumber \\
      +  {\frac1{We}\sum_{i=1}^{N} c_{i} \nabla \mu_{i} + \frac{Ca_E}{We} \rho_{e} \nabla \psi} &=&\mathbf{0}, \slabel{2.11}  \\
   \nabla \cdot \mbu &=& 0, \slabel{2.12}\\
      \rho_{e}+  \nabla \cdot (\eps(\mbc) \nabla \psi) &=&0, \slabel{2.10} \\
        \frac{\p \rho_{e}}{\p t} +  \nabla \cdot (\mbu\rho_{e}) - \nabla \cdot \left( \sigma(\mbc) \nabla \psi \right) &=&0. \slabel{2.9}
 \end{subeqnarray}
  Here $D(\mbu)=\frac{1}{2} (\nabla\mbu+(\nabla\mbu)^{\top})$ denotes the rate-of-deformation tensor, and $\boldsymbol{\xi}_{c_i}$ represents the stochastic noise term as formulated in the classical work of Hohenberg and Halperin \cite{hohenberg1977theory}.
The scalar mobility coefficient is defined as $\mathcal{M}_i=\mathcal{M}_0/\kappa_i$, with $\mathcal{M}_0$ being the mobility; $We$, $Re$, $\eta$, and $Ca_E$ correspond to the Weber number, Reynolds number, fluid viscosity, and electro-capillary number, respectively.
  The material conductivity is given by $\sigma(\mbc)=\sum_{i=1}^{N}\sigma_i c_i$, where $\sigma_i$ denotes the conductivity of the $i$-th component. Finally, the Lagrange multiplier $\beta_L$, introduced to enforce the hyperplane link condition \eqref{2.2}, is expressed as
\begin{equation}
    \beta_{L}=-\frac{1}{\kappa_T}\sum_{i=1}^{N}\left(\frac{f_i}{\kappa_i \epsilon}-\frac{Ca_E}{2\kappa_i} \frac{\partial \eps(\mbc)}{\partial c_i}|\nabla \psi|^2\right),\qquad f_i=\frac{\partial F(\mbc)}{\partial c_{i}},\qquad \kappa_T=\sum_{i=1}^{N} \frac{1}{\kappa_i}.
    \label{2.13}
\end{equation}

To complete the system, we need to impose the boundary and initial conditions.
We impose homogeneous Neumann conditions on the phase fields and chemical potentials and the no-slip condition on the velocity:
    \begin{equation}
        \frac{\p c_i}{\p \bnu}=0,~
        \frac{\p \mu_i}{\p \bnu}=0,~
        \mbu|_{\p\O}=\mathbf{0},\q {\partial\Omega}\times (0,T],
        \label{2.14}
      \end{equation}
    where $\bnu$ is the outward unit normal vector.
For the electric potential $\psi,$ the mixed boundary conditions are imposed:
$\psi$ fulfills the nonhomogeneous  Dirichlet boundary conditions
on the top and bottom boundaries $\G_D=\G_T\cup\G_B:$
    \begin{equation}
        \psi=\psi_B, \quad \G_B\times (0,T]; \q  \psi=\psi_T, \quad  \G_T\times (0,T],
        \label{2.15}
      \end{equation}
for some constant $\psi_B$ and $\psi_T,$
while it satisfies the no-flux boundary condition on the side boundaries
$\G_N$:
    \begin{equation}
        {\frac{\p \psi}{\p \bnu}=0}, \, \G_N\times (0,T].
        \label{2.16}
    \end{equation}
Finally, the initial conditions are prescribed as follows:
    \begin{equation}
        \begin{cases}
c_i(\cdot,0)=c_i^0\ge 0,\quad \sum_{i=1}^N c_i^0=1;
      \qquad \psi(\cdot,0)=\psi^0,\quad \mbu(\cdot,0)=\mbu^0,\qquad\\
      \rho_{e}(\cdot,0)=\rho_{e}^0\in L^2(\Omega),\quad
      \rho_e^0+\nabla\cdot(\eps(\mbc^0)\nabla\psi^0)=0.
      \end{cases}
        \label{2.17}
    \end{equation}
  The initial potential satisfies the boundary conditions \eqref{2.15}--\eqref{2.16}, and the initial velocity is divergence-free and satisfies the velocity boundary condition.

  The conservative form $\nabla\cdot(\mbu c_i)$ is used in \eqref{2.7}.
    However, the discrete velocity approximation for convection terms may fail to preserve a divergence-free velocity field~\cite{shen2015decoupled,yu2017numerical}.
    To address this issue, we reformulate the system \eqref{2.7}--\eqref{2.12} into an equivalent form.

\begin{subeqnarray}        \label{model2}
  \frac{\p c_{i}}{\p t} + \nabla\cdot(\mbu(c_{i}-\alpha _i)) - \nabla \cdot (\mathcal{M}_{i} \nabla \mu_{i}) &=&\nabla \cdot \bxi_{c_i},\,i=1,\cdots,N, \slabel{2.18} \\
  \frac{1}{\epsilon}\frac{\p F(\mbc)}{\p c_{i}} - \kappa_i \epsilon \Delta c_{i} +\beta_{L} - \frac{Ca_E}{2} \frac{\p \eps(\mbc)}{\p c_{i}} \left| \nabla \psi \right|^{2} &=&\mu_{i},\,i=1,\cdots,N, \slabel{2.19} \\
  \frac{\p \mbu}{\p t} + (\mbu \cdot \nabla) \mbu - \frac1{Re}{\nabla \cdot (\eta D(\mbu))}  +\frac1{We}{\nabla p} && \slabel{2.22} \\
  + \frac1{We}\sum_{i=1}^{N} {(c_{i}-\alpha _i) \nabla \mu_{i}} + \frac{Ca_E}{We} {\rho_{e} \nabla \psi} &=&\mathbf{0},  \nonumber  \\
  \nabla \cdot \mbu &=& 0, \slabel{2.23}\\
  \rho_{e}+  \nabla \cdot (\eps(\mbc) \nabla \psi) &=&0, \slabel{2.21} \\
  \frac{\p \rho_{e}}{\p t} +  \nabla \cdot (\mbu\rho_{e}) - \nabla \cdot \left( \sigma(\mbc) \nabla \psi \right) &=&0. \slabel{2.20}
\end{subeqnarray}
Here, $ \alpha_i=\frac{1}{|\O|}\int_{\O}c_i^0 ~\mathrm{d}\mathbf{x}$. Since $\sum\limits_{i=1}^{N}c_i^0=1$, one has
$\sum\limits_{i=1}^{N}\alpha_i=1$.
 In the momentum equation in \eqref{model2}, the pressure is understood as the redefined variable
$p^\sharp=p+\sum_{i=1}^N\alpha_i\mu_i$ (and is denoted again by $p$ for simplicity). Indeed,
$\sum_i c_i\nabla\mu_i=\sum_i(c_i-\alpha_i)\nabla\mu_i+
\nabla(\sum_i\alpha_i\mu_i)$, so this change only absorbs a gradient into the pressure.

    \begin{remark}\label{rem:convective_terms}
     The formulation in \eqref{model2}, combined with the hyperplane-link condition, gives $\sum_{i=1}^N \nabla\cdot(\mbu(c_i-\alpha_i))=0$, independently of the divergence of $\mbu$. This cancellation is useful in numerical approximations; its fully discrete counterpart requires compatible discrete operators.
    \end{remark}

    \begin{remark}\label{remark2.2}
Under the hyperplane constraint and the prescribed mobility relation, the system \eqref{2.18}--\eqref{2.19} with $N$ pairs $(c_i,\mu_i)$ is equivalent to the following system with $N-1$ pairs, provided the stochastic fluxes satisfy the compatibility condition stated below:
        \begin{equation}
            \begin{cases}
                \frac{\p c_{i}}{\p t} + \nabla\cdot(\mbu(c_{i}-\alpha _i)) - \nabla \cdot (\mathcal{M}_{i} \nabla \mu_{i} )= {\nabla\cdot\boldsymbol{\xi}_{c_i}},\quad i=1,\cdots,N-1, \\[7pt]
                \mu_{i} = \frac{1}{\epsilon}\frac{\p F(\mbc)}{\p c_{i}} - \kappa_i \epsilon \Delta c_{i} +\beta_{L} - \frac{Ca_E}{2} \frac{\p \eps}{\p c_{i}} \left| \nabla \psi \right|^{2},i=1,\cdots,N-1,
            \end{cases}
            \label{2.24}
        \end{equation}
        where $c_N$ and $\mu_N$ are given by the following explicit formula:
        \begin{equation}
            c_N= 1- \sum_{i=1}^{N-1} c_i, \q \frac{\mu_N}{\kappa_N}=- \sum_{i=1}^{N-1} \frac{\mu_i}{\kappa_i} .
            \label{2.25}
        \end{equation}
  \end{remark}

The reduction in Remark~\ref{remark2.2} requires $\sum_i\nabla\cdot\boldsymbol{\xi}_{c_i}=0$ if stochastic fluxes are retained; the analysis below assumes zero noise.

Throughout, $(\cdot,\cdot)$ denotes the $L^2(\Omega)$ inner product (with the Euclidean or Frobenius product for vector- or tensor-valued fields), and $\|\cdot\|$ is the associated norm.
The multi-component EHTD model~\eqref{model2} satisfies the following energy dissipation law.

\begin{theorem}\label{theorm2.1}
    Assume $\bxi_{c_i}=0$, $\psi_T=\psi_B=0$, $\partial_\nu\psi=0$ on $\Gamma_N$, $\kappa_i>0$, $\eps(\mbc)>0$, $\sigma(\mbc)\ge0$, $\mathcal M_i>0$, and constant $\eta>0$, $We>0$, $Re>0$, and $Ca_E\ge0$. For sufficiently smooth solutions satisfying the hyperplane constraint and the boundary conditions, the multi-component EHTD model~\eqref{model2} admits the energy law in the sense that
  \begin{equation*}
    \frac{d}{dt}E(\mbc,\mbu,\psi) =  - \frac{Ca_E}{We} \|\sqrt{\sigma(\mbc)} \nabla \psi\|^2
                    -\frac{1}{We} \sum_{i=1}^N   \mathcal{M}_{i}\|\grad \mu_i\|^2
                    - \frac{\eta}{Re} \|D(\mbu)\|^2,
  \end{equation*}
  where
\begin{equation}\label{eq:energy}
  E(\mbc,\mbu,\psi)=
  \sum_{i=1}^{N}\frac{\kappa_i \epsilon}{2 \, We} \|\nabla c_i\|^2
                    + \frac{1}{\epsilon\,We }  \int_{\O} F(\mbc)\,\mathrm{d}\mathbf{x}
                    + \frac{1}{2}  \|\mbu\|^2
                    + \frac{Ca_E}{2 \, We}  \|\sqrt{\eps(\mbc)} \nabla \psi\|^2
                    .
\end{equation}
\end{theorem}

\begin{proof}
First, taking the  inner product with $\mu_i$ in \eqref{2.18},
and summing from $i=1,\cdots,N,$ we get
\begin{equation}
  \sum_{i=1}^N \left(\frac{\p {c_i}}{\p t},{\mu _i}\right) - \sum_{i=1}^N(\mbu(c_{i}-\alpha _i),\nabla {\mu _i})
  + \sum_{i=1}^N  \mathcal{M}_{i}\|\grad \mu_i\|^2=0.
  \label{2.30}
\end{equation}
Next, taking the inner product with $\frac{\p {c_i}}{\p t}$ in \eqref{2.19},
and summing from $i=1,\cdots,N,$ we get
       \begin{equation}
        \begin{aligned}
        - \sum_{i=1}^N\left(\mu _i,\frac{\partial {c_i}}{\partial t}\right)
        =&
        - \frac{1}{\epsilon}\sum_{i=1}^N(\frac{\p F(\mbc)}{\p c_{i}},\frac{\partial {c_i}}{\partial t})
        - \sum_{i=1}^N\frac{\kappa_i \epsilon}{2}\frac{d}{dt}||\nabla c_i||^2
        + \frac{Ca_E}{2}\sum_{i=1}^N(\frac{\partial \varepsilon ({\boldsymbol{c}})}{\partial {c_i}}|\nabla \psi |^2,\frac{\partial c_i}{\partial t}),
           \end{aligned}
         \label{2.31}
       \end{equation}
where  $\sum\limits_{i=1}^{N}(\beta_L,\frac{\p c_i}{\p t})=(\beta_L,\frac{\p \sum_{i=1}^{N} c_i}{\p t})=(\beta_L,\frac{\p 1}{\p t})=0$.

      Taking the inner product with $\mbu$ in \eqref{2.22},
      considering \eqref{2.23}, and using $( (\mbu\cdot\nabla)\mbu,\mbu)=0$ and $(\nabla p,\mbu)=0$ from incompressibility and the no-slip boundary condition, we arrive at
       \begin{equation}
               \frac{1}{2}\frac{d}{dt}\|\mbu\|^2
                + \sum\limits_{i = 1}^N {\frac{1}{We}((c_{i}-\alpha _i)\nabla {\mu _i},{\mbu}) }
                +\frac{\eta }{{{\mathop{\rm Re}\nolimits} }}||D({\mbu})|{|^2}
                + \frac{Ca_E}{We}({\rho _e}\nabla \psi ,{\mbu})
                =0.
            \label{2.32}
        \end{equation}

  Taking the inner product with   $\psi$ of
  the partial time derivative of equation \eqref{2.21} , we get
  \begin{equation}            \label{2.28}
    \frac12 (\frac{\p \eps ({\mbc})}{\p t},{|\nabla \psi|^2})
    + \frac12\frac{d}{dt}||\sqrt {\eps (\mbc)} \nabla \psi |{|^2}
    - (\frac{\p {\rho _e}}{\p t},\psi )=0.
       \end{equation}
Also, taking the  inner product of  equation \eqref{2.20} by $\psi$, we obtain
       \begin{equation}            \label{2.29}
         (\frac{\p {\rho _e}}{\p t},\psi ) -(\mbu{\rho _e},\nabla \psi ) +
         \|\sqrt {\sigma (\mbc)} \nabla \psi \|^2=0.
       \end{equation}

       Then,
       $\frac1{We}(\eqref{2.30}   +  \eqref{2.31}) +  \eqref{2.32}  +  \frac{Ca_E}{We} (\eqref{2.28} + \eqref{2.29})$ will give
        \begin{equation}
            \begin{aligned}
                 \sum_{i=1}^{N}\frac{\kappa_i \epsilon} {2 \, We} \frac{d}{dt} \|\nabla c_i\|^2
                + \frac{1}{\epsilon\,We } \frac{d}{dt} \int_{\O} F(\mbc)\,\mathrm{d}\mathbf{x}
                + \frac{1}{2} \frac{d}{dt} \|\mbu\|^2
                + \frac{Ca_E}{2 \, We} \frac{d}{dt} \|\sqrt{\eps(\mbc)} \nabla \psi\|^2 &\\
                + \frac{Ca_E}{We} \|\sqrt{\sigma(\mbc)} \nabla \psi\|^2
                +\frac{1}{We} \sum_{i=1}^N   \mathcal{M}_{i}\|\grad \mu_i\|^2
                + \frac{\eta}{Re} \|D(\mbu)\|^2&=0.
            \end{aligned}
            \label{2.34}
        \end{equation}

%
      \end{proof}

    \section{Numerical scheme}
    \label{section3}

  This section presents a time-discrete scheme for the multi-component EHTD model. The component equations are coupled within Step~1, whereas the phase-field, electric, and hydrodynamic subproblems are separated into distinct computational stages. We establish component-wise mass conservation and hyperplane-link preservation at the time-discrete level, and prove a discrete energy estimate under the additional assumptions of Theorem~3.3.

For $M\in\bbZ_+$, let $\Delta t=T/M$ be the time-step size and
$t_n=n\Delta t$, $n=0,\ldots,M$. Given the initial data
$c_i^0$, $\mbu^0$, $\psi^0$, $\rho_e^0$, and an initial pressure $p^0$ with square-integrable gradient, we compute
$c_i^{n+1}$, $\mbu^{n+1}$, $\psi^{n+1}$, $\rho_e^{n+1}$, and $p^{n+1}$
through the following semi-implicit stabilization steps~\cite{shen2010numerical,shen2010energy,Minjeaud}:

\begin{step}
          For $i=1,\cdots,N$,  find $(c_i^{n+1}, \,\mu_i^{n+1})$ by solving
            \begin{equation}
            \begin{array}{l}
                \left\{ \begin{array}{l}
                \frac{c_i^{n + 1} - c_i^n}{\Delta t} + \nabla  \cdot \left((c_i^n - {\alpha _i}){{\mbu}^n}\right) - \Delta t\frac{1}{We}\nabla  \cdot \left[(c_i^n - {\alpha _i})(\sum\limits_{j = 1}^N {(c_j^n - {\alpha _j})\nabla \mu_j^{n + 1}} )\right] \\
                \quad\qquad  - \nabla \cdot(\mathcal{M}_{i}  \nabla \mu_{i}^{n+1})=\div \bxi_{c_i}^{n+1},\\[6pt]
                \mu _i^{n + 1} = \frac{1}{\epsilon}\frac{\p F({\mbc^n})}{\p {c_i}} + \frac{S}{\epsilon}\kappa_i(c_i^{n + 1} - c_i^n) - \kappa_i \epsilon \Delta c_i^{n + 1} + \beta _L^n
                - \frac{Ca_E}{2}\frac{\p \eps ({\mbc}^{n+ 1})}{\p {c_i}}{|\nabla {\psi ^n}|^2},\\[6pt]
                \frac{\p {c_i}^{n + 1}}{\p \bnu}{|_{\p \O }} = 0,\, \frac{\p \mu _i^{n + 1}}{\p \bnu}{|_{\p \O }} = 0;
                \end{array} \right.
            \end{array}
            \label{3.1}
            \end{equation}
            \label{step1}
    \end{step}

    \begin{step}
        Find $(\psi^{n+1}, \,\rho_e^{n+1})$ by solving
        \begin{equation}
            \left\{ \begin{array}{l}
            {\rho _e}^{n + 1}+ \nabla  \cdot (\eps ({{\mbc}^{n + 1}})\nabla {\psi ^{n + 1}}) = 0,\\[6pt]
            \frac{{\rho _e}^{n + 1} - {\rho _e}^n}{\Delta t} + \nabla  \cdot ({{\mbu}^n}{\rho _e}^n) - \Delta t\frac{Ca_E}{We}\nabla  \cdot ({({\rho _e}^n)^2}\nabla {\psi ^{n + 1}}) - \nabla  \cdot \left( {\sigma ({{\mbc}^n})\nabla {\psi ^{n + 1}}} \right)=0,\\[6pt]
            {\frac{\p {\psi ^{n + 1}}}{\p \bnu}{|_{\G_N}} = 0,\, \psi^{n+1}|_{\G_D} = \psi_D};
            \end{array} \right.
        \label{3.2}
        \end{equation}
        \label{step2}
    \end{step}

    \begin{step}
        Find $\tilde{\mbu}^{n+1}$  by solving
        \begin{equation}
       	\left\{
       	\begin{array}{l}
       		\displaystyle \frac{\tilde{\mbu}^{n + 1} - \mbu^n}{\Delta t}
       		+ (\mbu^n \cdot \nabla) \tilde{\mbu}^{n + 1}
       		+ \frac{1}{We} \sum_{i = 1}^N (c_i^n - \alpha_i) \nabla \mu_i^{n + 1} \\
       		\quad\qquad\qquad \displaystyle  + \frac{1}{We} \nabla p^n
       		+ \frac{Ca_E }{We} \rho_e^n \nabla \psi^{n + 1}
       		- \frac{\eta}{Re} \nabla \cdot ( D(\tilde{\mbu}^{n + 1}) ) = \mathbf{0}, \\
       		\tilde{\mbu}^{n + 1}|_{\p \O} = \mathbf{0};
       	\end{array}
       	\right.
       	\label{3.3}
       \end{equation}
    \end{step}

    \begin{step}
        Find $(\mbu^{n + 1}, \, p^{n + 1})$ by solving
        \begin{equation}
            \left\{ \begin{array}{l}
            \frac{{{\mbu}^{n + 1}} - {{\tilde {\mbu}}^{n + 1}}}{\Delta t} + \frac{1}{We}(\nabla {p^{n + 1}} - \nabla {p^n}) = \mathbf{0},\\[7pt]
            \nabla  \cdot {{\mbu}^{n + 1}} = 0,\\[7pt]
            {{\mbu}^{n + 1}} \cdot \bnu{|_{\p \O }} = 0,
            \end{array} \right.
        \label{3.4}
        \end{equation}
    \end{step}
Here $S>0$ is the stabilization parameter, $\beta_L^n$ is defined by \eqref{2.13} at $(\mbc^n,\psi^n)$, and $\psi_D$ equals $\psi_B$ on $\Gamma_B$ and $\psi_T$ on $\Gamma_T$.

    \begin{remark}
      We employ a first-order pressure-correction scheme for the Navier-Stokes equations,
       in which $\tilde{\mbu}^{n+1}$ denotes the intermediate velocity satisfying the Dirichlet boundary conditions, while {$\mbu^{n+1}$ is divergence-free and has zero normal trace. The pressure is fixed up to a constant, for instance by imposing zero mean.}
             The pressure is solved by substituting $\nabla \cdot \mbu^{n+1}=0$ into~\eqref{3.4}, resulting in
        \begin{equation}
            \begin{cases}
            - \Delta {p^{n + 1}} =  - \frac{We}{\Delta t}{\nabla \cdot \tilde {\mbu}^{n + 1}} - \Delta {p^n},\\[6pt]
            \frac{\p (p^{n+1}-p^{n}) }{\p \bnu}{|_{\p \O }} = 0.
            \end{cases}
            \label{3.5}
        \end{equation}
        Once the pressure is known, the velocity field $\mbu^{n + 1}$ is obtained by
        \begin{equation}
            {{\mbu}^{n + 1}} = {\tilde {\mbu}^{n + 1}} - \frac{\Delta t}{We}(\nabla {p^{n + 1}} - \nabla {p^n}).
            \label{3.6}
        \end{equation}
    \end{remark}

    \begin{remark}
    In Step~\ref{step1}, the stabilizing term $\frac{S\kappa_i}{\epsilon}(c_i^{n+1}-c_i^n)$ is added to the chemical-potential equation, and
        $-\frac{\Delta t}{We}\nabla\cdot\left[(c_i^n-\alpha_i)\sum_{j=1}^{N}(c_j^n-\alpha_j)\nabla\mu_j^{n+1}\right]$
        stabilizes the explicitly treated convection $\nabla\cdot[(c_i^n-\alpha_i)\mbu^n]$.
        Similarly, in Step~\ref{step2}, the term $-\frac{\Delta t Ca_E}{We}\nabla\cdot[(\rho_e^n)^2\nabla\psi^{n+1}]$ stabilizes the explicit charge convection $\nabla\cdot(\mbu^n\rho_e^n)$.
    \end{remark}

    \begin{remark}
 For the energy estimate in Theorem~3.3, assume $\eps_i=\eps_*>0$ for all components. On the constraint hyperplane $\sum_i c_i=1$, this gives $\eps(\mbc)=\eps_*$. Although the derivative of the ambient linear interpolation is $\partial\eps/\partial c_i=\eps_*$, the electric contribution in the chemical-potential equations is common to all components and cancels in the summed energy test because $\sum_i(c_i^{n+1}-c_i^n)=0$.
\end{remark}


\begin{theorem}
Assume that $\boldsymbol{\xi}_{c_i}^{n+1}=0$ for all $i$ and that $\mbu^0\cdot\bnu=0$ on $\partial\Omega$.
Then any sufficiently regular solution of the proposed semi-implicit stabilization scheme conserves the mass of each individual component $c_i$ in the sense that
\begin{equation}
\int_{\Omega} c_i^{n+1} \, \mathrm{d}\mathbf{x}
= \int_{\Omega} c_i^{n} \, \mathrm{d}\mathbf{x}
= \cdots
= \int_{\Omega} c_i^{0} \, \mathrm{d}\mathbf{x}, \quad \forall i,
\end{equation}
for every time step $n \ge 0$.
\end{theorem}

\begin{proof}
For each component  $i$, integrating the first equation in \eqref{3.1} over the domain $\Omega$ yields
\begin{equation}
\begin{aligned}
&\frac{1}{\Delta t}\int_{\Omega} \left(c_i^{n+1} - c_i^n\right) \mathrm{d}\mathbf{x}
+ \int_{\Omega} \nabla \cdot \left((c_i^n - \alpha_i)\mathbf{u}^n\right) \mathrm{d}\mathbf{x} \\
&\quad - \Delta t \frac{1}{We} \int_{\Omega} \nabla \cdot \left[(c_i^n - \alpha_i)\left(\sum_{j=1}^N (c_j^n - \alpha_j)\nabla \mu_j^{n+1}\right)\right] \mathrm{d}\mathbf{x} \\
&\quad - \int_{\Omega} \nabla \cdot \left(\mathcal{M}_i \nabla \mu_i^{n+1}\right) \mathrm{d}\mathbf{x}
= \int_{\Omega} \nabla \cdot \boldsymbol{\xi}_{c_i}^{n+1} \, \mathrm{d}\mathbf{x}.
\end{aligned}
\label{3.8_mass}
\end{equation}

 By the divergence theorem, the convective flux vanishes because $\mbu^n\cdot\bnu=0$ on $\partial\Omega$, by the initial compatibility condition for $n=0$ and by \eqref{3.4} for $n\ge1$. The remaining fluxes vanish because $\partial_\nu\mu_i^{n+1}=0$ for every $i$.

Under the assumption that the noise term $\boldsymbol{\xi}_{c_i}^{n+1}$ is absent (i.e., $\boldsymbol{\xi}_{c_i}^{n+1} \equiv 0$), the right-hand side also vanishes:
\begin{equation}
\int_{\Omega} \nabla \cdot \boldsymbol{\xi}_{c_i}^{n+1} \, \mathrm{d}\mathbf{x} = 0.
\end{equation}

Consequently, equation \eqref{3.8_mass} reduces to
\begin{equation}
\frac{1}{\Delta t}\int_{\Omega} \left(c_i^{n+1} - c_i^n\right) \mathrm{d}\mathbf{x} = 0,
\end{equation}
which implies
\begin{equation}
\int_{\Omega} c_i^{n+1} \, \mathrm{d}\mathbf{x} = \int_{\Omega} c_i^{n} \, \mathrm{d}\mathbf{x}.
\end{equation}

By induction on the time step $n$, we obtain
\begin{equation}
\int_{\Omega} c_i^{n+1} \, \mathrm{d}\mathbf{x} = \int_{\Omega} c_i^{n} \, \mathrm{d}\mathbf{x} = \cdots = \int_{\Omega} c_i^{0} \, \mathrm{d}\mathbf{x}, \quad \forall i,
\end{equation}
for every time step $n \ge 0$. This completes the proof.
\end{proof}

   \begin{theorem}
     Assume $\bxi_{c_i}^{n+1}=0$, $\sum_{i=1}^N c_i^0=1$, $\kappa_i>0$, $\mathcal{M}_0>0$,  $\epsilon>0$, and $S>0$. Let $\beta_L^n$ be given by \eqref{2.13} evaluated at $(\mbc^n,\psi^n)$, and let $\mathcal M_i=\mathcal M_0/\kappa_i$.
  For sufficiently regular solutions, Step~\eqref{3.1} with $N$ pairs of unknowns $(c_i^{n+1},\mu_i^{n+1})$ is equivalent to the following system for $i=1,2,\ldots,N-1$, with homogeneous Neumann conditions on both unknowns:
            \begin{equation}
            \begin{array}{l}
                \left\{ \begin{array}{l}
               \frac{c_i^{n + 1} - c_i^n}{\Delta t}
            + \nabla \cdot \left( (c_i^n - \alpha_i)\mbu^n \right)
            - \Delta t \frac{1}{We} \nabla \cdot ( (c_i^n - \alpha_i) \sum_{j = 1}^N (c_j^n - \alpha_j) \nabla \mu_j^{n + 1} )
            = \mathcal{M}_i \Delta \mu_i^{n + 1}, \\
\mu_i^{n + 1} = \frac{1}{\epsilon} {\frac{\p F(\mbc^n)}{\p c_i}}
            + \frac{S}{\epsilon}\kappa_i(c_i^{n + 1} - c_i^n)
            - \kappa_i \epsilon \Delta c_i^{n + 1}
            + \beta_L^n
            - \frac{Ca_E}{2} \frac{\p \eps(\mbc^{n+1})}{\p c_i} |\nabla \psi^n|^2,
                \end{array} \right.
            \end{array}
            \label{3.7}
            \end{equation}
        with
            \begin{equation}
            \begin{array}{l}
                \left\{ \begin{array}{l}
              c_N^{n+1}=1-\sum_{i=1}^{N-1}c_i^{n+1},\\
            \frac{\mu_N^{n+1}}{\kappa_N}=-\sum_{i=1}^{N-1}\frac{\mu_i^{n+1}}{\kappa_i},
                        \end{array} \right.
            \end{array}
            \label{3.8}
            \end{equation}
         In particular, the hyperplane-link condition is preserved. The homogeneous Neumann conditions for $c_N^{n+1}$ and $\mu_N^{n+1}$ follow from \eqref{3.8} and those for the remaining pairs.
        \label{theorem3.1}

    \end{theorem}

   \begin{proof}
        For the induction step, assume $\sum_i c_i^n=1$, which is true at $n=0$. To prove that the reduced system implies the full one, sum the first equations in~\eqref{3.7} for $i=1,\ldots,N-1$ to obtain
        \begin{equation}
        	\begin{aligned}
        		\frac{\sum\limits_{i = 1}^{N - 1} {c_i^{n + 1}}
        				- \sum\limits_{i = 1}^{N - 1} {c_i^n} }{\Delta t}
                        +& \nabla  \cdot \left( {\sum\limits_{i = 1}^{N - 1} {(c_i^n - {\alpha _i}){{\mbu}^n}} } \right)
        		\\
- &\Delta t\frac{1}{We}\nabla  \cdot \left( {\sum\limits_{i = 1}^{N - 1} {(c_i^n - {\alpha _i})} \sum\limits_{j = 1}^N {(c_j^n - {\alpha _j})} \nabla \mu_j^{n + 1}} \right)
        		 =\Delta \sum\limits_{i = 1}^{N - 1}  \mathcal{M}_i{\mu _i^{n + 1}}.
        	\end{aligned}
        	\label{3.11}
        \end{equation}
        By applying~\eqref{3.8}  and the definition of $\mu_i$, we obtain
        \begin{equation}
        	\begin{aligned}
        		&\frac{(1- c_N^{n + 1} )
        				-(1-c_N^{n}) }{\Delta t}
+ \nabla  \cdot \left( { {(1-c_N^n - (1-\alpha _N)){{\mbu}^n}} } \right)
        		 \\ &\qquad  - \Delta t\frac{1}{We}\nabla  \cdot\left(  (1-c_N^n - (1-\alpha _N)) \sum\limits_{j = 1}^N {(c_j^n - {\alpha _j})} \nabla \mu_j^{n + 1} \right)
        		 = -\mathcal{M}_N \Delta{\mu _N^{n + 1}}.
        	\end{aligned}
        	\label{3.12}
        \end{equation}
        We have the following equation
        \begin{equation}
            \frac{c_N^{n + 1} - c_N^n}{\Delta t}
            + \nabla  \cdot ( {(c_N^n - {\alpha _N}){{\mbu}^n}} )
            - \frac{\Delta t  }{We}\nabla  \cdot ( {(c_N^n - {\alpha _N})\sum\limits_{j = 1}^N {(c_j^n - {\alpha _j})} \nabla \mu_j^{n + 1}} )
            =  \mathcal{M} _N\Delta \mu _N^{n + 1},
            \label{3.13}
        \end{equation}
        which is the same as the first equation when $i=N$ and $\bxi_{c_i}^{n+1}$ is absent.

       For the chemical-potential equations, define
        \[
        G_i^n=\frac{1}{\kappa_i\epsilon}\frac{\partial F(\mbc^n)}{\partial c_i}
        +\frac{\beta_L^n}{\kappa_i}
        -\frac{Ca_E\eps_i}{2\kappa_i}|\nabla\psi^n|^2 .
        \]
        Since $\eps(\mbc)$ is linear and $\beta_L^n$ satisfies \eqref{2.13}, we have $\sum_{i=1}^N G_i^n=0$. Dividing each of the first $N-1$ chemical-potential equations in \eqref{3.7} by $\kappa_i$ and summing, we obtain, using \eqref{3.8} and $\sum_i c_i^n=1$,
        \begin{equation}
        \begin{aligned}
        -\frac{\mu_N^{n+1}}{\kappa_N}
        &=\sum_{i=1}^{N-1}\left[G_i^n+\frac{S}{\epsilon}(c_i^{n+1}-c_i^n)-\epsilon\Delta c_i^{n+1}\right]\\
        &=-G_N^n-\frac{S}{\epsilon}(c_N^{n+1}-c_N^n)+\epsilon\Delta c_N^{n+1}.
        \end{aligned}
        \label{3.14}
        \end{equation}
        which is the $N$-th chemical-potential equation.

      Equations \eqref{3.13} and \eqref{3.14}, together with the inherited boundary conditions, complete the implication from the reduced to the full system.
        On the other hand, \eqref{3.8} can be derived from \eqref{3.1}.
         We proceed by induction using only $\sum_i c_i^n=1$, which holds at $n=0$ by hypothesis. For any $m$, define
        \begin{equation}
            \mathcal{C}^m=\sum_{i=1}^{N}c_i^{m} ,~ \varTheta^{m}=\sum_{i=1}^{N}\frac{\mu_i^{m}}{\kappa_i}.
            \label{3.15}
        \end{equation}
        Taking the summation of the first equation in~\eqref{3.1} for $i=1,2,~\cdots ,N$, we obtain
        \begin{equation}
            \frac{1}{\Delta t}( \mathcal{C}^{n+1}-1)=\mathcal{M}_0\Delta\varTheta^{n+1}.
            \label{3.16}
        \end{equation}
        Dividing the second equation in \eqref{3.1} by $\kappa_i$ and summing over $i=1,\ldots,N$, using $\sum_i G_i^n=0$, we obtain
        \begin{equation}
            \varTheta ^{n+1} = \frac{S}{\epsilon}\left( \mathcal{C}^{n+1}-1 \right)- \epsilon \Delta \mathcal{C}^{n+1}.
            \label{3.17}
        \end{equation}
       Taking the inner product  with $-\Delta t \varTheta^{n+1}$ in ~\eqref{3.16}
       and  with $\mathcal{C}^{n+1}-1$ in ~\eqref{3.17}, then summing the results, we obtain
       \begin{equation}
            \frac{S}{\epsilon}||\mathcal{C}^{n+1}-1||^2 +\Delta t \mathcal{M}_0 ||\nabla \varTheta^{n+1} ||^2+ \epsilon  ||\nabla \mathcal{C}^{n+1} ||^2 = 0.
            \label{3.18}
        \end{equation}

        Since $S$, $\epsilon$, $\Delta t$ and $\mathcal M_0$ are positive, $\nabla \mathcal{C}^{n+1} = 0$, $\nabla \varTheta^{n+1} = 0$,
         $\mathcal{C}^{n+1} = 1$, thereby validating equation \eqref{3.8}.
        Furthermore, equation \eqref{3.17} leads to $\varTheta^{n+1} = 0$,
        which establishes the validity of \eqref{3.8}.

   \end{proof}

   \begin{theorem}\label{theorem3.3}
  Assume the hypotheses of Theorems~3.1--3.2, $\psi_T=\psi_B=0$, $\partial_\nu\psi=0$ on $\Gamma_N$, $\eps_i=\eps_*>0$ for all $i$, $\sigma(\mbc^n)\ge0$, $Ca_E\ge0$, and $We,Re>0$ with constant $\eta>0$. Assume compatible initial data, in particular Gauss's law at $n=0$, $\nabla\cdot\mbu^0=0$, and $\mbu^0\cdot\bnu=0$. In addition, $\psi^0$ satisfies the same homogeneous mixed potential boundary conditions as the subsequent iterates, and $\nabla p^0\in L^2(\Omega)^d$. Write
$F(\mbc)=\sum_{i=1}^N\kappa_i f(c_i)$ with $f(s)=s^2(1-s)^2/4$. Suppose all line segments joining $c_i^n(\mathbf{x})$ and $c_i^{n+1}(\mathbf{x})$ lie in an interval on which $f''\le L$ for a finite constant $L$ independent of $\Delta t$. If $S\ge L/2$, then any sufficiently regular solution of \eqref{3.1}--\eqref{3.4} satisfies
\begin{equation}
\begingroup
\begin{aligned}
\frac{E^{n+1}-E^n}{\Delta t}
\le{}&
-\frac{Ca_E}{We}\left\|\sqrt{\sigma(\mbc^n)}\nabla\psi^{n+1}\right\|^2
-\frac{1}{We}\sum_{i=1}^N\mathcal{M}_i\|\nabla\mu_i^{n+1}\|^2
-\frac{\eta}{Re}\|D(\widetilde{\mbu}^{n+1})\|^2\\
&-\frac{S-L/2}{\epsilon We\Delta t}\sum_{i=1}^N\kappa_i\|\delta c_i^{n+1}\|^2
-\frac{\epsilon}{2We\Delta t}\sum_{i=1}^N\kappa_i\|\nabla\delta c_i^{n+1}\|^2-\frac{Ca_E\eps_*}{2We\Delta t}\|\nabla\delta\psi^{n+1}\|^2\\
&-\frac{\Delta t}{2}\|\mathbf{b}^{n+1}-\mathbf{a}^{n+1}\|^2-\frac{1}{2\Delta t}\|\widetilde{\mbu}^{n+1}-\mbu^n+
\Delta t(\mathbf{a}^{n+1}+\mathbf{b}^{n+1})\|^2
\le 0.
\end{aligned}
\endgroup
\label{3.19}
\end{equation}
  Here $\delta c_i^{n+1}=c_i^{n+1}-c_i^n$,
$\delta\psi^{n+1}=\psi^{n+1}-\psi^n$,
$\mathbf{a}^{n+1}=\frac1{We}\sum_{j=1}^N(c_j^n-\alpha_j)\nabla\mu_j^{n+1}$,
 $\mathbf{b}^{n+1}=\frac{Ca_E}{We}\rho_e^n\nabla\psi^{n+1}$, and
\begin{equation}
 {
\begin{aligned}
E^{n+1}={}&
\sum_{i=1}^N\frac{\kappa_i\epsilon}{2We}
\|\nabla c_i^{n+1}\|^2
+\frac{1}{\epsilon We}\int_\Omega F(\mbc^{n+1})\,d\mathbf{x}
+\frac12\|\mbu^{n+1}\|^2\\
&+\frac{Ca_E\eps_*}{2We}\|\nabla\psi^{n+1}\|^2
+\frac{\Delta t^2}{2We^2}\|\nabla p^{n+1}\|^2.
\end{aligned}}
\label{3.20}
\end{equation}
\end{theorem}

\begin{proof}
 {
Set  $\delta c_i^{n+1}=c_i^{n+1}-c_i^n$,
$\delta\psi^{n+1}=\psi^{n+1}-\psi^n$,
$\mathbf{a}^{n+1}=\frac1{We}\sum_{j=1}^N(c_j^n-\alpha_j)\nabla\mu_j^{n+1},
\qquad
\mathbf{b}^{n+1}=\frac{Ca_E}{We}\rho_e^n\nabla\psi^{n+1},
\qquad
\mbu^*=\mbu^n-\Delta t \mathbf{a}^{n+1}.$
Testing the first equation of (3.1) with $\mu_i^{n+1}/We$, summing over $i$, and using the zero normal fluxes yields
\begin{equation}
\frac1{We}\sum_i(\delta c_i^{n+1}/\Delta t ,\mu_i^{n+1})
-(\mathbf{a}^{n+1},\mbu^*)
+\frac1{We}\sum_i\mathcal{M}_i
\|\nabla\mu_i^{n+1}\|^2=0.
\label{3.27}
\end{equation}
Testing the chemical-potential equation with $\delta c_i^{n+1}/(\Delta t  We)$ and summing gives, by Theorem~3.2 and Remark~3.3,
\begin{equation}
\begin{aligned}
\frac1{We}\sum_i(\delta c_i^{n+1}/\Delta t ,\mu_i^{n+1})
={}&\frac1{\epsilon We\Delta t }\sum_i\kappa_i
(f'(c_i^n),\delta c_i^{n+1})
+\frac{S}{\epsilon We\Delta t }\sum_i\kappa_i\|\delta c_i^{n+1}\|^2\\
&+\frac{\epsilon}{We\Delta t }\sum_i\kappa_i
(\nabla c_i^{n+1},\nabla\delta c_i^{n+1}).
\end{aligned}
\label{3.28}
\end{equation}
Here the Lagrange-multiplier term and the common dielectric term cancel because
$\sum_i\delta c_i^{n+1}=0$.

The Taylor estimate
\[
f(c_i^{n+1})-f(c_i^n)
\le f'(c_i^n)\delta c_i^{n+1}+\frac L2|\delta c_i^{n+1}|^2
\]
and the identity
$2(a,a-b)=\|a\|^2-\|b\|^2+\|a-b\|^2$
therefore imply
\begin{equation}
\frac{E_c^{n+1}-E_c^n}{\Delta t }
+\frac1{We}\sum_i\mathcal{M}_i\|\nabla\mu_i^{n+1}\|^2
+R_c^{n+1}\le(\mathbf{a}^{n+1},\mbu^*),
\label{3.30}
\end{equation}
where
\[
R_c^{n+1}=
\frac{S-L/2}{\epsilon We\Delta t }\sum_i\kappa_i\|\delta c_i^{n+1}\|^2
+\frac{\epsilon}{2We\Delta t }\sum_i\kappa_i
\|\nabla\delta c_i^{n+1}\|^2\ge0,
\]
{
and the phase-field contribution to the discrete total energy is defined by
\[
E_c^m=\frac{\epsilon}{2We}\sum_{i=1}^N\kappa_i
\|\nabla c_i^m\|^2
+\frac{1}{\epsilon We}\int_\Omega F(\mbc^m)\,d\mathbf{x},
\qquad m=n,n+1,
\]
where $F(\mbc^m)=\sum_{i=1}^N\kappa_i f(c_i^m)$ and
$f(s)=s^2(1-s)^2/4$.}

Subtract Gauss's laws at consecutive time levels and test by
$\psi^{n+1}/\Delta t $. Since $\psi^{n+1}=0$ on $\Gamma_D$ and
$\partial_\nu\delta\psi^{n+1}=0$ on $\Gamma_N$, we obtain
\begin{equation}
\left((\rho_e^{n+1}-\rho_e^n)/\Delta t ,\psi^{n+1}\right)
=\frac{\eps_*}{\Delta t }(\nabla\delta\psi^{n+1},\nabla\psi^{n+1}).
\label{3.31}
\end{equation}
Testing the charge equation in (3.2) by $Ca_E\psi^{n+1}/We$ and using the same homogeneous potential boundary conditions gives
\begin{equation}
\frac{E_\psi^{n+1}-E_\psi^n}{\Delta t }
+R_\psi^{n+1}
+\frac{Ca_E}{We}
\|\sqrt{\sigma(\mbc^n)}\nabla\psi^{n+1}\|^2
+\Delta t \|\mathbf{b}^{n+1}\|^2
=(\mathbf{b}^{n+1},\mbu^n),
\label{3.32}
\end{equation}
where
\[
{ E_\psi^m=\frac{Ca_E\eps_*}{2We}\|\nabla\psi^m\|^2,\quad m=n,n+1,}
\qquad
R_\psi^{n+1}=\frac{Ca_E\eps_*}{2We\Delta t }\|\nabla\delta\psi^{n+1}\|^2.
\]

Testing the momentum equation (3.3) by $\widetilde{\mbu}^{n+1}$ and using
$\nabla\cdot\mbu^n=0$ and the homogeneous Dirichlet condition for the intermediate velocity, the convection term vanishes. With the definition of $\mbu^*$, this yields
\begin{equation}
\frac{\|\widetilde{\mbu}^{n+1}\|^2-\|\mbu^*\|^2+
\|\widetilde{\mbu}^{n+1}-\mbu^*\|^2}{2\Delta t }
+\frac1{We}(\nabla p^n,\widetilde{\mbu}^{n+1})
+(\mathbf{b}^{n+1},\widetilde{\mbu}^{n+1})
+\frac{\eta}{Re}\|D(\widetilde{\mbu}^{n+1})\|^2=0.
\label{3.33}
\end{equation}
The pressure-correction step (3.4) gives
\begin{equation}
\frac{\|\mbu^{n+1}\|^2-\|\widetilde{\mbu}^{n+1}\|^2}{2\Delta t }
+\frac{\Delta t }{2We^2}
\left(\|\nabla p^{n+1}\|^2-\|\nabla p^n\|^2\right)
=\frac1{We}(\widetilde{\mbu}^{n+1},\nabla p^n).
\label{3.34}
\end{equation}
Indeed, square the identity
$\mbu^{n+1}/\Delta t +\nabla p^{n+1}/We
=\widetilde{\mbu}^{n+1}/\Delta t +\nabla p^n/We$
and use $(\mbu^{n+1},\nabla p^{n+1})=0$, since $\nabla\cdot\mbu^{n+1}=0$ and $\mbu^{n+1}\cdot\bnu=0$ on $\partial\Omega$.
Finally, taking the inner product of
$(\mbu^*-\mbu^n)/\Delta t =-\mathbf{a}^{n+1}$ with $\mbu^*$ gives
\begin{equation}
\frac{\|\mbu^*\|^2-\|\mbu^n\|^2+
\|\mbu^*-\mbu^n\|^2}{2\Delta t }
=-(\mathbf{a}^{n+1},\mbu^*).
\label{3.35}
\end{equation}
Thus the phase-force work in \eqref{3.30} cancels exactly.

{
By the definition of the discrete total energy in \eqref{3.20}, we have
\[
E^m=E_c^m+E_\psi^m+\frac12\|\mbu^m\|^2
+\frac{\Delta t^2}{2We^2}\|\nabla p^m\|^2,
\qquad m=n,n+1.
\]}

Let $\mathbf{A}^{n+1}=\mbu^*-\mbu^n$ and
$\mathbf{B}^{n+1}=\widetilde{\mbu}^{n+1}-\mbu^*$. Adding
\eqref{3.30}, \eqref{3.32}--\eqref{3.35} (with the pressure-work term moved to the left with a negative sign) yields
\begin{equation}
\frac{E^{n+1}-E^n}{\Delta t }
+R_c^{n+1}+R_\psi^{n+1}+D^{n+1}
+\frac{\|\mathbf{A}^{n+1}\|^2+\|\mathbf{B}^{n+1}\|^2}{2\Delta t }
+\Delta t \|\mathbf{b}^{n+1}\|^2+(\mathbf{b}^{n+1},\mathbf{A}^{n+1}+\mathbf{B}^{n+1})\mathrel{ \le}0,
\label{3.36}
\end{equation}
where
\[
D^{n+1}=
\frac1{We}\sum_i\mathcal{M}_i\|\nabla\mu_i^{n+1}\|^2
+\frac{Ca_E}{We}\|\sqrt{\sigma(\mbc^n)}\nabla\psi^{n+1}\|^2
+\frac{\eta}{Re}\|D(\widetilde{\mbu}^{n+1})\|^2.
\]
The electric-force cross term is controlled by the exact identity
\[
\frac{\|\mathbf{A}^{n+1}\|^2+\|\mathbf{B}^{n+1}\|^2}{2\Delta t }
+\Delta t \|\mathbf{b}^{n+1}\|^2+(\mathbf{b}^{n+1},\mathbf{A}^{n+1}+\mathbf{B}^{n+1})
=
\frac{\|\mathbf{A}^{n+1}+\Delta t \mathbf{b}^{n+1}\|^2+
\|\mathbf{B}^{n+1}+\Delta t \mathbf{b}^{n+1}\|^2}{2\Delta t }\ge0.
\]
Consequently,
\[
\frac{E^{n+1}-E^n}{\Delta t }
\mathrel{ \le}-D^{n+1}-R_c^{n+1}-R_\psi^{n+1}
-\frac{\|\mathbf{A}^{n+1}+\Delta t \mathbf{b}^{n+1}\|^2+
\|\mathbf{B}^{n+1}+\Delta t \mathbf{b}^{n+1}\|^2}{2\Delta t }\le0,
\]
  {Since $\mathbf{A}^{n+1}=-\Delta t\mathbf{a}^{n+1}$ and
$\mathbf{B}^{n+1}=\widetilde{\mbu}^{n+1}-\mbu^n+\Delta t\mathbf{a}^{n+1}$,
substitution of these expressions and the definitions of $R_c^{n+1}$, $R_\psi^{n+1}$ and $D^{n+1}$ gives \eqref{3.19} without a time-step restriction under the stated hypotheses.}
}
\end{proof}



\begin{remark}
 For $f(s)=s^2(1-s)^2/4$, one has $f''(s)=3s^2-3s+1/2$. In particular, $f''(s)\le 1/2$ on $[0,1]$, so one may take $L=1/2$ if all phase-field values and the line segments joining consecutive values remain in this interval. 
\end{remark}


\begin{remark}
 The intermediate velocity in \eqref{3.3} satisfies the homogeneous Dirichlet condition, whereas the projection step \eqref{3.4} imposes only $\mbu^{n+1}\cdot\bnu=0$. In general, this projection does not guarantee that the tangential component of the corrected velocity also vanishes. The no-slip condition is imposed on the intermediate velocity, and the corrected velocity is used as the solenoidal transport velocity. 
\end{remark}


\section{Numerical simulations}
    \label{section4}
  This section presents two- and three-dimensional finite-element experiments illustrating the computational behavior of the proposed time-discrete scheme.
    The numerical tests include temporal convergence studies, numerical tests of energy evolution, component-wise mass conservation and hyperplane-link preservation, droplet deformation under varying electrical parameters, and ternary spinodal decomposition.
    In the discretization, we employ $P_1$ finite elements for the phase-field variables $c_i$, the chemical potentials $\mu_i$, the charge density $\rho_e$, and the electric potential $\psi$, while the MINI element pair $P_1^b$--$P_1$ is adopted for the velocity $\mathbf{u}$ and the pressure $p$.
The source code for the numerical examples in this paper is available at the following URL:
\url{https://github.com/Provence-qh/semi/tree/master/SEMI}.

    \subsection{Convergence test}
In this subsection, we examine temporal convergence against reference solutions on fixed meshes on the domain $\O=(0,2)^d (d=2,3)$,
{
    we test the time convergence rate in  2D.
        The initial conditions are set as follows:
        \begin{equation*}
        \begin{cases}
             {c_1^0=0.5(1+\tanh(\frac{0.35-\sqrt{(x-1.35)^2+(y-1)^2}}{\epsilon}))} \\[6pt]
             {c_2^0=0.5(1+\tanh(\frac{0.35-\sqrt{(x-0.65)^2+(y-1)^2}}{\epsilon}))} \\[6pt]
            c_3^0=1-c_1^0-c_2^0,\\[6pt]
            \boldsymbol{u}^0=(u^0,v^0)=(0,0)^{\top},~p^0=0,~\rho_e^0=0,~\psi^0=0.
            \end{cases}
        \end{equation*}
    The model and numerical parameters are given by
        $\mathcal{M}=0.001,\,\kappa=0.01, \psi_T=0.1,\, \psi_B=0,
         S=4.$
        The numerical solution obtained by using a small time step $\Delta t =1e-5$ is regarded as the reference solution for calculating the approximation error.
    The mesh size is $h=1/64$, and the final time is $T=0.5$.
        By changing the time step, the following results are obtained in Table~\ref{table1} and Table~\ref{table2}, which are consistent with the desired convergence order.

         \begin{table}[H]
            \centering
            \caption{Convergence rates  for semi-implicit stabilization method (2D).}
            \label{table1}
            \renewcommand{\arraystretch}{1.2} 
            \adjustbox{width=0.95\textwidth}{%
            \begin{tabular}{l *{6}{>{\raggedright\arraybackslash}m{2.5cm}}}
                \toprule
                $\delta t$
                & $\|\nabla (\boldsymbol{c}-\boldsymbol{c}^n)\|$ & Order
                 & $\|\nabla (\boldsymbol{u}-\boldsymbol{u}^n)\|$ & Order
                 & $\|\nabla(\psi-\psi^n) \|$ & Order \\
                \midrule
                $\frac{T}{200}$   & 3.71e-3 &  {---}     & 6.35e-7 &  {---}     & 2.55e-6 &  {---} \\
                $\frac{T}{400}$   & 1.85e-3 & 1.00  & 1.57e-7 & 2.01  & 1.28e-6 & 0.99 \\
                $\frac{T}{800}$   & 9.18e-4 & 1.01  & 4.39e-8 & 1.83  & 6.41e-7 & 1.00 \\
                $\frac{T}{1600}$   & 4.52e-4 & 1.02  & 1.47e-8 & 1.57  & 3.16e-7 & 1.01 \\
                $\frac{T}{3200}$   & 2.18e-4 & 1.04  & 5.99e-9 & 1.29  & 1.53e-7 & 1.04 \\
                \bottomrule
            \end{tabular}
            }
        \end{table}

        \begin{table}[H]
            \centering
            \caption{Convergence rates  for semi-implicit stabilization method (2D).}
            \label{table2}
            \renewcommand{\arraystretch}{1.5} 
            \adjustbox{width=0.95\textwidth}{%
            \begin{tabular}{l *{11}{>{\raggedright\arraybackslash}m{1.7cm}}}
                \toprule
                $ {\Delta t}$
                              & $\| \mbc-\mbc^n\|$ & Order
                & $\|\mbu-\mbu^n\|$ & Order
                 & $\|\psi-\psi^n \|$ & Order
                & $\|\rho_e-\rho_{e}^n\|$ & Order
                & $\|p - p^n\|$ & Order\\
                \midrule
                $\frac{T}{200}$   & 9.53e-5 &  {---}     & 8.53e-9 &  {---}     & 1.21e-7 &  {---}    & 7.94e-9 &   {---}    &8.21e-7 & {---}  \\
                $\frac{T}{400}$   & 4.76e-5 & 1.00  & 3.85e-9 & 1.14  & 6.10e-8 & 1.00 & 3.96e-9 &  1.00 &3.67e-7 & 1.16 \\
                $\frac{T}{800}$   & 2.36e-5 & 1.01  & 1.86e-9 & 1.04  & 3.03e-8 & 1.00 & 1.96e-9 &  1.00 &1.86e-7 & 0.98\\
                $\frac{T}{1600}$   & 1.16e-5 & 1.02  & 9.12e-10 & 1.03  & 1.49e-8 & 1.02 & 9.69e-10 &  1.02 &9.35e-8 & 0.99\\
                $\frac{T}{3200}$   & 5.62e-6 & 1.04  & 4.40e-10 & 1.05  & 7.23e-9 & 1.04 & 4.68e-10 &  1.04 &4.57e-8 & 1.03\\
                \bottomrule
            \end{tabular}
            }
        \end{table}
}

Next, using the same computational parameters, we test temporal convergence in 3D with the following initial conditions:{
        \begin{equation*}
            \begin{cases}
            c_1^0=0.5(1+\tanh(\frac{0.35-\sqrt{(x-1.35)^2+(y-1)^2+(z-1)^2}}{\epsilon})), \\[6pt]
            c_2^0=0.5(1+\tanh(\frac{0.35-\sqrt{(x-0.65)^2+(y-1)^2+(z-1)^2}}{\epsilon})), \\[6pt]
            c_3^0=1-c_1^0-c_2^0,\\[6pt]
            \mbu^0=(u^0,v^0,w^0)=(0,0,0)^{\top},~p^0=0,~\rho_e^0=0,~\psi^0=0.
            \end{cases}
        \end{equation*}
Tables~\ref{table3}--\ref{table4} report the three-dimensional temporal errors. We can see that similar results are got as that in two dimensions,  which confirm the correctness of the proposed scheme again.

          \begin{table}[H]
            \centering
            \caption{Convergence rates  for semi-implicit stabilization method (3D).}
            \label{table3}
            \renewcommand{\arraystretch}{1.2} 
            \adjustbox{width=0.95\textwidth}{%
            \begin{tabular}{l *{6}{>{\raggedright\arraybackslash}m{2.5cm}}}
                \toprule
                $\delta t$
                & $\|\nabla (\boldsymbol{c}-\boldsymbol{c}^n)\|$ & Order
                 & $\|\nabla (\boldsymbol{u}-\boldsymbol{u}^n)\|$ & Order
                 & $\|\nabla(\psi-\psi^n) \|$ & Order \\
                \midrule
                $\frac{T}{400}$   &  7.93e-4 &  {---}     &  3.11e-8 &  {---}     &  1.14e-12 &  {---} \\
                $\frac{T}{800}$   &  4.04e-4 & 0.97   & 1.57e-8  &0.98    &5.73e-13  & 0.99  \\
                $\frac{T}{1600}$   & 2.01e-4  &1.00    & 7.81e-9  &   1.00 & 2.82e-13 & 1.01 \\
                $\frac{T}{3200}$   &  9.83e-5 &1.03   & 3.79e-9&  1.04   & 1.36e-13 & 1.04  \\
                $\frac{T}{6400}$   & 4.59e-5 & 1.09   & 1.77e-9  &1.09    & 6.34e-14  & 1.10  \\
                \bottomrule
            \end{tabular}
            }
        \end{table}

        \begin{table}[H]
            \centering
            \caption{Convergence rates  for semi-implicit stabilization method (3D).}
            \label{table4}
            \renewcommand{\arraystretch}{1.5} 
            \adjustbox{width=0.95\textwidth}{%
            \begin{tabular}{l *{11}{>{\raggedright\arraybackslash}m{1.7cm}}}
                \toprule
                $ {\Delta t}$
               & $\| \mbc-\mbc^n\|$ & Order
                & $\|\mbu-\mbu^n\|$ & Order
                 & $\|\psi-\psi^n \|$ & Order
                & $\|\rho_e-\rho_{e}^n\|$ & Order
                & $\|p - p^n\|$ & Order\\
                \midrule
                $\frac{T}{400}$   &2.36e-5&  {---}     &1.79e-9  &  {---}     &  1.14e-11 &  {---}    & 8.12e-11 &   {---}    & 1.33e-7& {---}  \\
                $\frac{T}{800}$   &1.20e-5  &0.97    &9.10e-10  &0.98    & 5.73e-12  & 0.99  & 4.06e-11  & 1.00   &6.85e-8 & 0.96  \\
                $\frac{T}{1600}$   &6.01e-6   & 1.00   & 4.52e-10  & 1.00   & 2.82e-12   &1.01   &2.01e-11   & 1.01   & 3.43e-8 &0.99  \\
                $\frac{T}{3200}$   &2.92e-6   & 1.03   &2.19e-10   & 1.04  &1.36e-12    &1.04   & 9.71e-12  &1.04    &1.67e-8  & 1.03 \\
                $\frac{T}{6400}$   &1.36e-6  &  1.09  & 1.02e-10 & 1.09  &6.34e-13   & 1.10 & 4.51e-12 & 1.10   &7.84e-9  &1.09  \\
                \bottomrule
            \end{tabular}
            }
        \end{table}
        }

        \subsection{Structure-preservation}
        In this subsection, we numerically validate the proposed scheme for a three-component system on the unit domain $\Omega=[0,1]^d$ ($d=2,3$),
illustrating its computed energy behavior, component mass conservation, and hyperplane-link preservation.
        Let the initial conditions be given by:
        \begin{equation*}
            2D \, case:
            \begin{cases}
            c_1^0=0.5(1+\tanh(\frac{0.175-\sqrt{(x-0.675)^2+(y-0.5)^2}}{\epsilon})), \\[6pt]
            c_2^0=0.5(1+\tanh(\frac{0.175-\sqrt{(x-0.325)^2+(y-0.5)^2}}{\epsilon})), \\[6pt]
            c_3^0=1-c_1^0-c_2^0,\\[6pt]
            \mbu^0=(u^0,v^0)=(0,0)^{\top},~p^0=0,~\rho_e^0=0,~\psi^0=0.
            \end{cases}
        \end{equation*}

        \begin{equation*}
            3D \, case:
            \begin{cases}
            c_1^0=0.5(1+\tanh(\frac{0.15-\sqrt{(x-0.65)^2+(y-0.5)^2+(z-0.5)^2}}{\epsilon})), \\[6pt]
            c_2^0=0.5(1+\tanh(\frac{0.15-\sqrt{(x-0.35)^2+(y-0.5)^2+(z-0.5)^2}}{\epsilon})), \\[6pt]
            c_3^0=1-c_1^0-c_2^0,\\[6pt]
            \mbu^0=(u^0,v^0,w^0)=(0,0,0)^{\top},~p^0=0,~\rho_e^0=0,~\psi^0=0.
            \end{cases}
        \end{equation*}
 The model and numerical parameters are taken as
$\mathcal{M}_0=0.001,\; (\kappa_1,\kappa_2,\kappa_3)=0.01(1,1,1),\;\epsilon=0.02,\; \psi_T=0.1,\; \psi_B=0,\; (\eps_1,\eps_2,\eps_3)=(0.5,0.5,0.5),\; (\sigma_1,\sigma_2,\sigma_3)=(0.1,0.1,0.1),\; S=2.$
We impose periodic boundary conditions on the velocity, pressure, phase-field variables, and chemical potential, while for the charge density and electric potential, a homogeneous Neumann condition is prescribed on $\G_N$.

\begin{figure}[htbp]
            \centering
            \begin{subfigure}[b]{0.45\linewidth}
                \includegraphics[width=\linewidth]{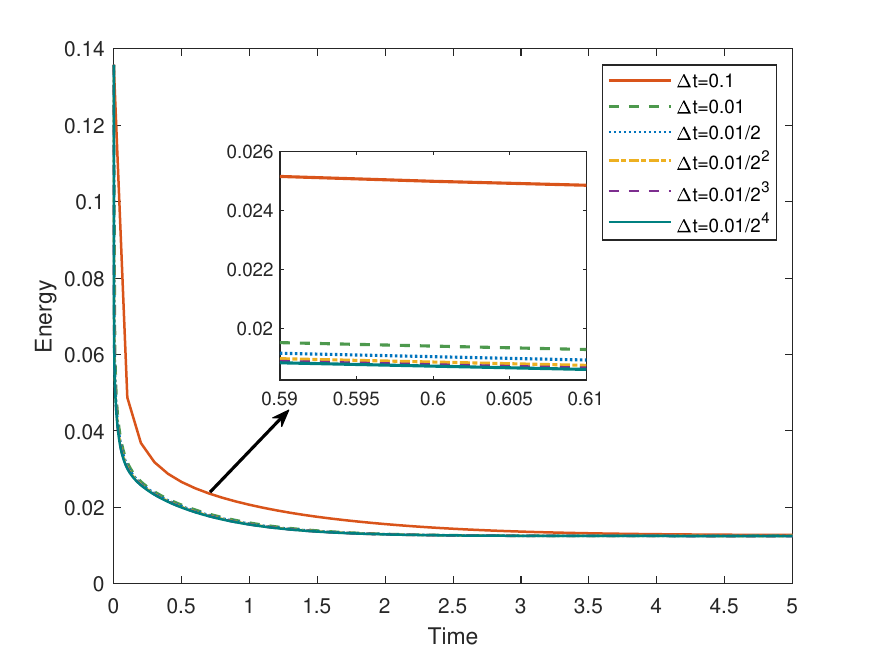}
                \caption{ }
            \end{subfigure}
            \begin{subfigure}[b]{0.45\linewidth}
                \includegraphics[width=\linewidth]{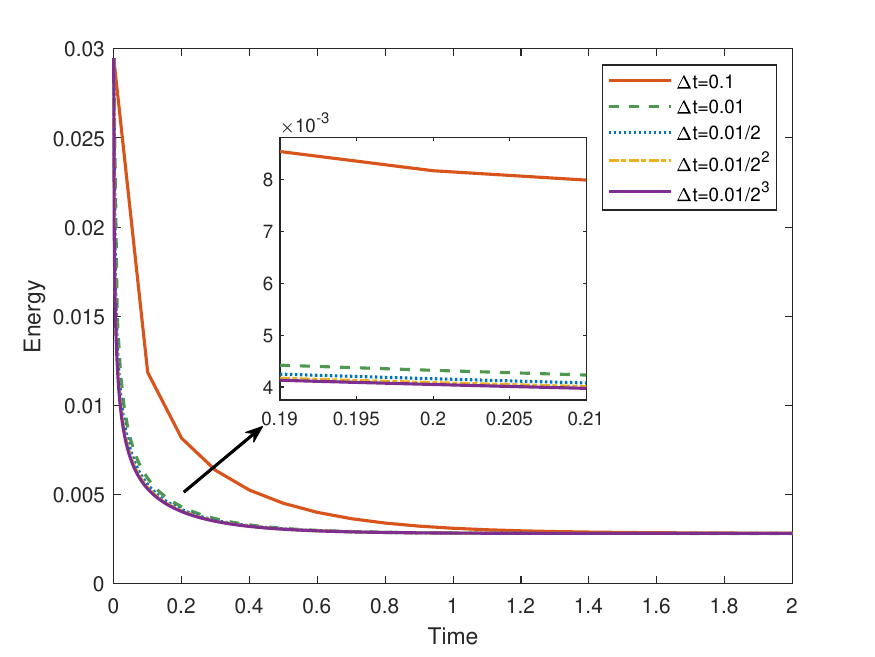}
                \caption{ }
            \end{subfigure}

            \caption{The total energy $E^n$ of semi-implicit stabilization method in (a) 2D  and (b) 3D.}
            \label{figure4.2.2}
        \end{figure}

\begin{figure}[htbp]
            \centering
            \begin{subfigure}[b]{0.45\linewidth}
                \includegraphics[width=\linewidth]{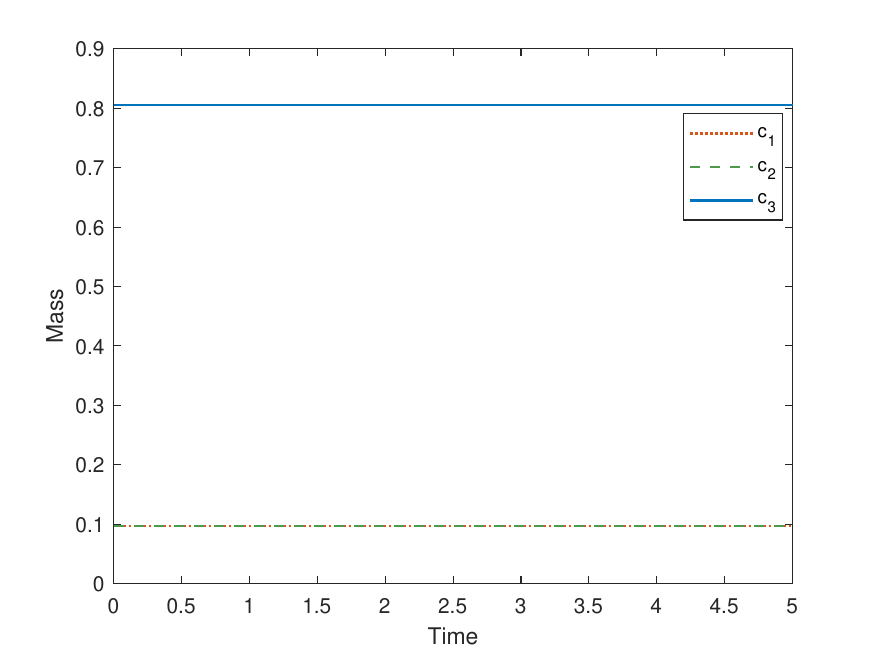}
                \caption{}
            \end{subfigure}
            \begin{subfigure}[b]{0.45\linewidth}
                \includegraphics[width=\linewidth]{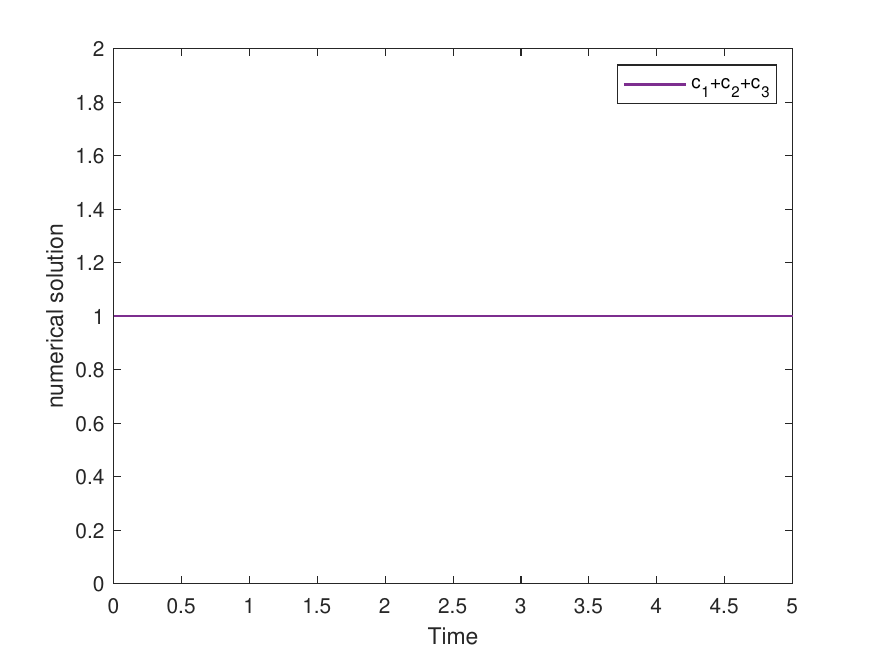}
                \caption{}
            \end{subfigure}

            \caption{The mass and $c_1+c_2+c_3$ of semi-implicit stabilization method (2D).}
            \label{figure4.2.3}
        \end{figure}

\begin{figure}
            \centering
            \begin{subfigure}[b]{0.45\linewidth}
                \includegraphics[width=\linewidth]{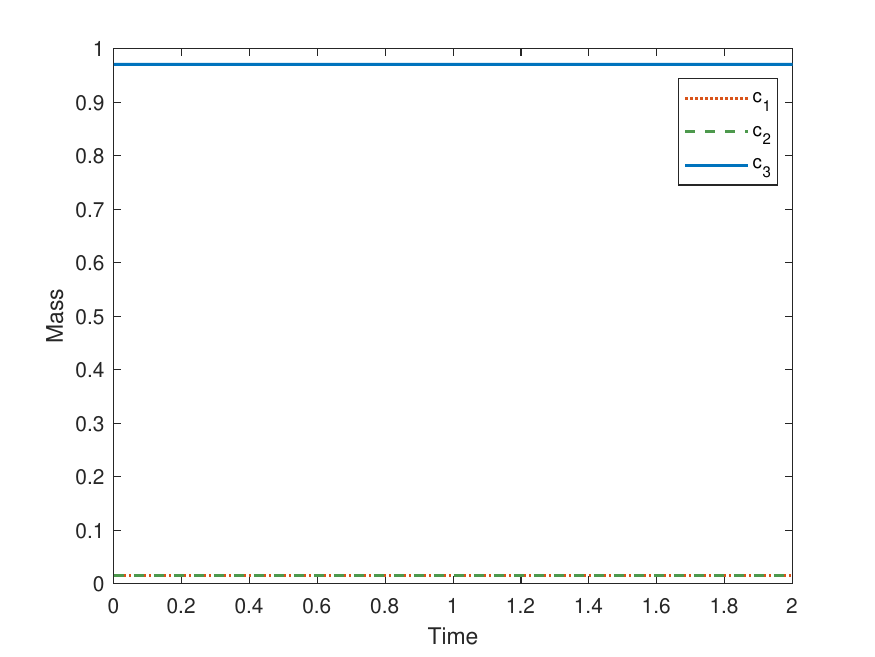}
                \caption{}
            \end{subfigure}
            \begin{subfigure}[b]{0.45\linewidth}
                \includegraphics[width=\linewidth]{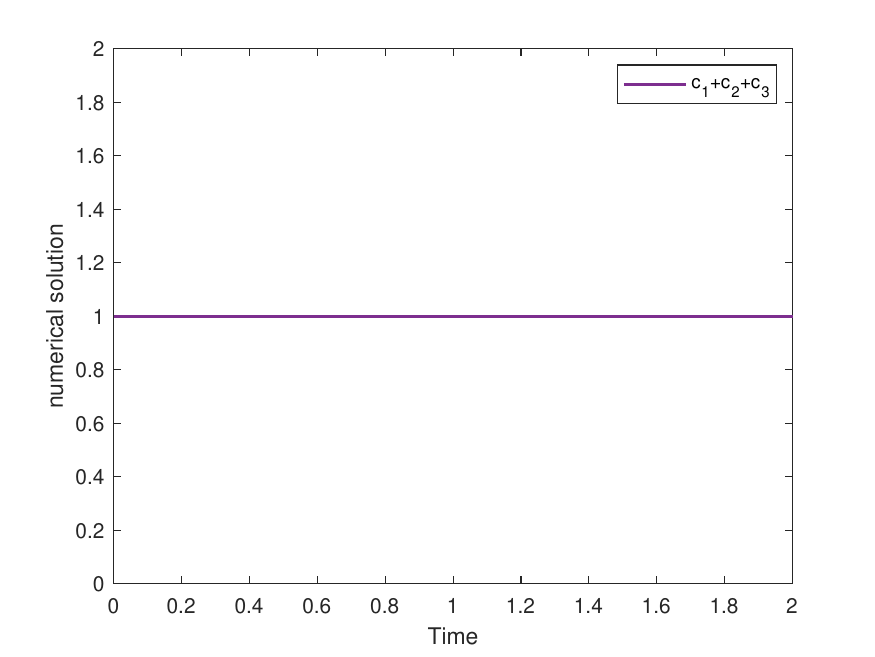}
                \caption{}
            \end{subfigure}
            \caption{The mass and $c_1+c_2+c_3$ of semi-implicit stabilization method  (3D).}
            \label{figure4.2.3.2}
        \end{figure}

         We investigate the temporal evolution of the discrete energy using a range of time-step sizes.
          The results are shown in Fig.~\ref{figure4.2.2}. The computed energy decays monotonically for the tested time-step sizes in both two and three dimensions.
        Moreover, to verify the discrete conservation properties,
        we examine the mass of each component $i$ (defined as $\int_\Omega c_i^{n+1} \, \mathrm{d}\mathbf{x}$) and the hyperplane link condition using a time step size of $\Delta t = 0.01 / 2^3$.
       Figs.~\ref{figure4.2.3} and \ref{figure4.2.3.2} illustrate the computed conservation behavior. All of these are consistent with the theoretical analysis.

        \subsection{ Droplet deformation under an electric field}
       This subsection is dedicated to the numerical investigation of droplet deformation by applying the proposed EHTD scheme. Assuming both the droplet and the ambient fluid are leaky dielectric media,
       the droplet may undergo deformation into either a prolate or an oblate spheroid when subjected to a direct-current electric field. The eventual shape of the droplet is governed by the permittivity,
       conductivity, and viscosity of the two fluids.  The leading-order small-deformation relation used below is associated with the Taylor--Melcher leaky-dielectric theory and its subsequent analysis; see, in particular, Feng~\cite{Feng1999} for a detailed treatment at finite electric Reynolds number.
        Let $A$ and $B$ denote the axial lengths of the spheroid parallel and perpendicular to the electric field direction, respectively.
         In the small-deformation regime, define
        \begin{equation}
            D=\frac{A-B}{A+B}=\frac{Ca_E[(\frac{\sigma_1}{\sigma_2})^2+\frac{\sigma_1}{\sigma_2}-3\frac{\eps_1}{\eps_2}+1]}{3(\frac{\sigma_1}{\sigma_2}+1)^2}.
            \label{4.3}
        \end{equation}
         Fixing $\sigma_1/\sigma_2=5$ and $Ca_E=1$, we investigate the influence of the permittivity ratio $\eps_1/\eps_2$ on the droplet morphology. Since \eqref{4.3} is a leading-order small-deformation relation, its predictions are used here as a qualitative reference; quantitative agreement is expected only when the deformation is sufficiently small.
        When $\frac{\eps_1}{\eps_2} \approx 10.3$ $(with ~ D \approx 0)$, the droplet finally stabilizes into a circular shape;
        when $\frac{\eps_1}{\eps_2} > 10.3$ $(with ~ D<0)$, the droplet becomes an oblate shape;
        when $\frac{\eps_1}{\eps_2} < 10.3$ $(with~D > 0)$, the droplet transforms into a prolate shape.

\begin{figure}[htbp]
             \centering
            \begin{subfigure}[b]{0.28\linewidth}
                \includegraphics[width=\linewidth]{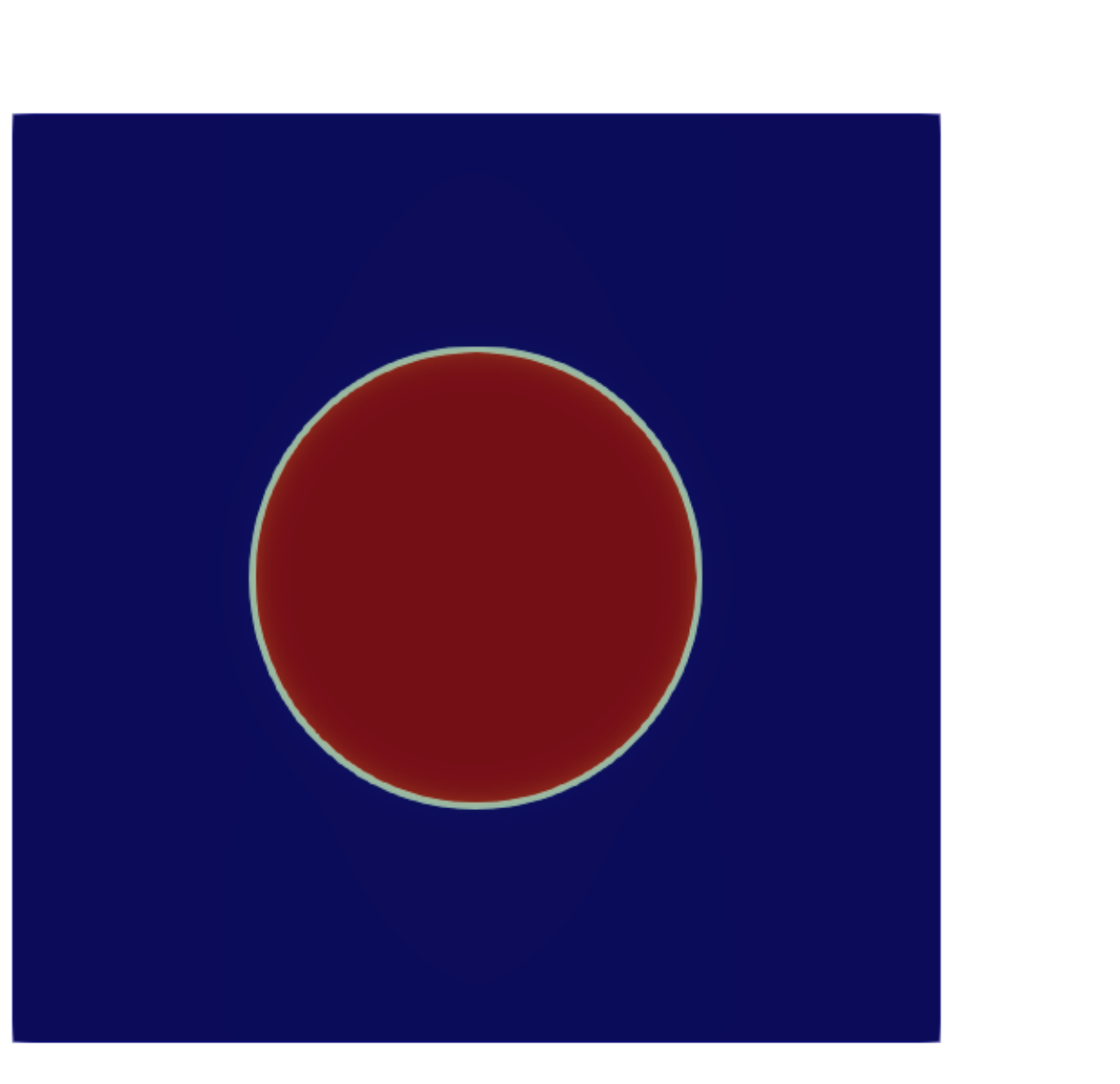}
                \caption{$\frac{\eps_1}{\eps_2}=0.1$}
                \label{fig:41}
            \end{subfigure}
            \begin{subfigure}[b]{0.28\linewidth}
                \includegraphics[width=\linewidth]{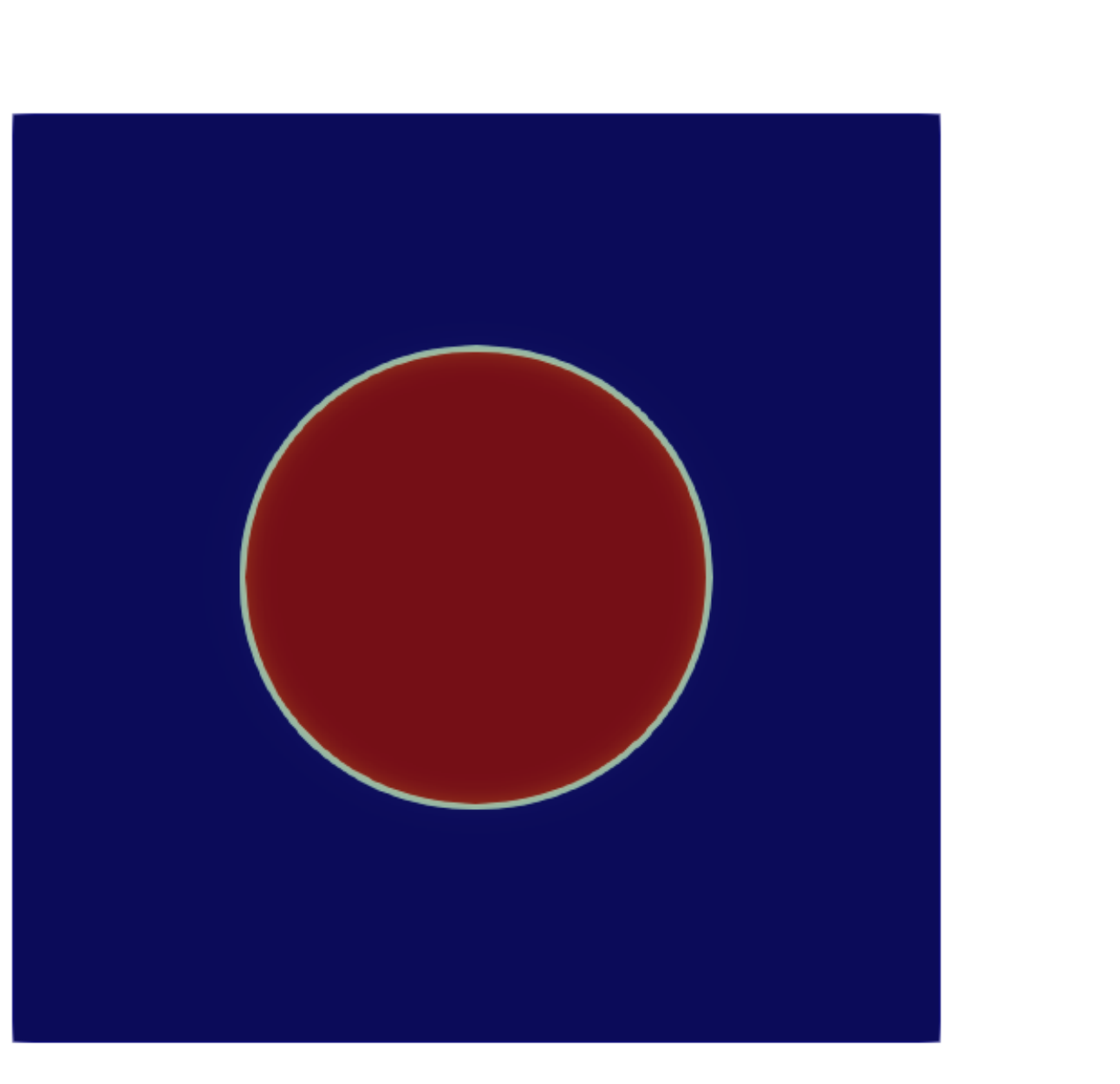}
                \caption{$\frac{\eps_1}{\eps_2}=10$}
                \label{fig:42}
            \end{subfigure}
            \begin{subfigure}[b]{0.28\linewidth}
                \includegraphics[width=\linewidth]{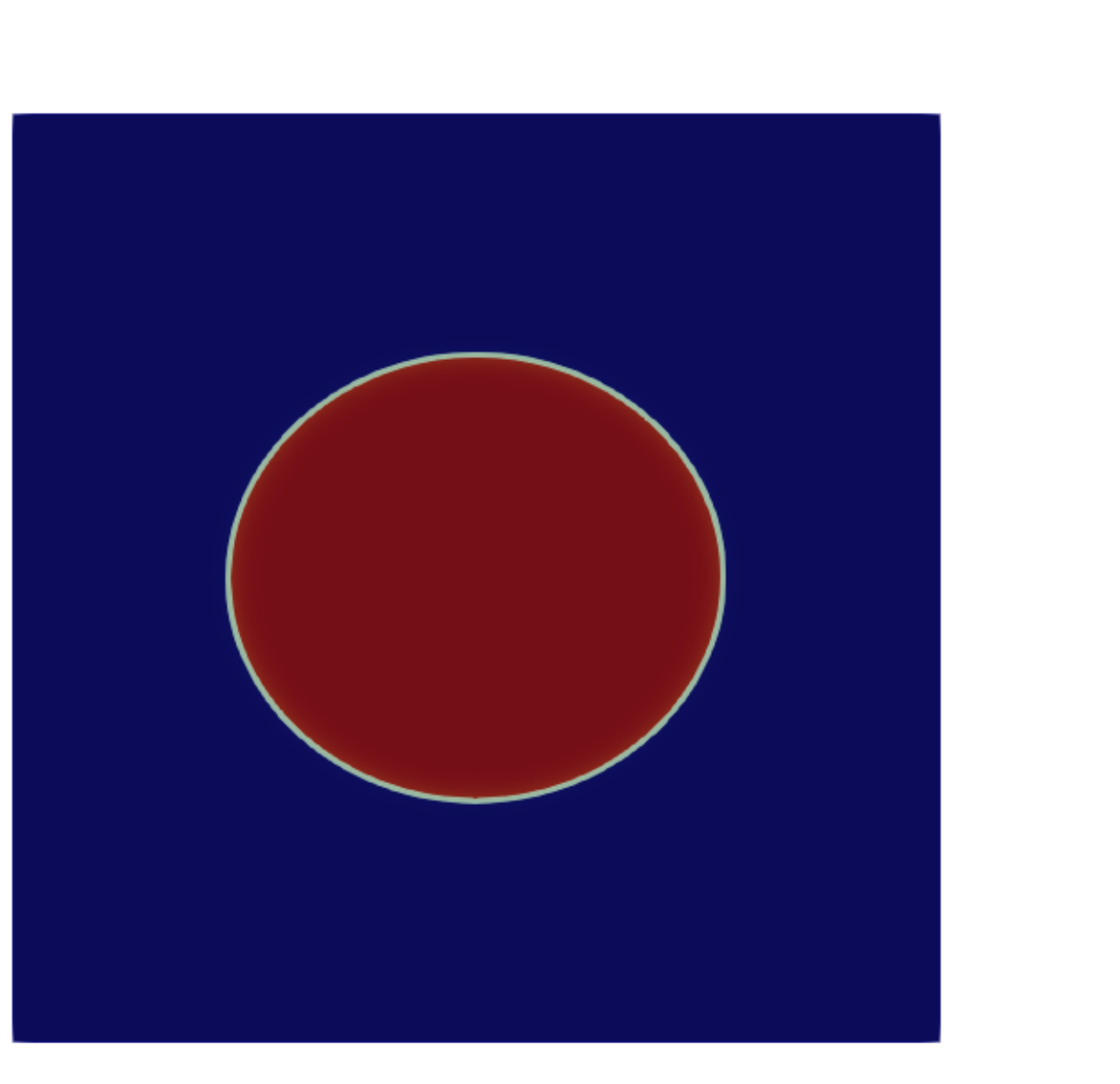}
                \caption{$\frac{\eps_1}{\eps_2}=20$}
                \label{fig:43}
            \end{subfigure}

            \begin{subfigure}[b]{0.28\linewidth}
                \includegraphics[width=\linewidth]{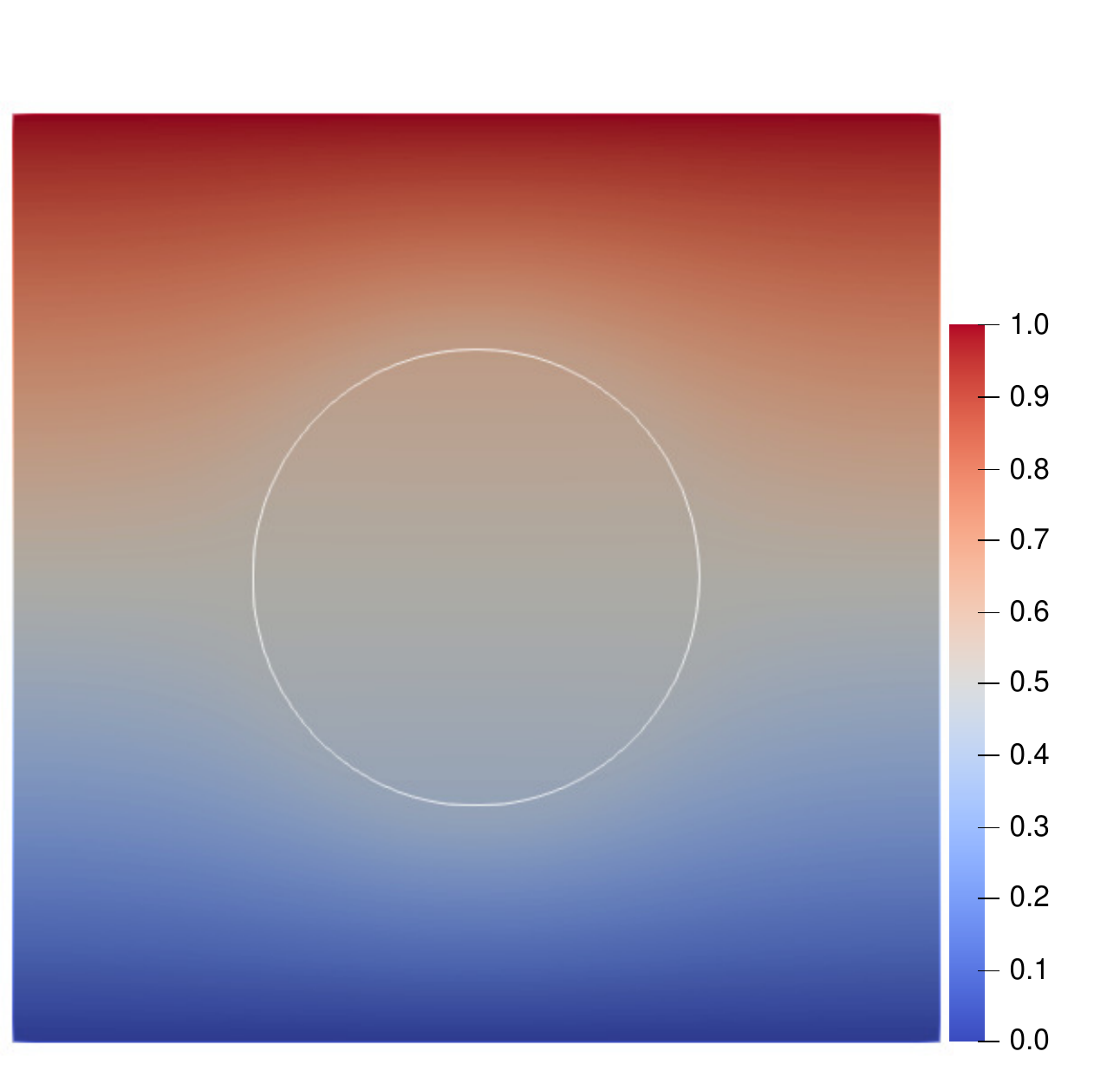}
                \caption{$\frac{\eps_1}{\eps_2}=0.1$}
                \label{fig:44}
            \end{subfigure}
            \begin{subfigure}[b]{0.28\linewidth}
                \includegraphics[width=\linewidth]{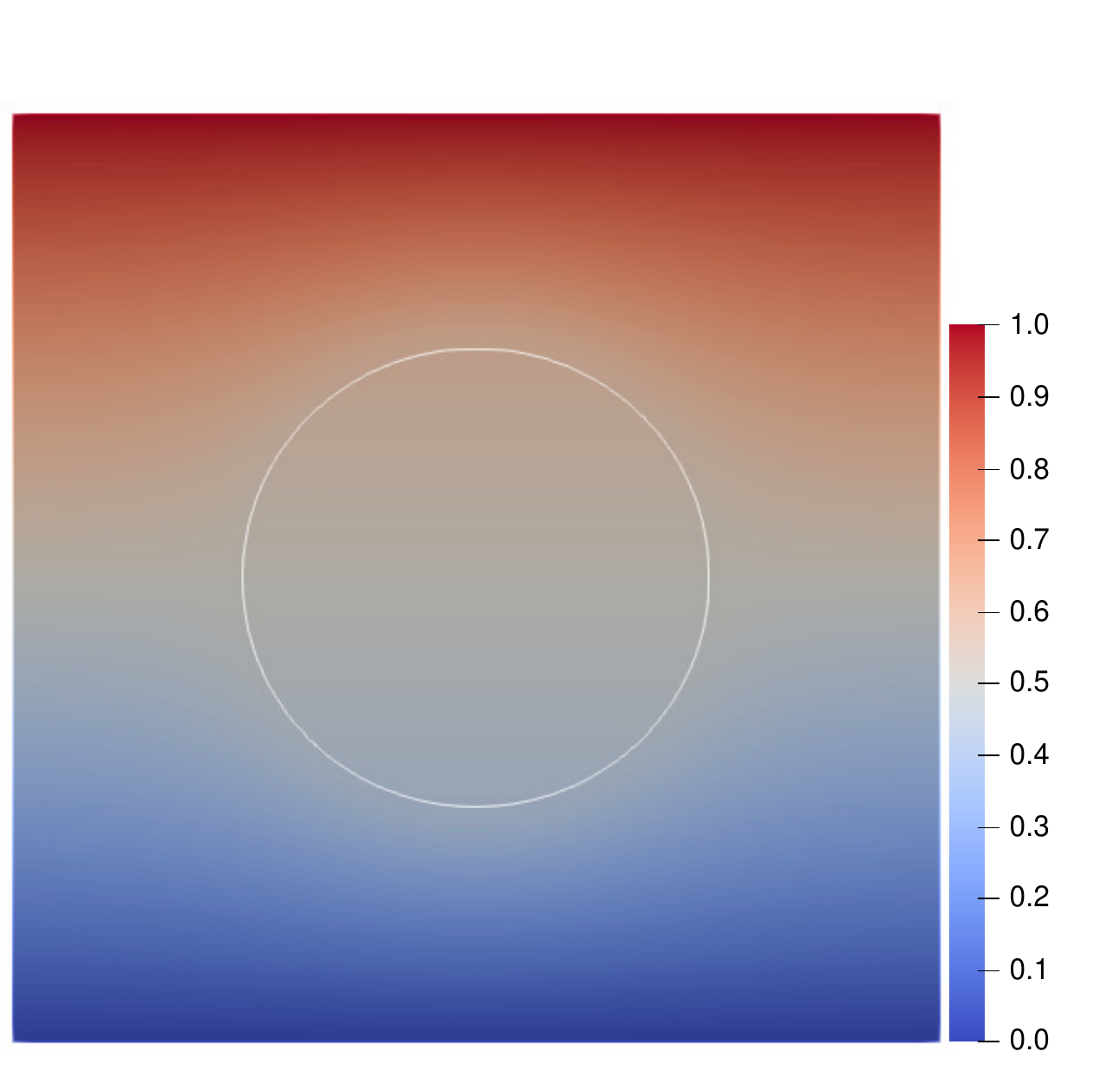}
                \caption{$\frac{\eps_1}{\eps_2}=10$}
                \label{fig:45}
            \end{subfigure}
            \begin{subfigure}[b]{0.28\linewidth}
                \includegraphics[width=\linewidth]{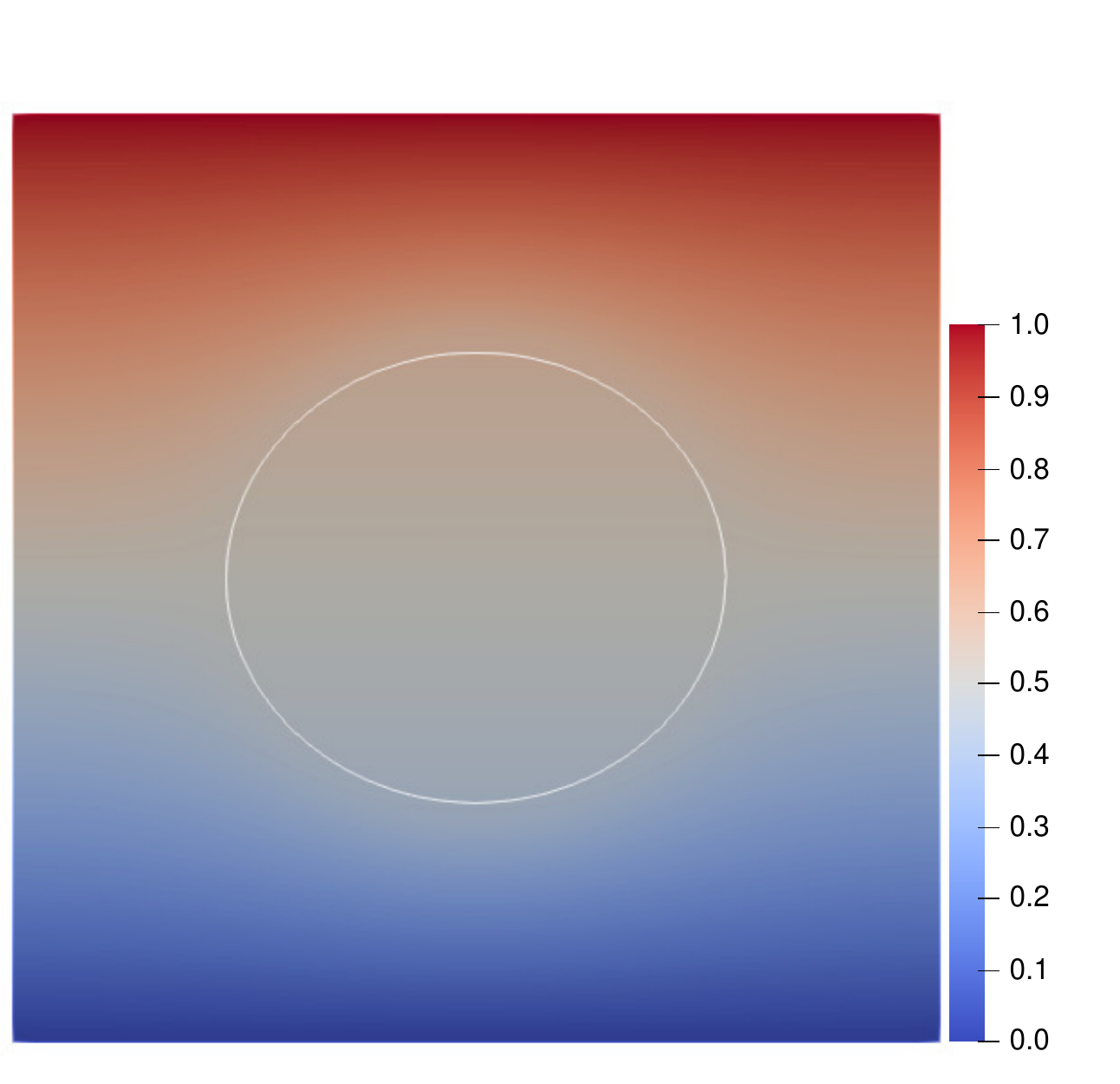}
                \caption{$\frac{\eps_1}{\eps_2}=20$}
                \label{fig:46}
            \end{subfigure}

            \begin{subfigure}[b]{0.28\linewidth}
                \includegraphics[width=\linewidth]{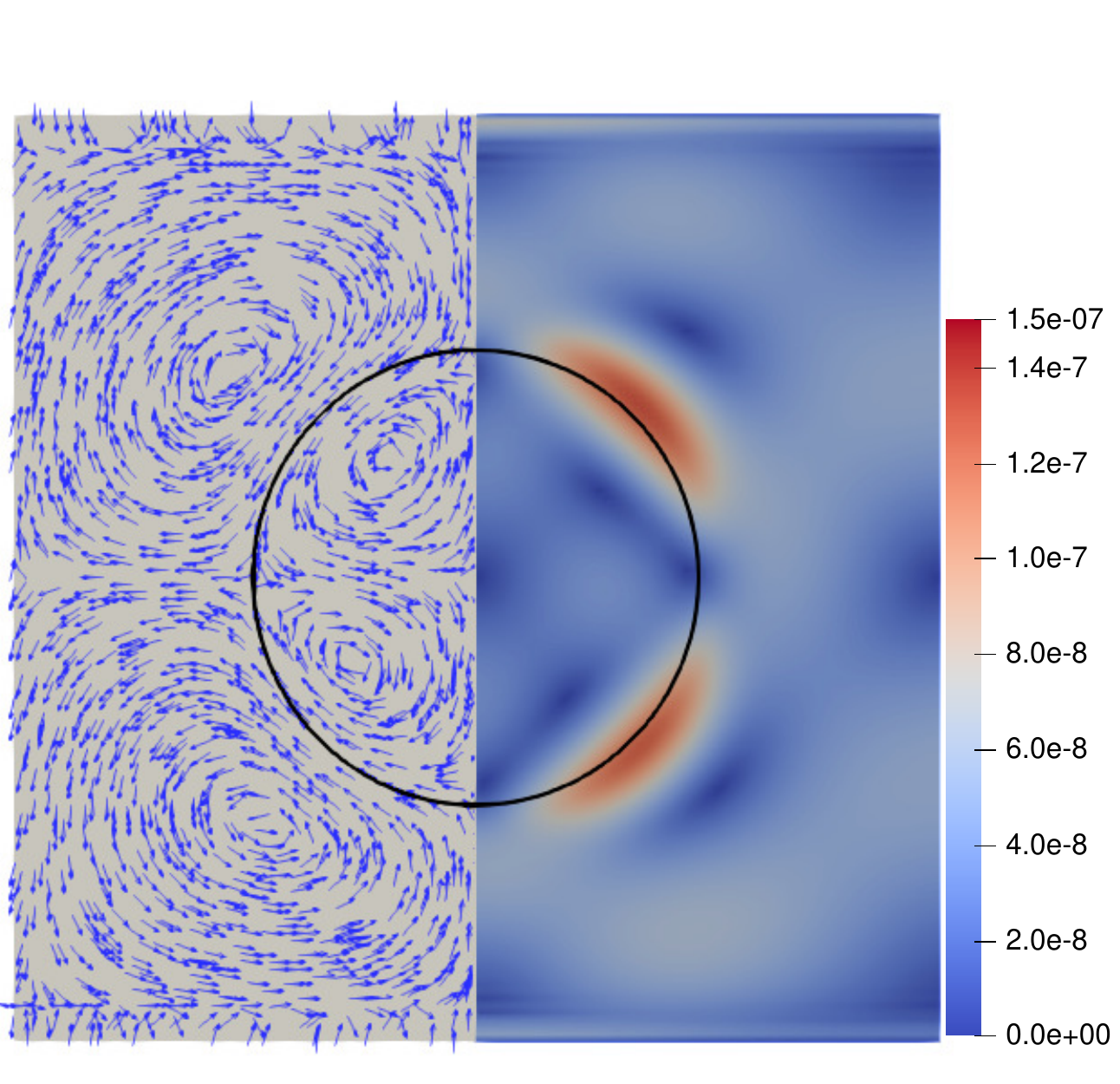}
                \caption{$\frac{\eps_1}{\eps_2}=0.1$}
            \end{subfigure}
            \begin{subfigure}[b]{0.28\linewidth}
                \includegraphics[width=\linewidth]{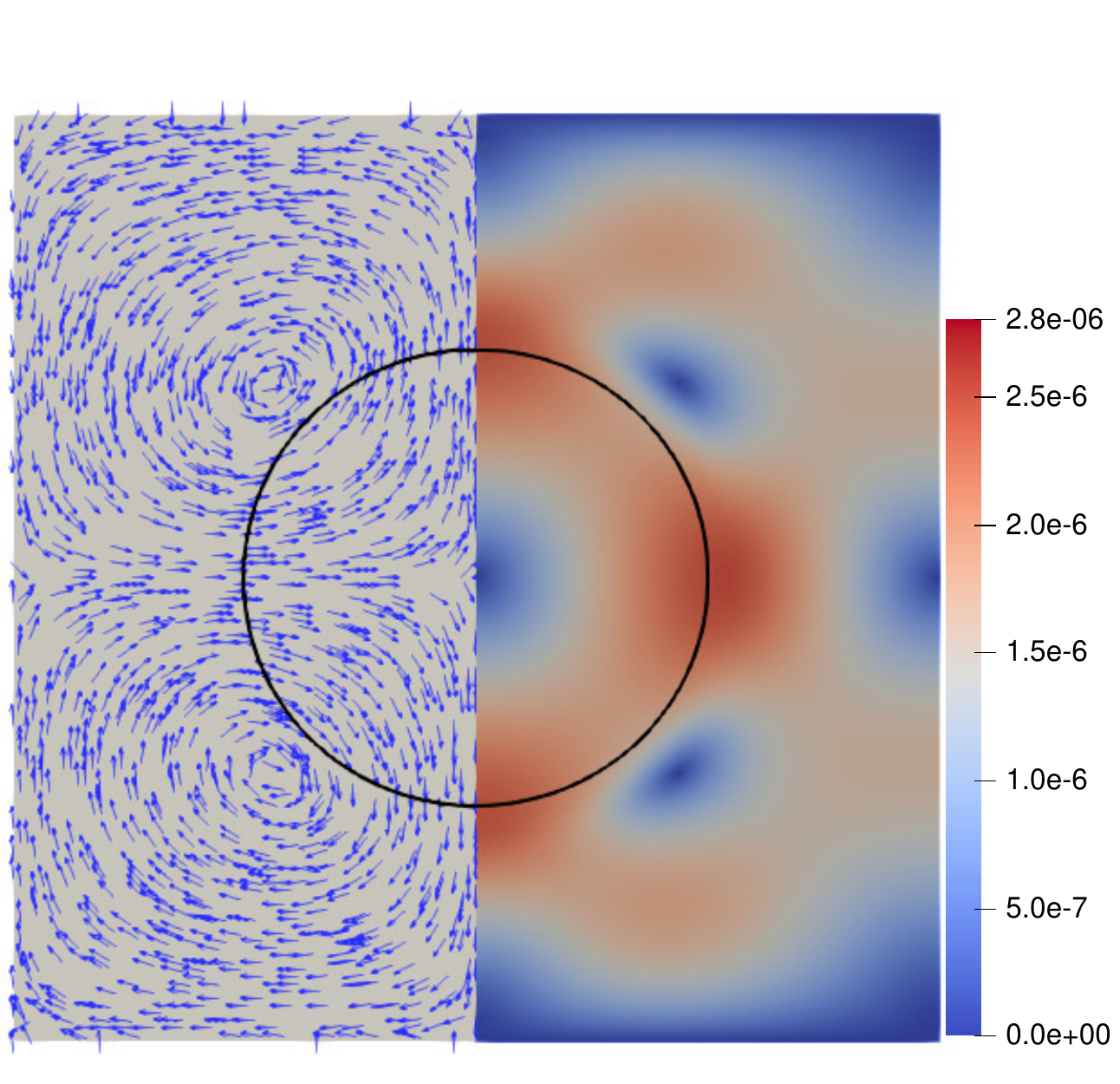}
                \caption{$\frac{\eps_1}{\eps_2}=10$}
            \end{subfigure}
            \begin{subfigure}[b]{0.28\linewidth}
                \includegraphics[width=\linewidth]{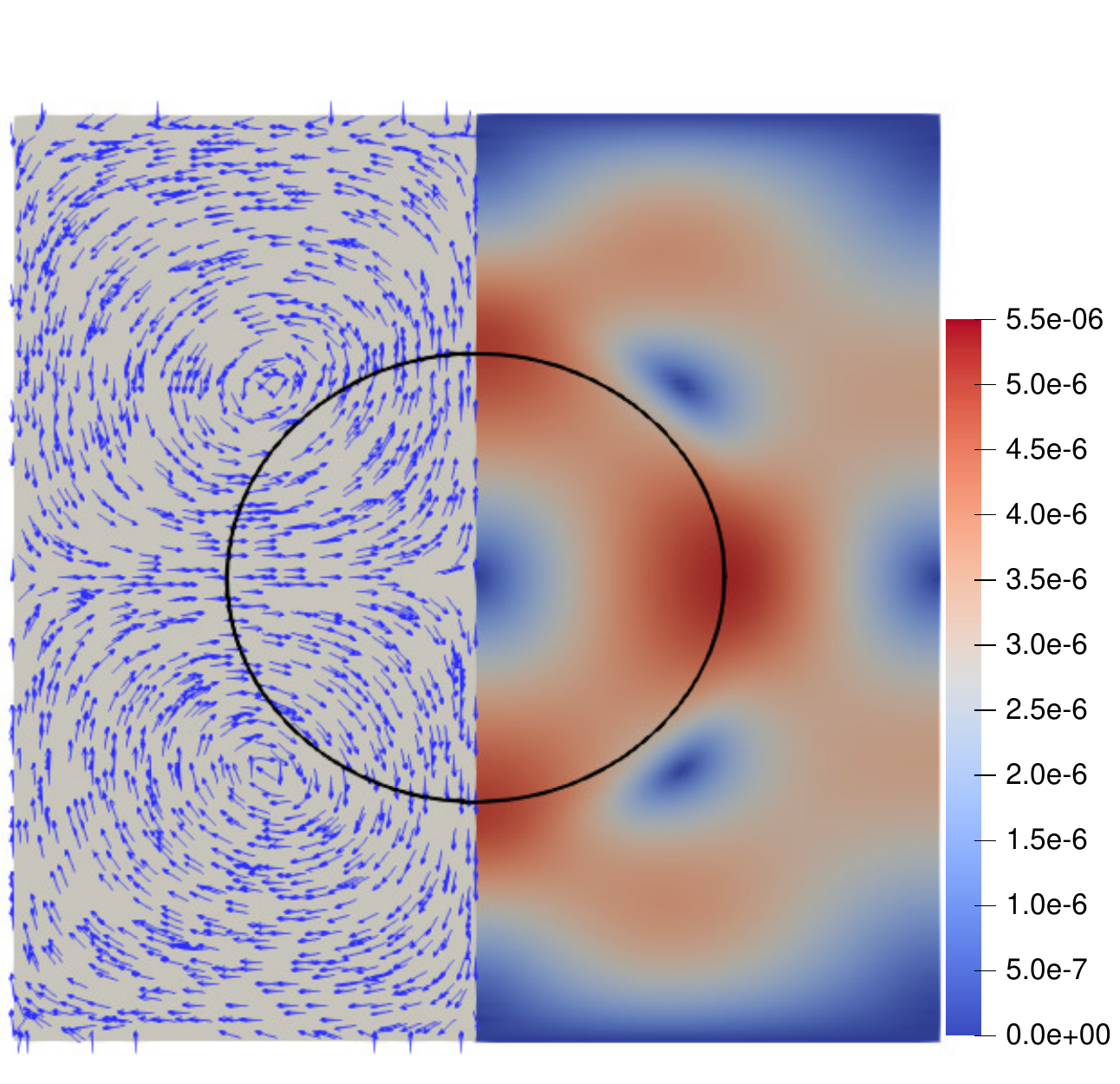}
                \caption{$\frac{\eps_1}{\eps_2}=20$}
            \end{subfigure}
            \caption{Phase field $\mbc^n$ (top), electric potential $\psi^n$ (middle), and velocity magnitude (bottom) for the indicated permittivity ratios $\eps_1/\eps_2=0.1,10,20$.}
            \label{figure4.4.2}
        \end{figure}

       Setting
        $\mathcal{M}_0 = 6e-4,\, (\kappa_1,\kappa_2) = 0.006(1,1),\, \epsilon=0.006,\,  S = 10,
        \Delta t = 0.001,h =\frac{1}{128},\psi_T = 1,\psi_B = 0,$
       we study three scenarios with different permittivity ratios.
   The phase field, electric potential, and velocity magnitude are shown in Fig.~\ref{figure4.4.2}. The permittivity and conductivity contrasts can lead to interfacial polarization and free-charge accumulation, producing electrical stresses that modify the flow and droplet shape. The contours illustrate the deformation as the electrical-property ratios vary; they do not directly resolve the free-charge distribution.

\begin{figure}[htbp]
             \centering
            \begin{subfigure}[b]{0.28\linewidth}
                \includegraphics[width=\linewidth]{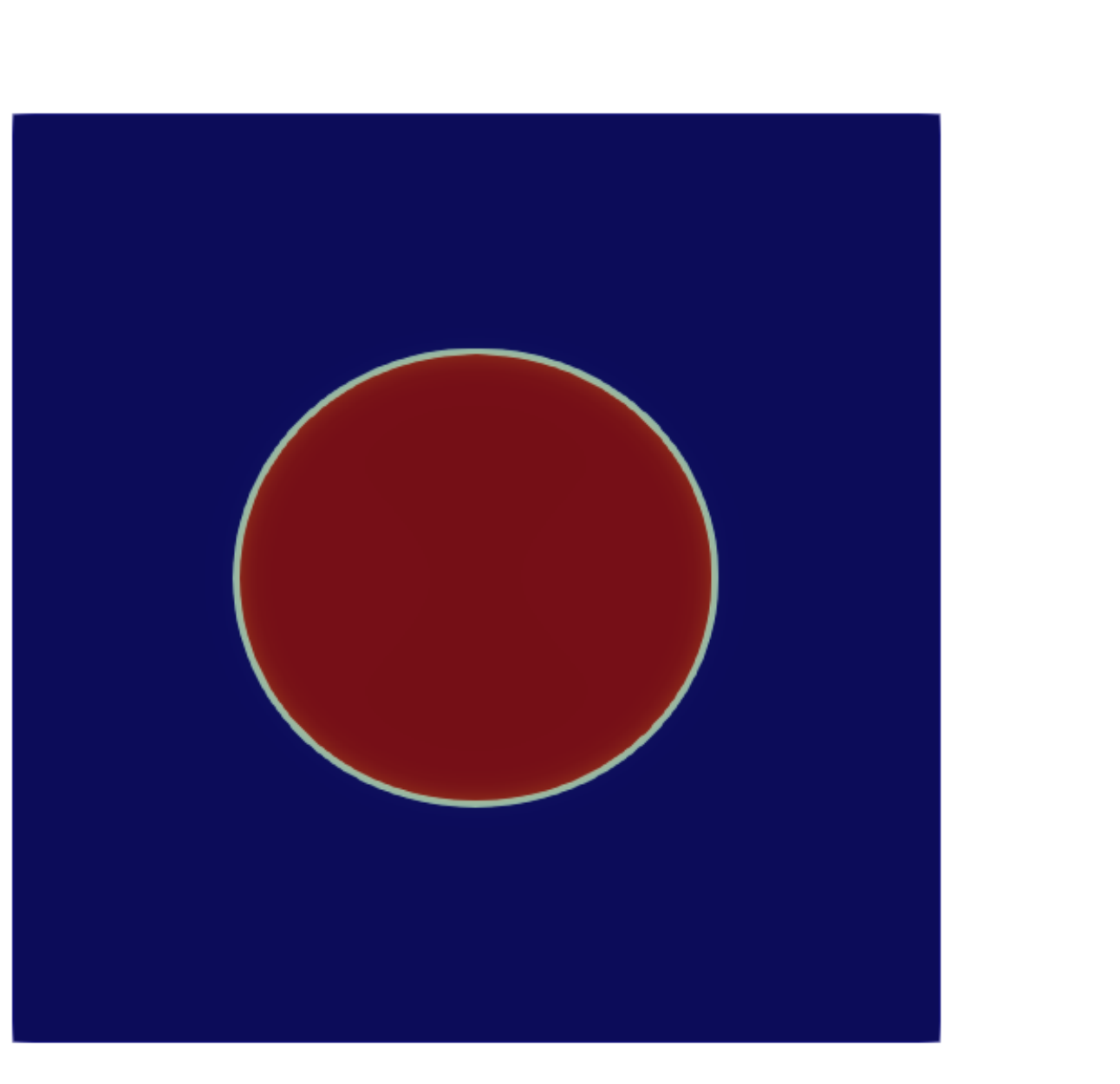}
                \caption{$Ca_E=0.1$}
                \label{fig:47}
            \end{subfigure}
            \begin{subfigure}[b]{0.28\linewidth}
                \includegraphics[width=\linewidth]{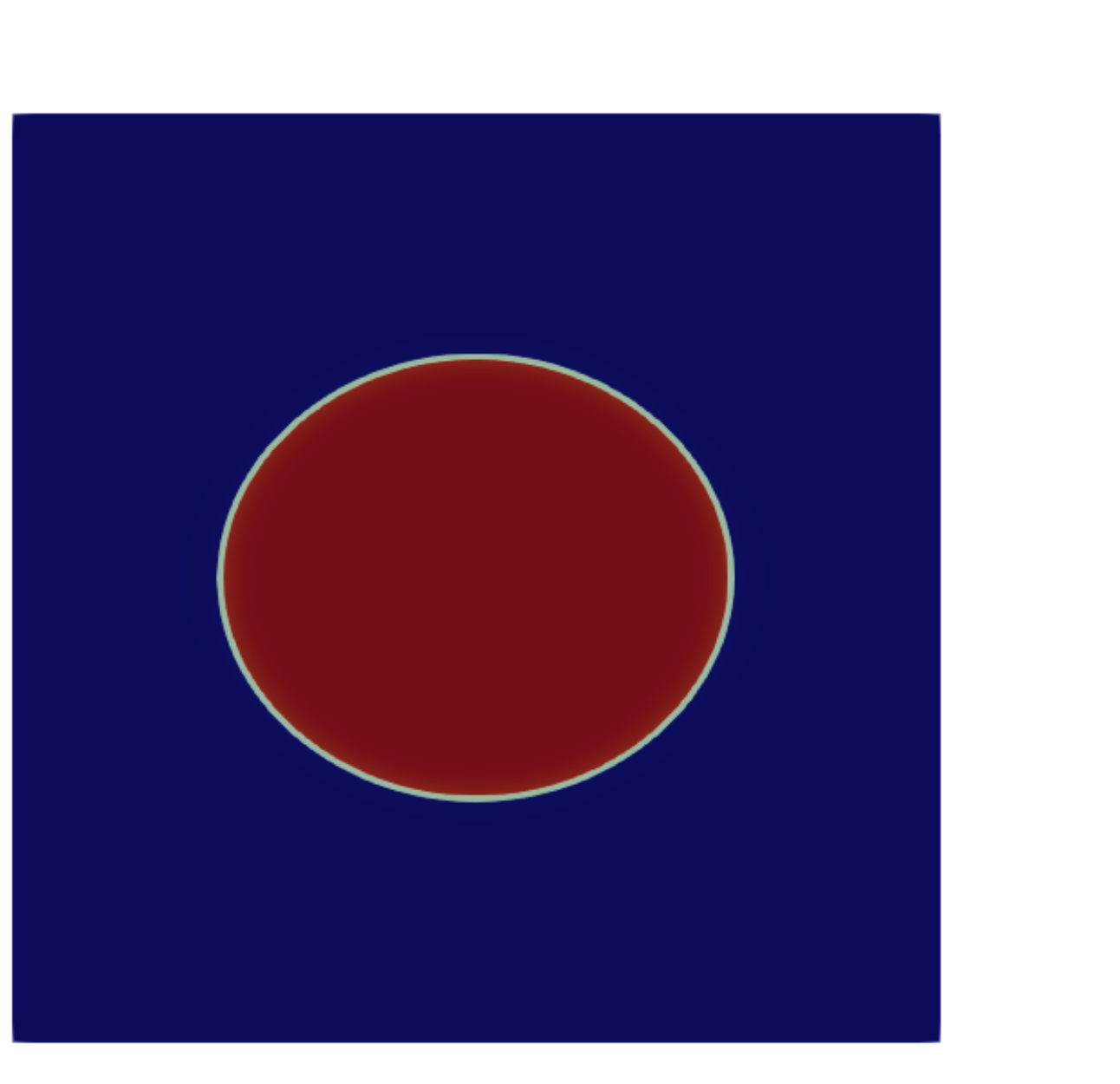}
                \caption{$Ca_E=0.5$}
                \label{fig:48}
            \end{subfigure}
            \begin{subfigure}[b]{0.28\linewidth}
                \includegraphics[width=\linewidth]{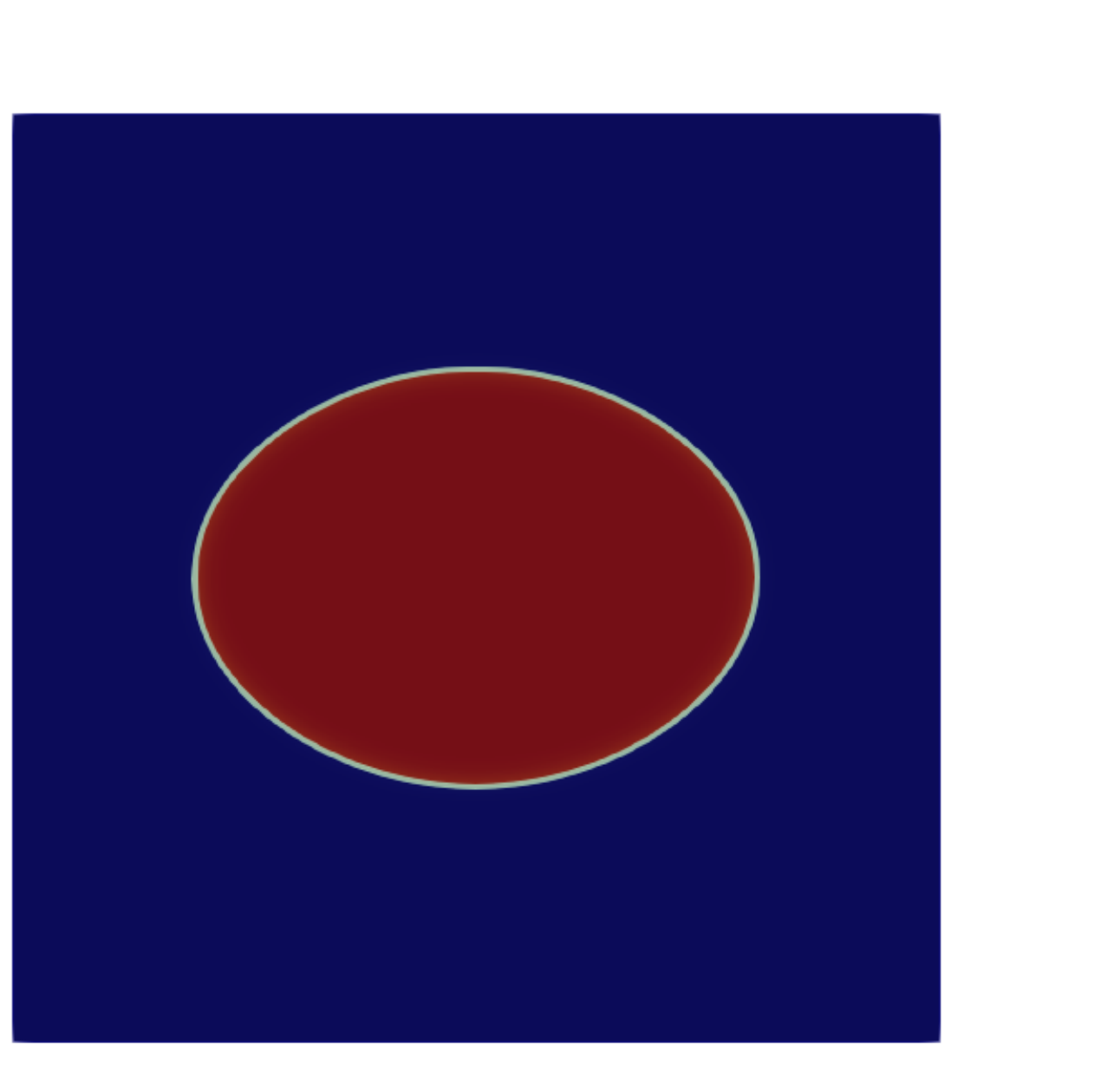}
                \caption{$Ca_E=1.5$}
                \label{fig:49}
            \end{subfigure}

            \begin{subfigure}[b]{0.28\linewidth}
                \includegraphics[width=\linewidth]{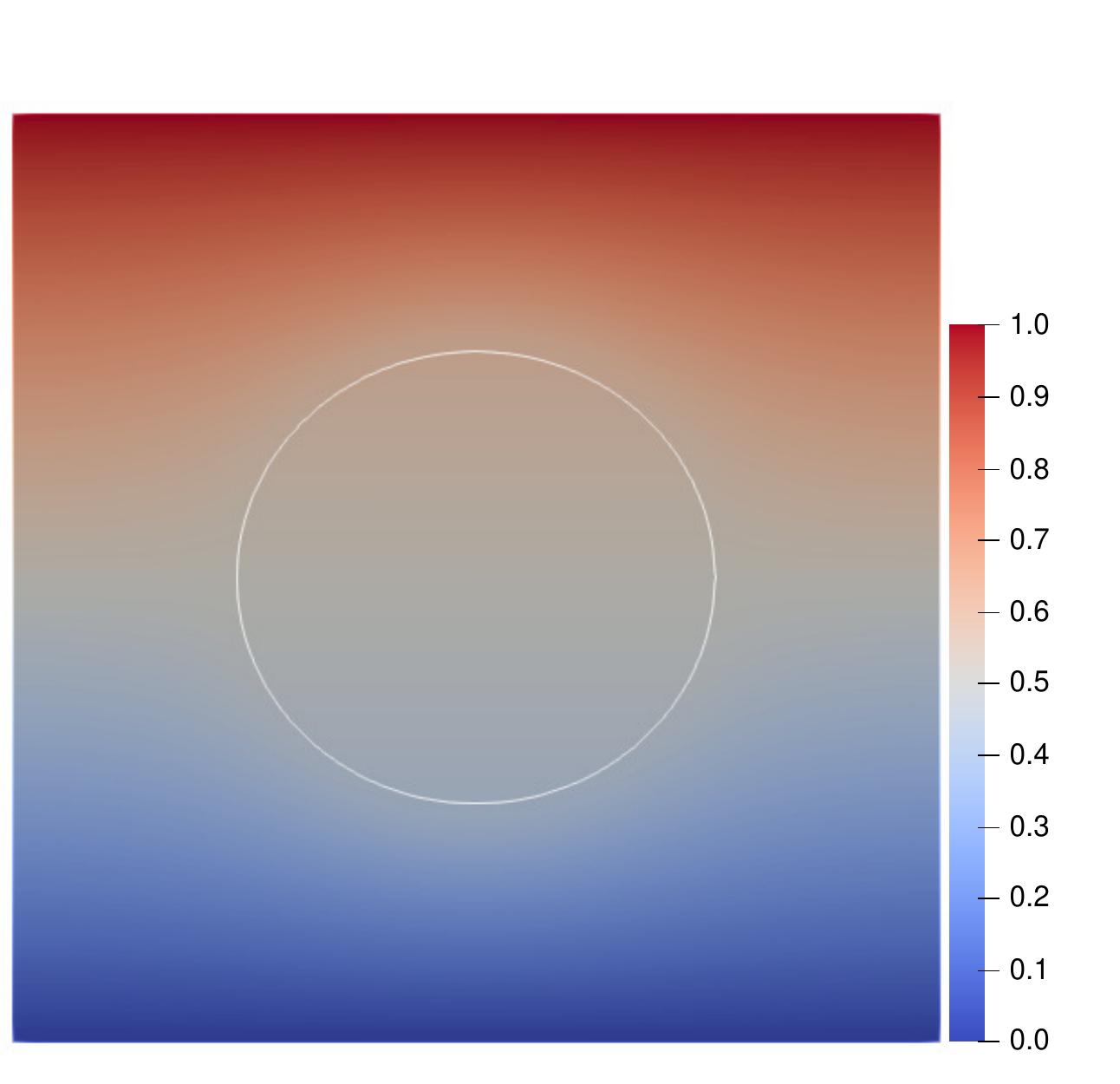}
                \caption{$Ca_E=0.1$}
                \label{fig:50}
            \end{subfigure}
            \begin{subfigure}[b]{0.28\linewidth}
                \includegraphics[width=\linewidth]{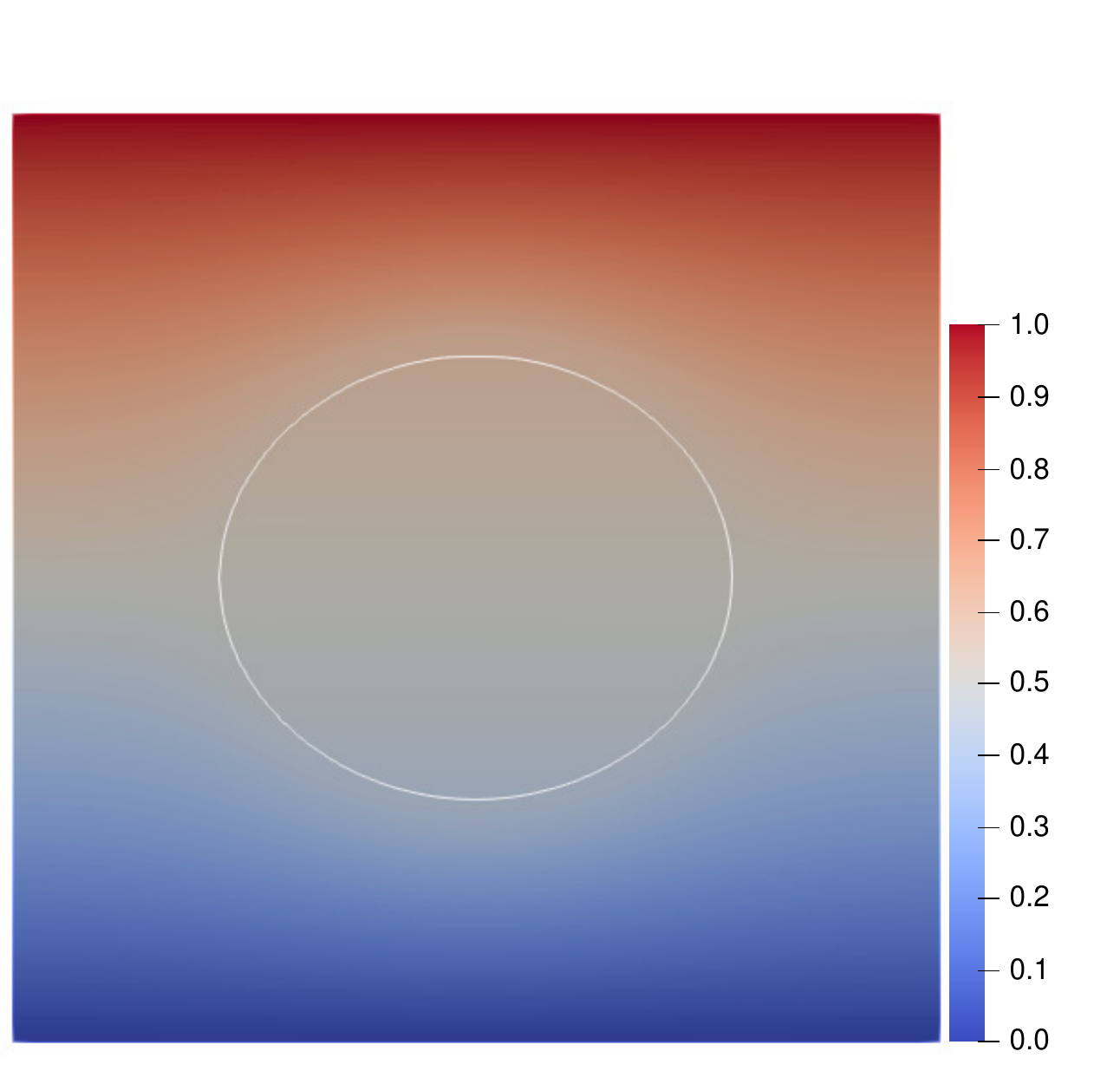}
                \caption{$Ca_E=0.5$}
                \label{fig:51}
            \end{subfigure}
            \begin{subfigure}[b]{0.28\linewidth}
                \includegraphics[width=\linewidth]{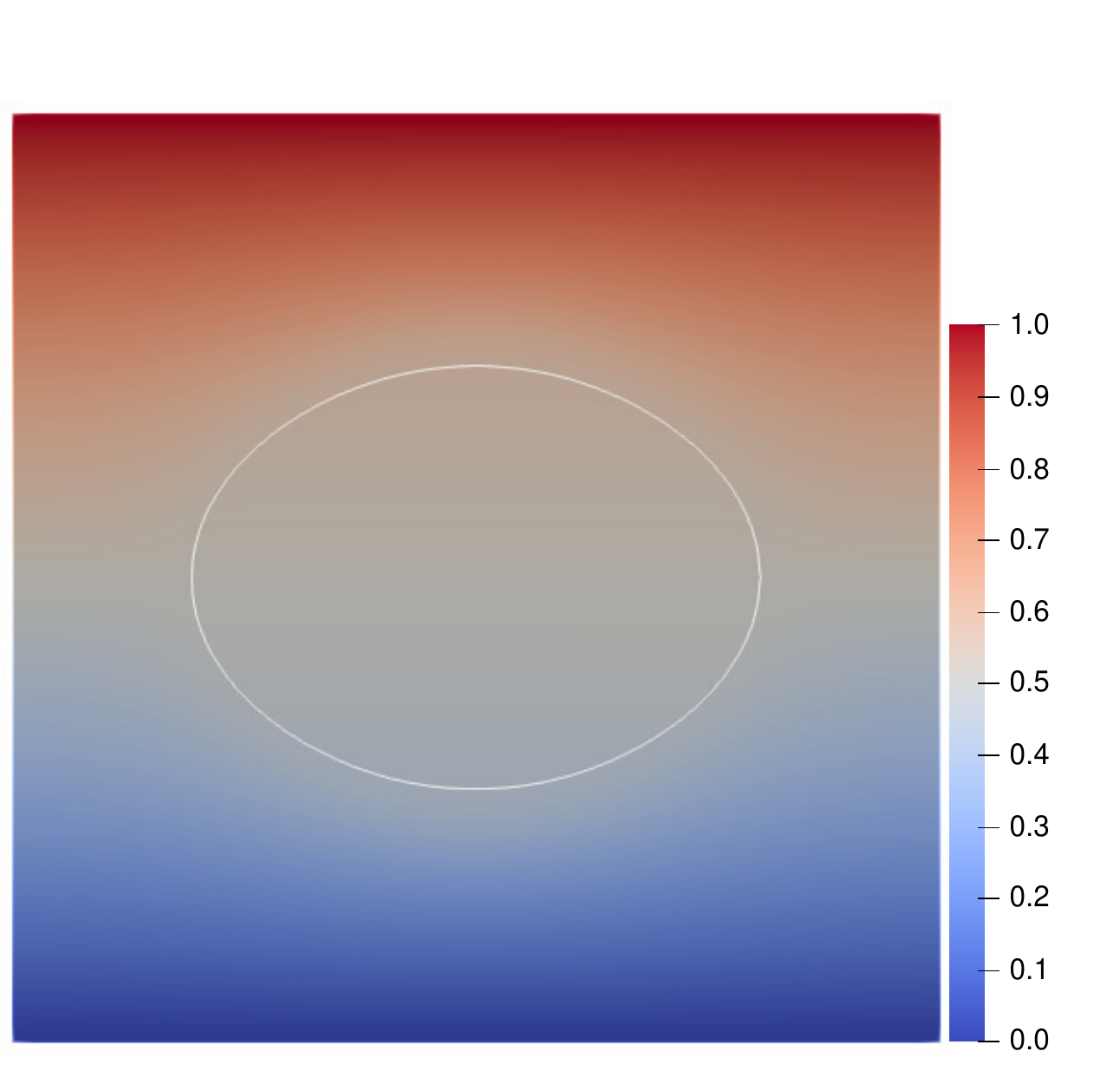}
                \caption{$Ca_E=1.5$}
                \label{fig:52}
            \end{subfigure}

            \begin{subfigure}[b]{0.28\linewidth}
                \includegraphics[width=\linewidth]{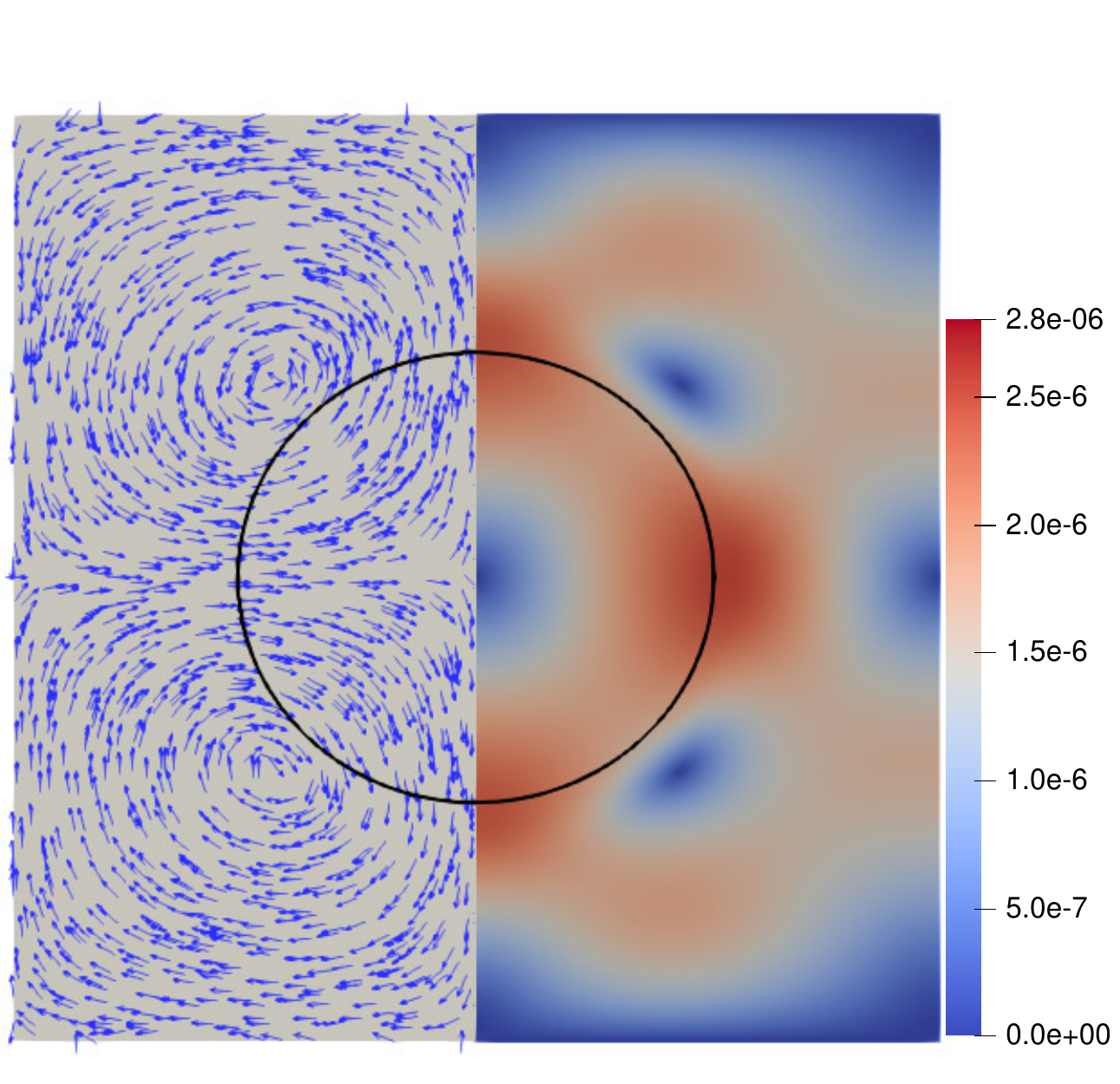}
                \caption{$Ca_E=0.1$}
            \end{subfigure}
            \begin{subfigure}[b]{0.28\linewidth}
                \includegraphics[width=\linewidth]{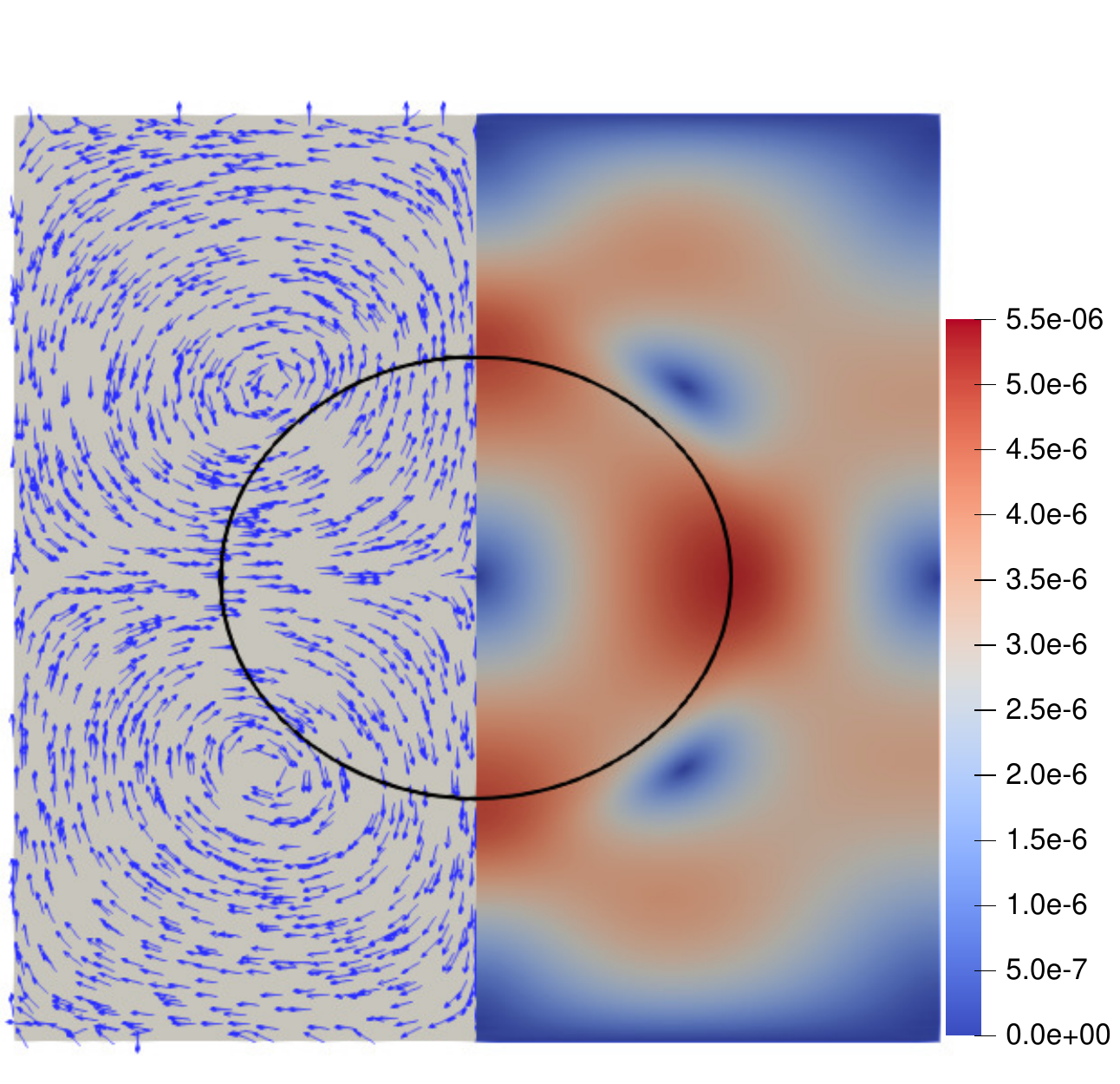}
                \caption{$Ca_E=0.5$}
            \end{subfigure}
            \begin{subfigure}[b]{0.28\linewidth}
                \includegraphics[width=\linewidth]{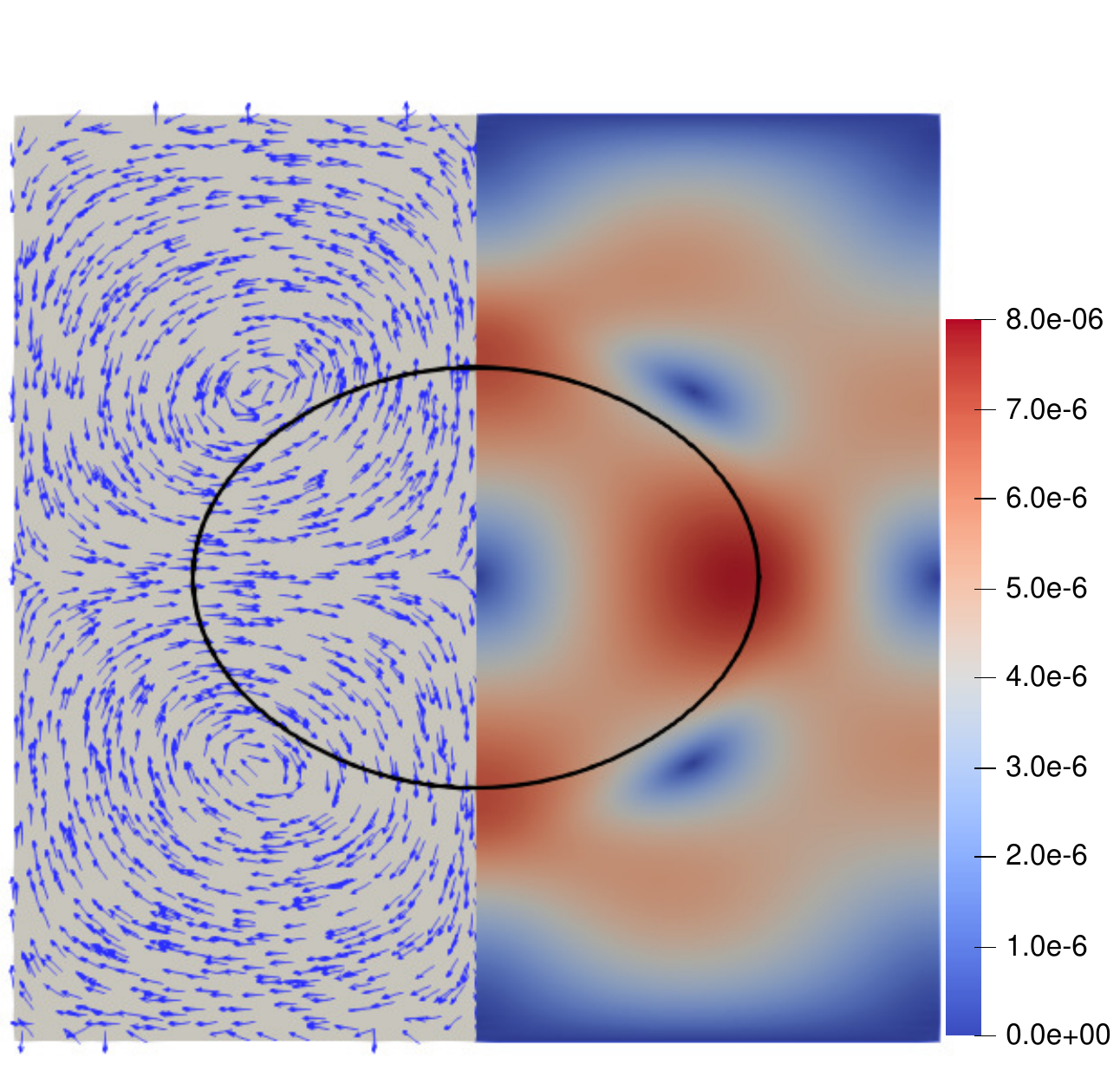}
                \caption{$Ca_E=1.5$}
            \end{subfigure}
            \caption{Phase field $\mbc^n$ (top), electric potential $\psi^n$ (middle), and velocity magnitude (bottom) for $Ca_E=0.1,0.5,1.5$.}
            \label{figure4.4.3}
        \end{figure}

        We next examine the effect of the electro-capillary number $Ca_E$ on droplet deformation.
        With the permittivity ratio fixed at $\eps_1/\eps_2 = 20$, the phase-field, electric potential, and velocity distributions are depicted in Fig.~\ref{figure4.4.3}.
        It is observed that the deformation degree decreases as $Ca_E$ is lowered, while it increases as $Ca_E$ is raised.
         These trends are qualitatively consistent with the leading-order deformation relation \eqref{4.3}. For the larger values of $Ca_E$, the small-deformation formula should not be interpreted as an exact quantitative prediction.

        \subsection{Ternary spinodal decomposition}
        We   investigate the effect of electrohydrodynamics on ternary spinodal decomposition. The initial configuration is taken as a homogeneous ternary mixture perturbed by a small random fluctuation, with the initial data prescribed as
        $$\mbu^0=\mathbf{0},\quad p^0=0,\quad c_i^0=
\frac{\varphi_i}{
\varphi_1+
\varphi_2+
\varphi_3}\ (i=1,2,3),\quad \psi^0=0,\quad
\rho_e^0=0,$$
        where $\varphi_i = 0.5 + 0.001\,\text{rand}(\mathbf{x})$, and $\text{rand}(\mathbf{x})$ denotes a random number drawn from a standard normal distribution. 

\begin{figure}[htbp]
            \centering
            \begin{subfigure}[b]{0.24\linewidth}
                \includegraphics[width=\linewidth]{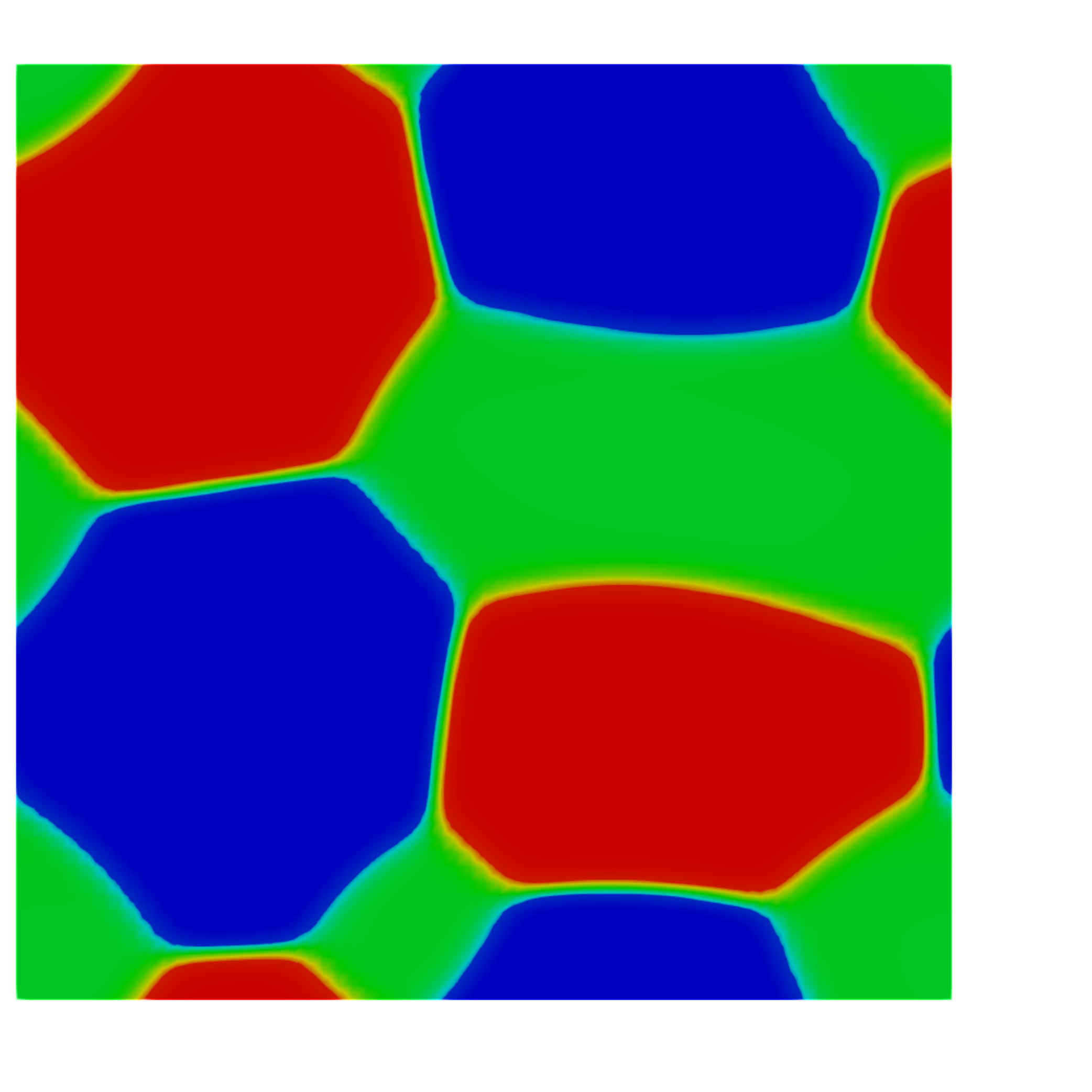}
                \caption{$t=25$}
                \label{fig:61}
            \end{subfigure}
            \begin{subfigure}[b]{0.24\linewidth}
                \includegraphics[width=\linewidth]{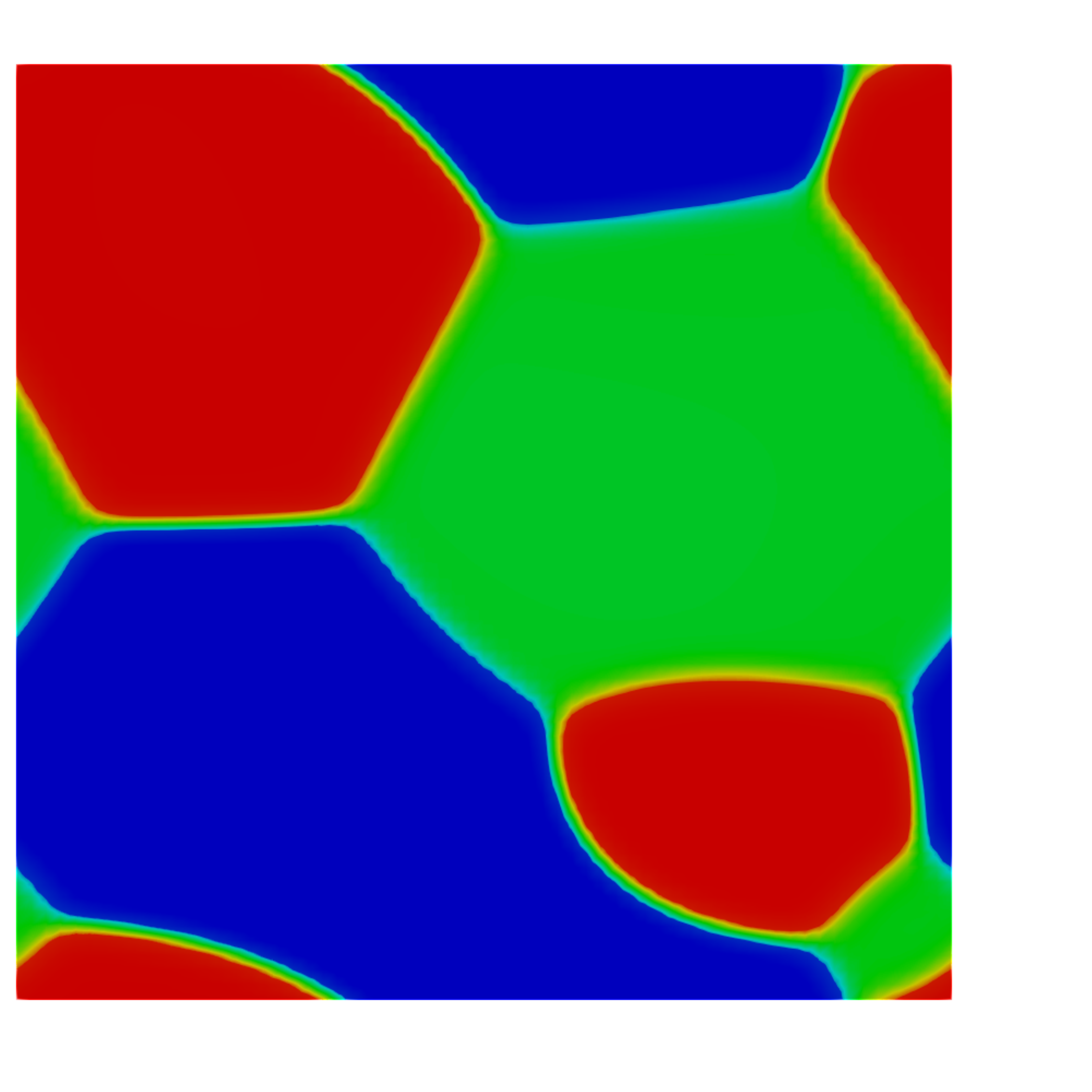}
                \caption{$t=50$}
                \label{fig:62}
            \end{subfigure}
            \begin{subfigure}[b]{0.24\linewidth}
                \includegraphics[width=\linewidth]{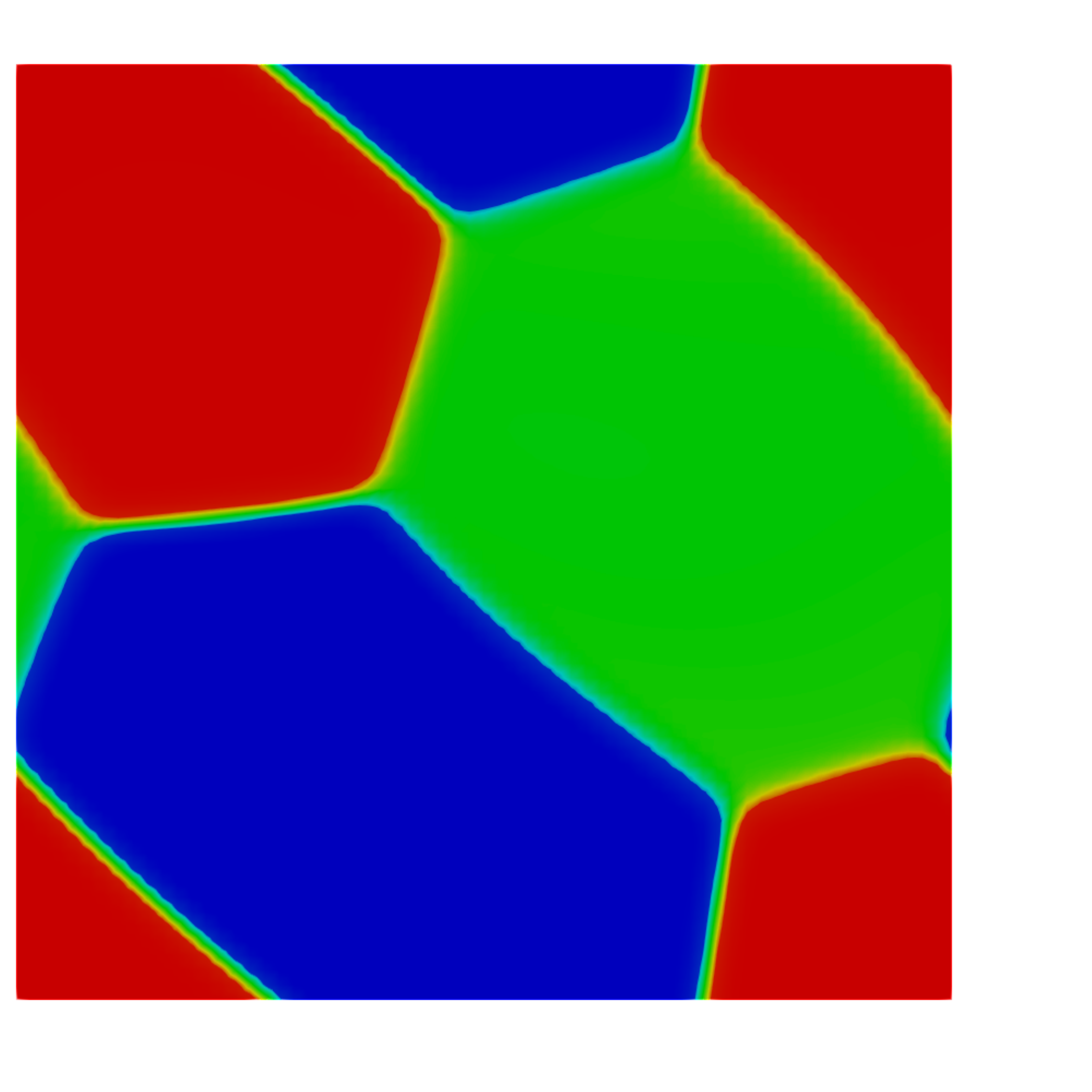}
                \caption{$t=75$}
                \label{fig:63}
            \end{subfigure}
            \begin{subfigure}[b]{0.24\linewidth}
                \includegraphics[width=\linewidth]{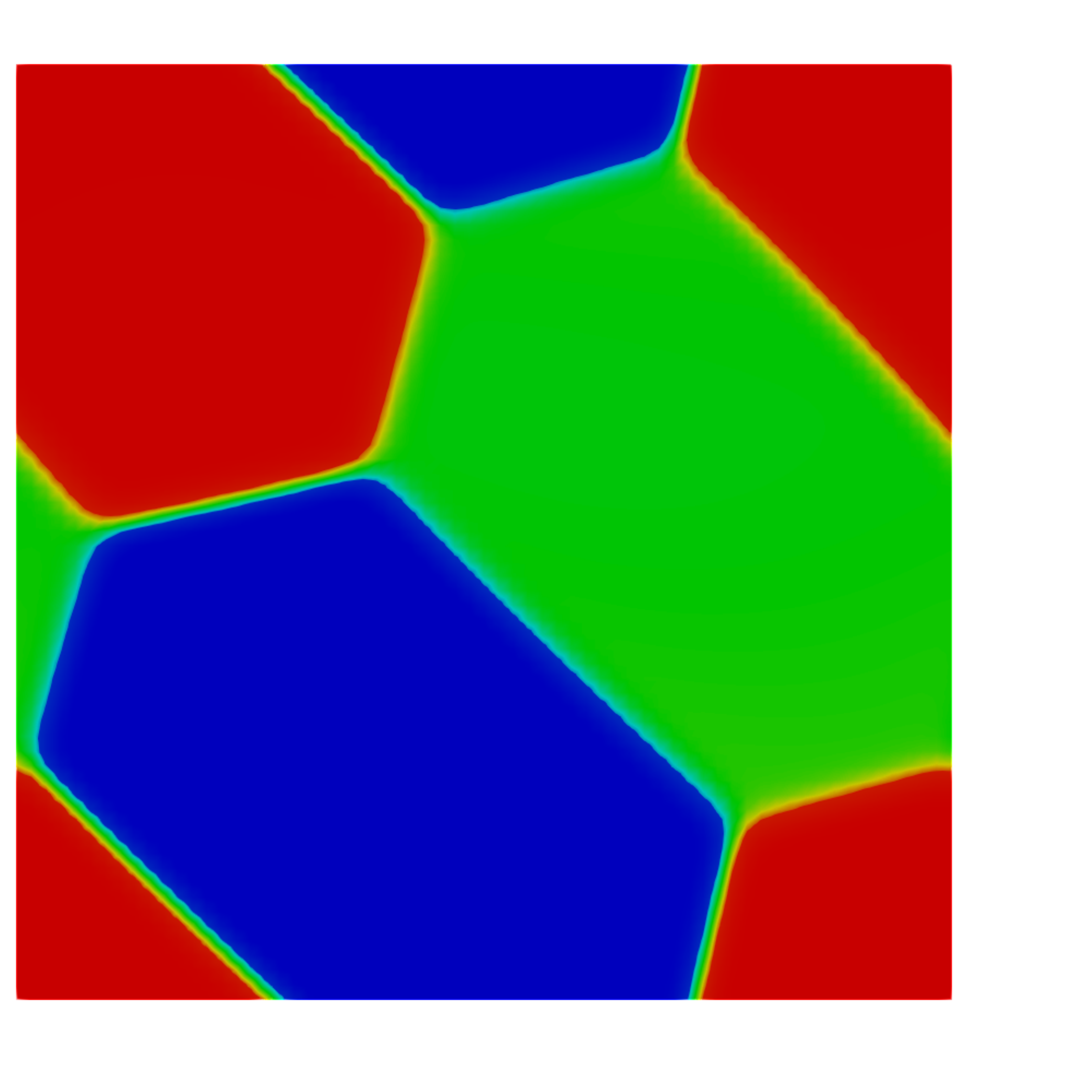}
                \caption{$t=100$}
                \label{fig:64}
            \end{subfigure}

            \begin{subfigure}[b]{0.24\linewidth}
                \includegraphics[width=\linewidth]{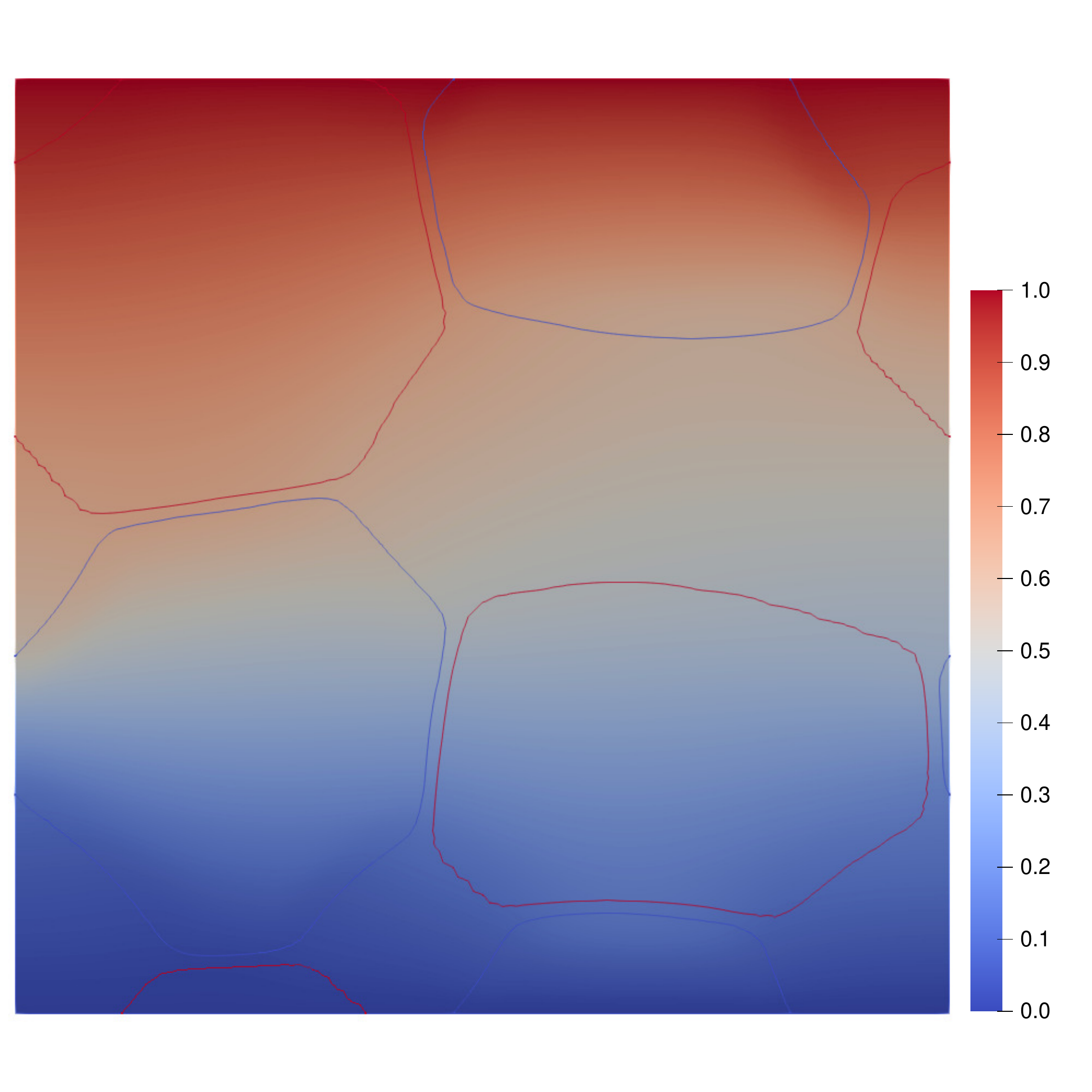}
                \caption{$t=25$}
                \label{fig:65}
            \end{subfigure}
            \begin{subfigure}[b]{0.24\linewidth}
                \includegraphics[width=\linewidth]{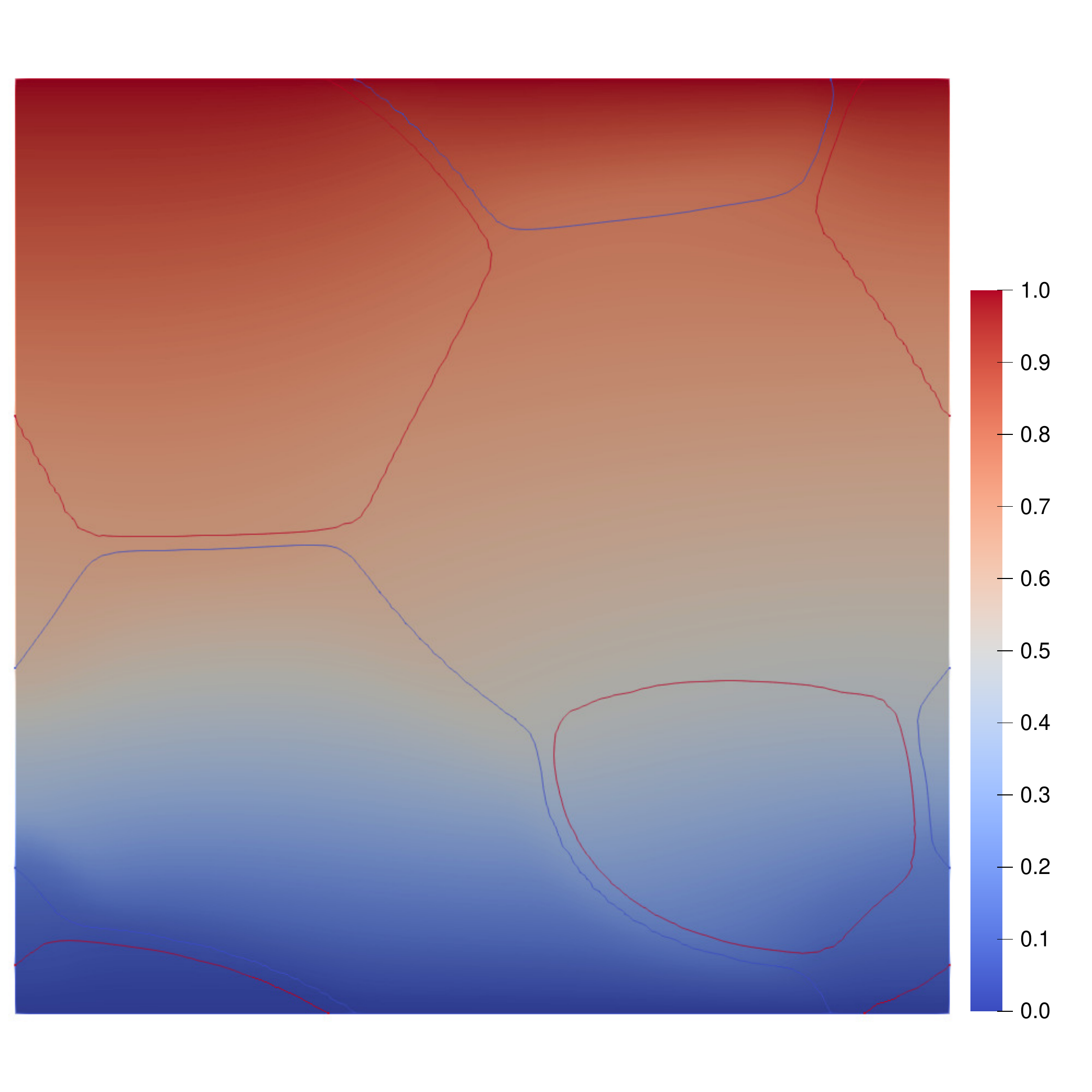}
                \caption{$t=50$}
                \label{fig:66}
            \end{subfigure}
            \begin{subfigure}[b]{0.24\linewidth}
                \includegraphics[width=\linewidth]{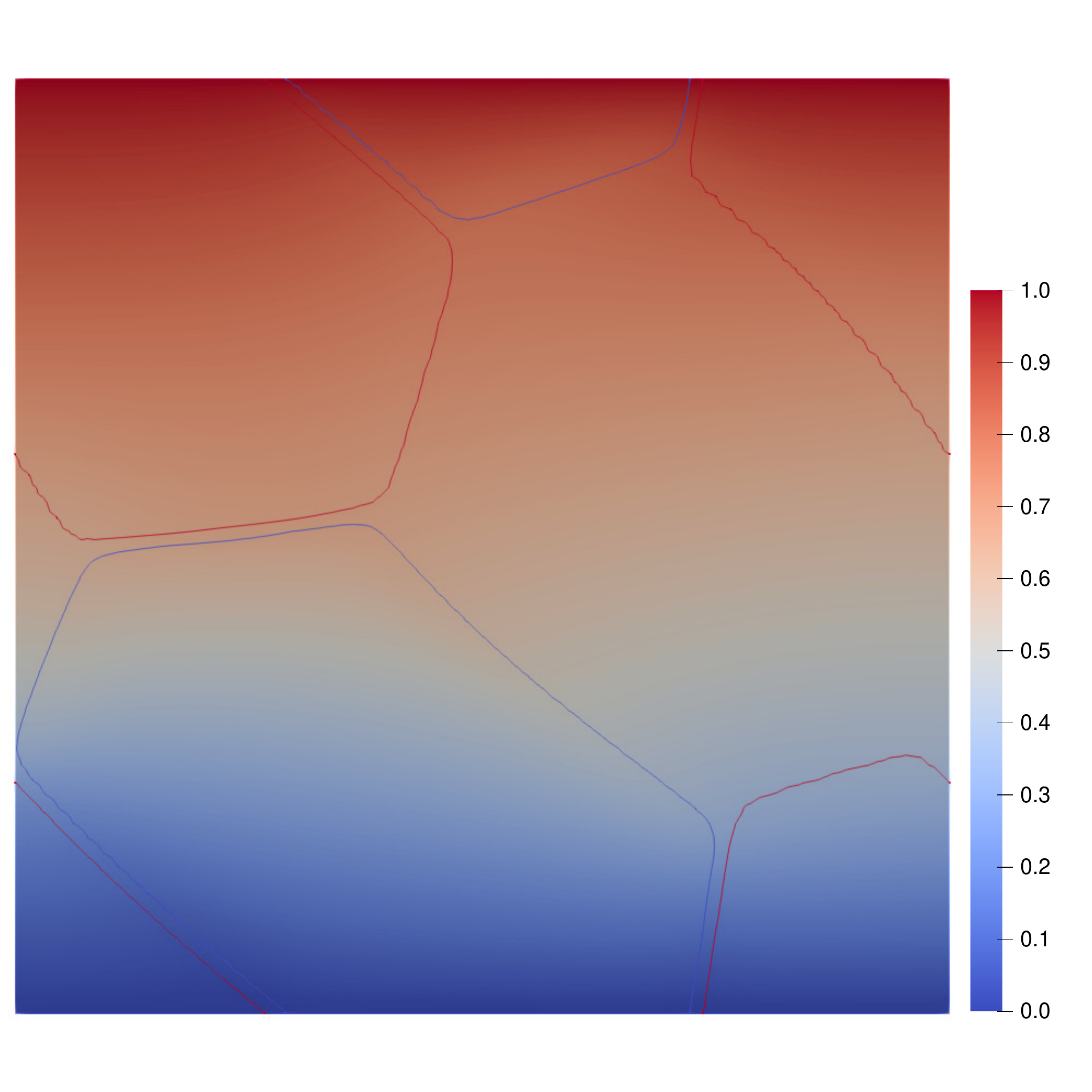}
                \caption{$t=75$}
                \label{fig:67}
            \end{subfigure}
            \begin{subfigure}[b]{0.24\linewidth}
                \includegraphics[width=\linewidth]{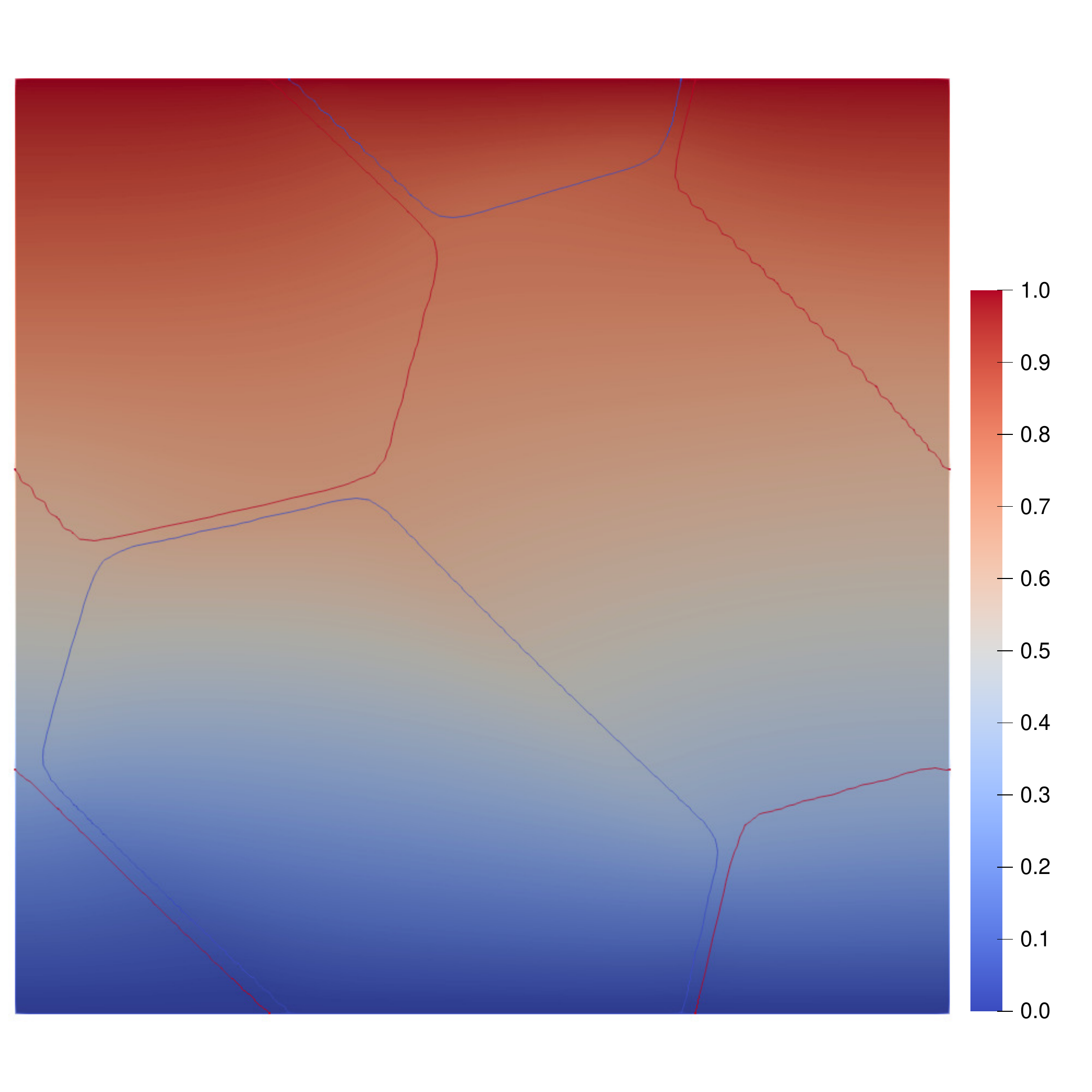}
                \caption{$t=100$}
                \label{fig:68}
            \end{subfigure}
            \caption{Phase field (upper), and electric potential (lower) of the ternary spinodal decomposition with  $Ca_E=0.001$ in 2D.}
            \label{figure4.5.1}

        \end{figure}

\begin{figure}[htbp]
            \centering
            \begin{subfigure}[b]{0.24\linewidth}
                \includegraphics[width=\linewidth]{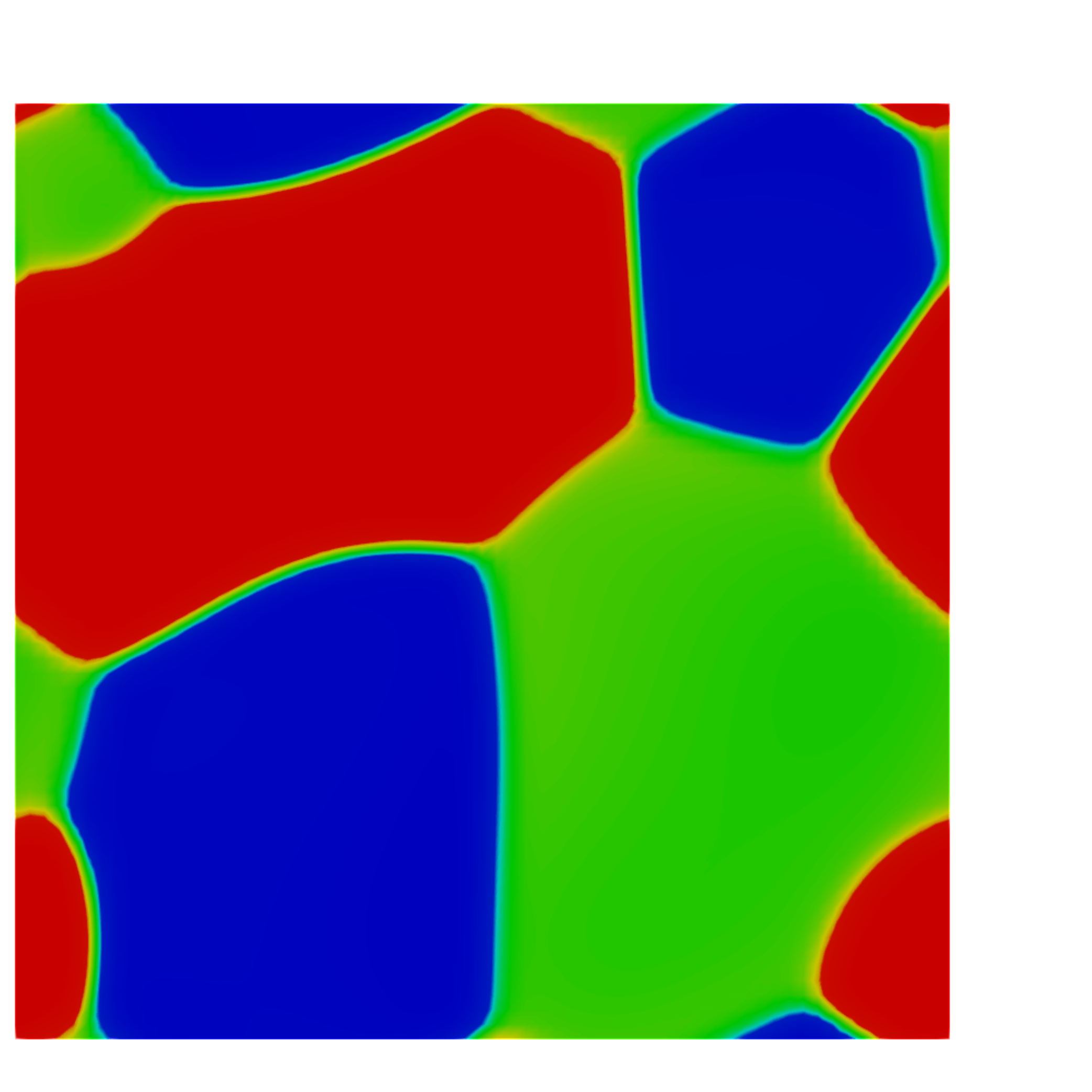}
                \caption{$t=25$}
                \label{fig:80}
            \end{subfigure}
            \begin{subfigure}[b]{0.24\linewidth}
                \includegraphics[width=\linewidth]{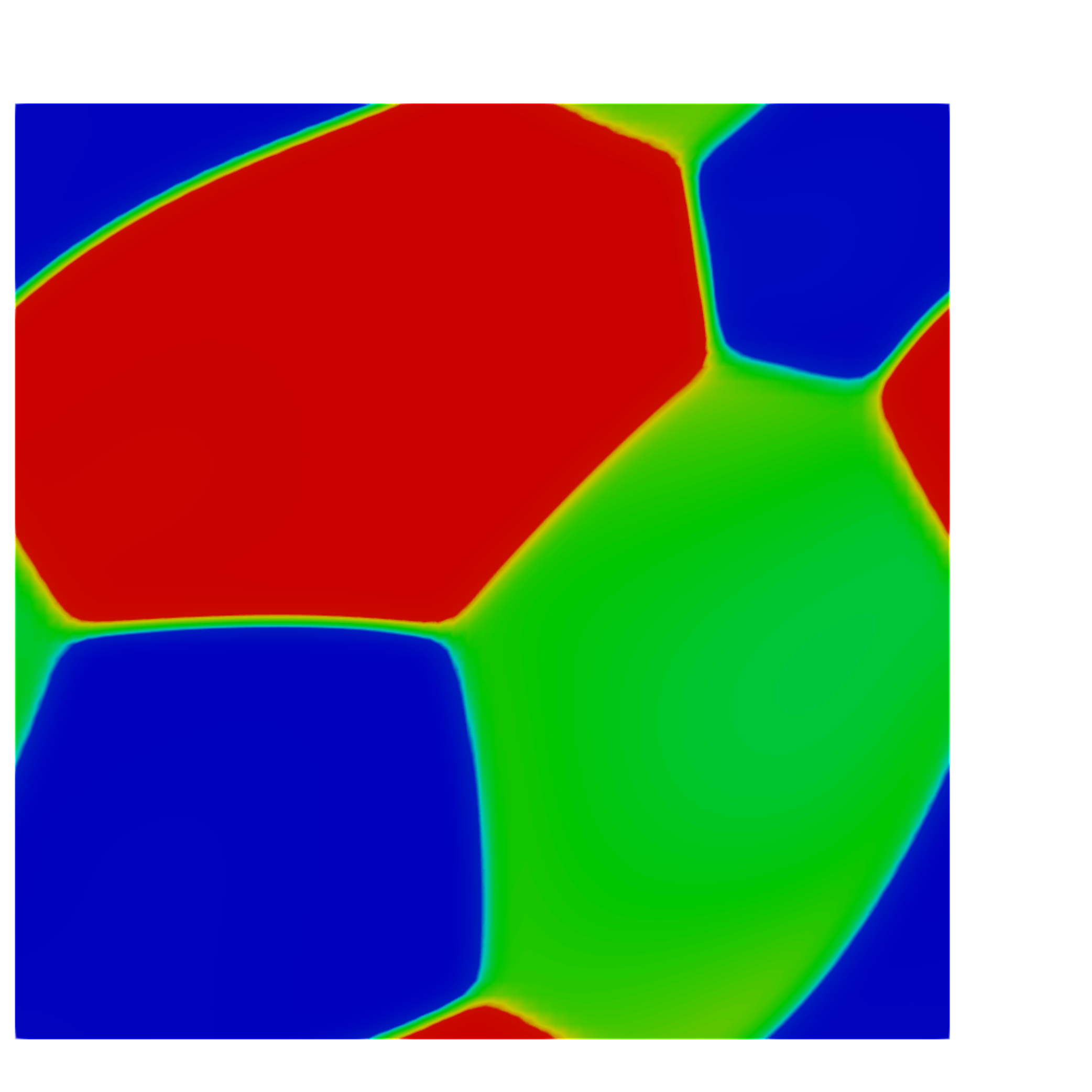}
                \caption{$t=50$}
                \label{fig:81}
            \end{subfigure}
            \begin{subfigure}[b]{0.24\linewidth}
                \includegraphics[width=\linewidth]{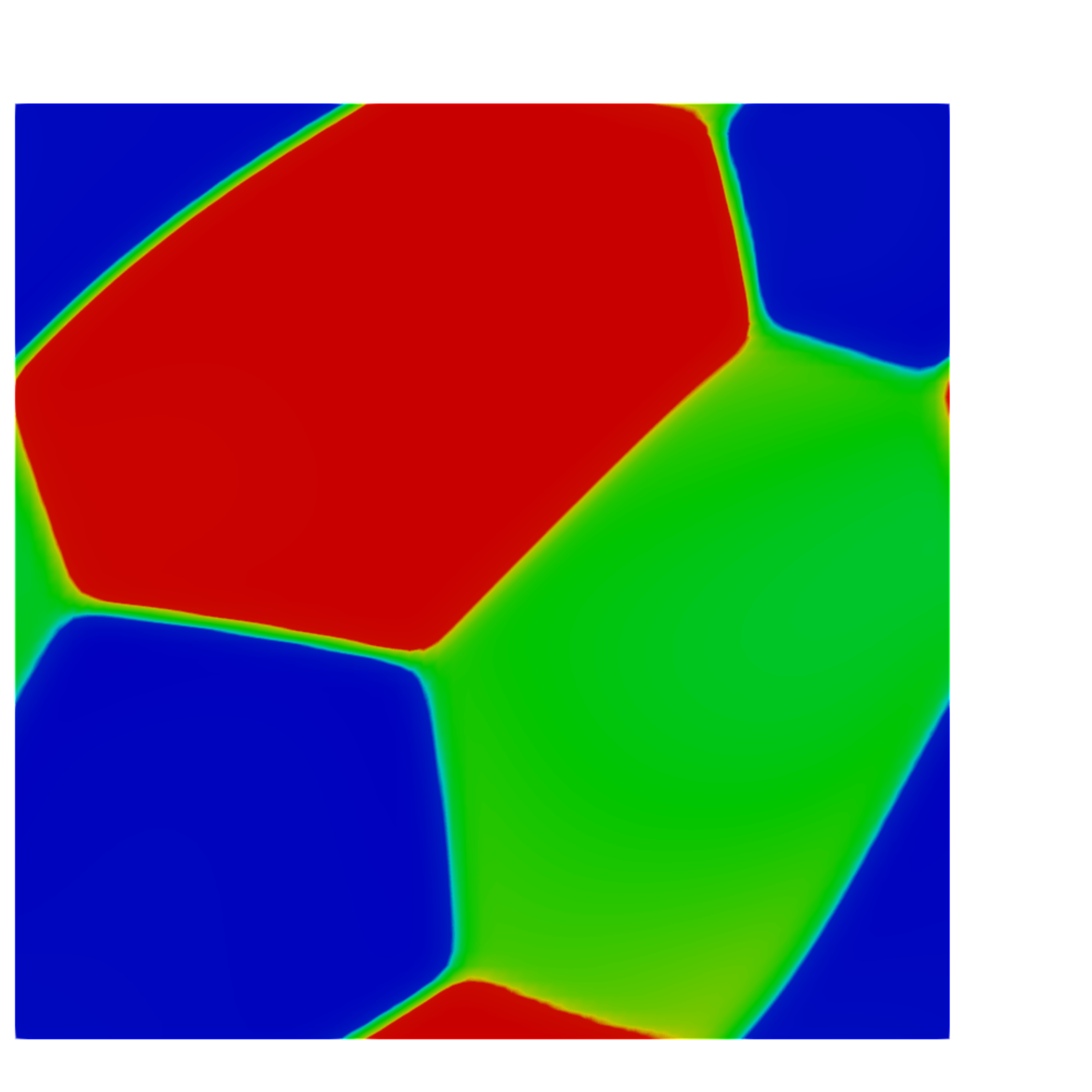}
                \caption{$t=75$}
                \label{fig:82}
            \end{subfigure}
            \begin{subfigure}[b]{0.24\linewidth}
                \includegraphics[width=\linewidth]{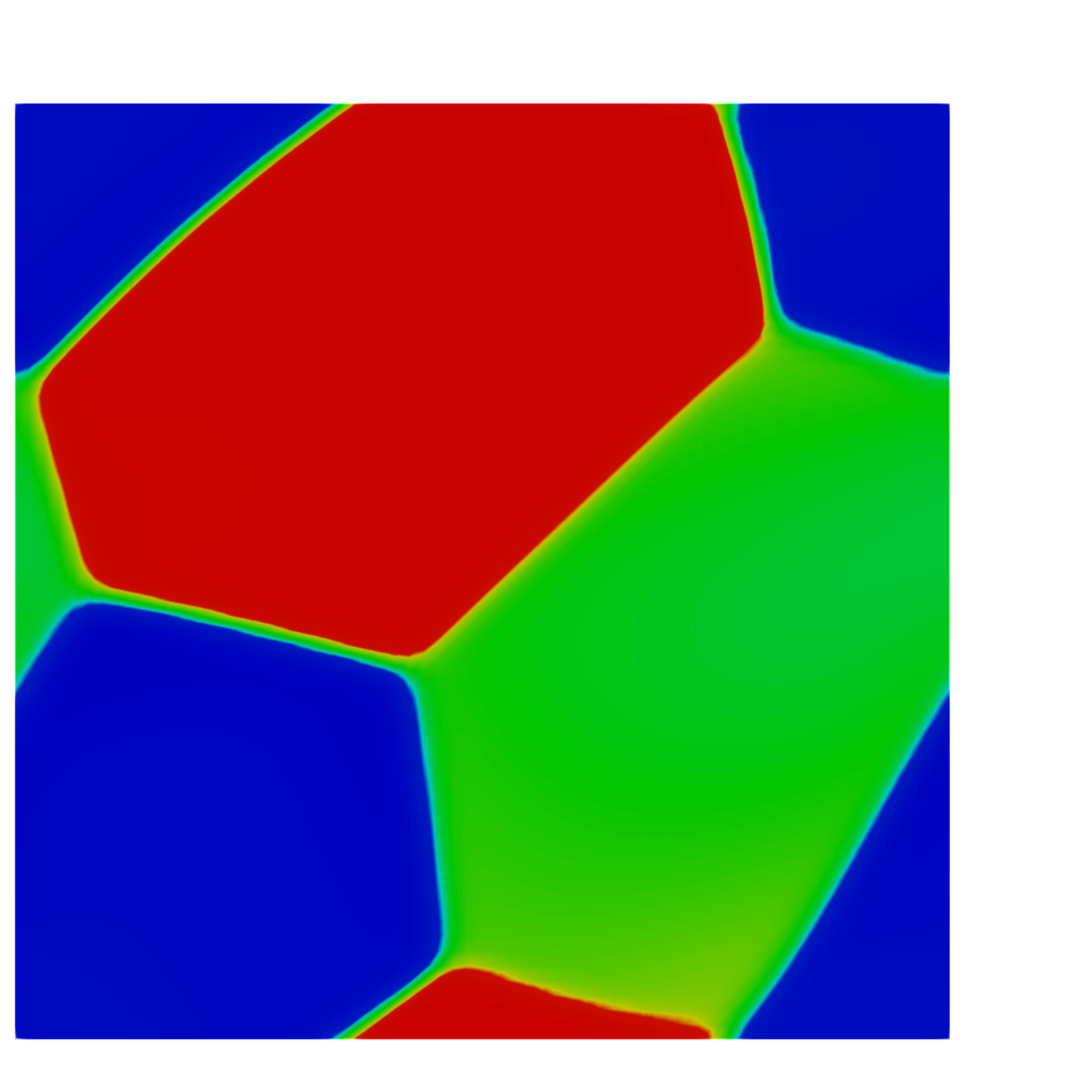}
                \caption{$t=100$}
                \label{fig:83}
            \end{subfigure}

            \begin{subfigure}[b]{0.24\linewidth}
                \includegraphics[width=\linewidth]{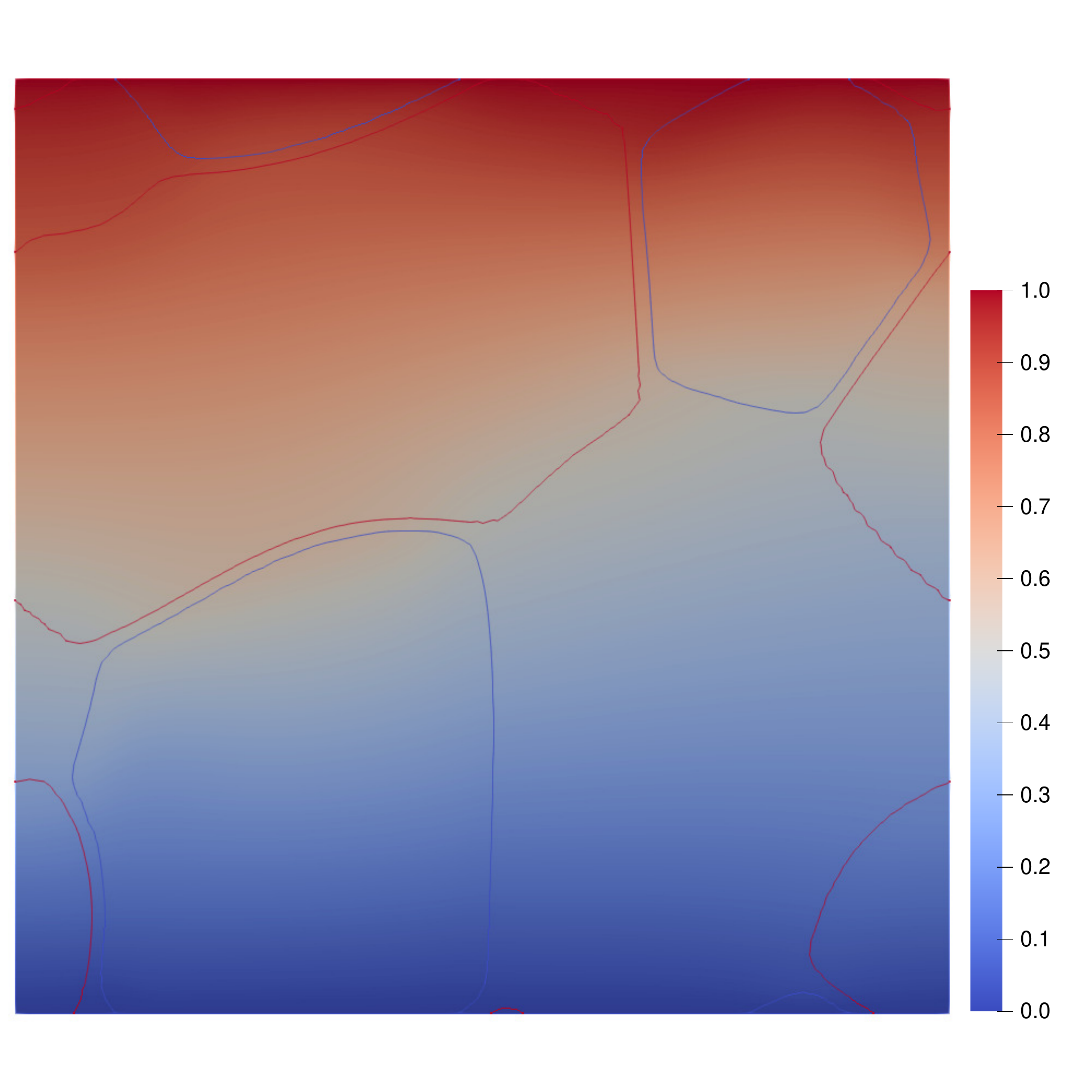}
                \caption{$t=25$}
                \label{fig:84}
            \end{subfigure}
            \begin{subfigure}[b]{0.24\linewidth}
                \includegraphics[width=\linewidth]{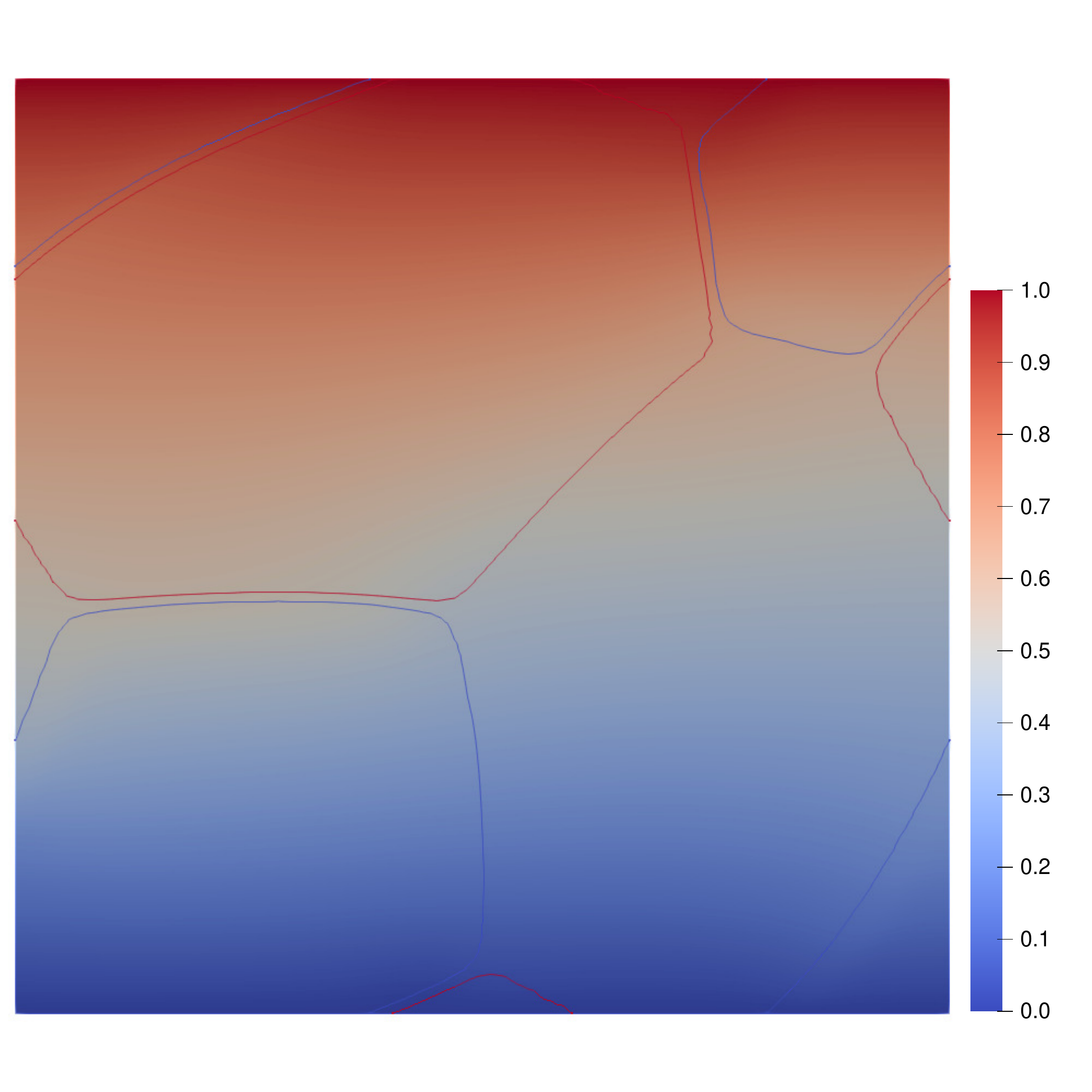}
                \caption{$t=50$}
                \label{fig:85}
            \end{subfigure}
            \begin{subfigure}[b]{0.24\linewidth}
                \includegraphics[width=\linewidth]{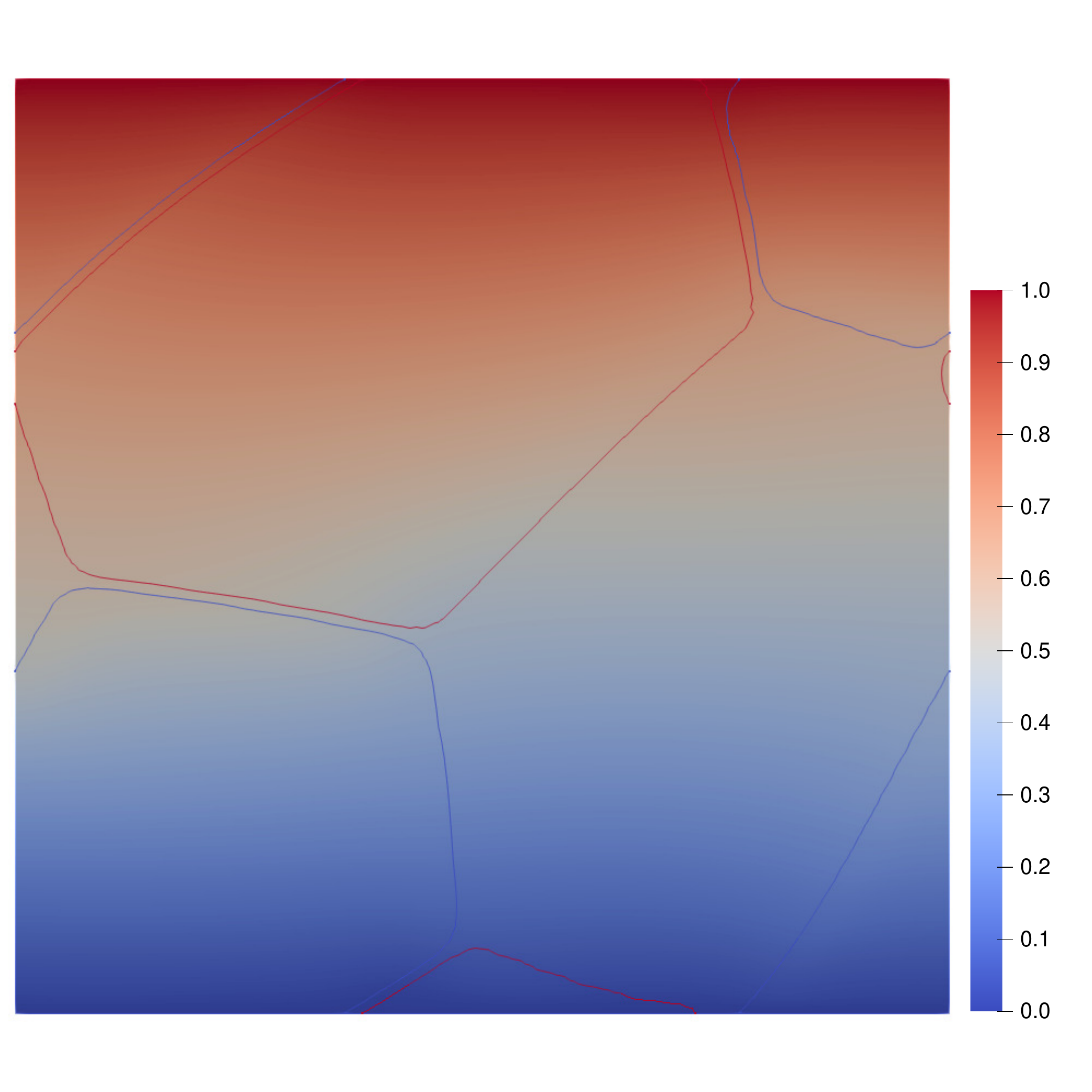}
                \caption{$t=75$}
                \label{fig:86}
            \end{subfigure}
            \begin{subfigure}[b]{0.24\linewidth}
                \includegraphics[width=\linewidth]{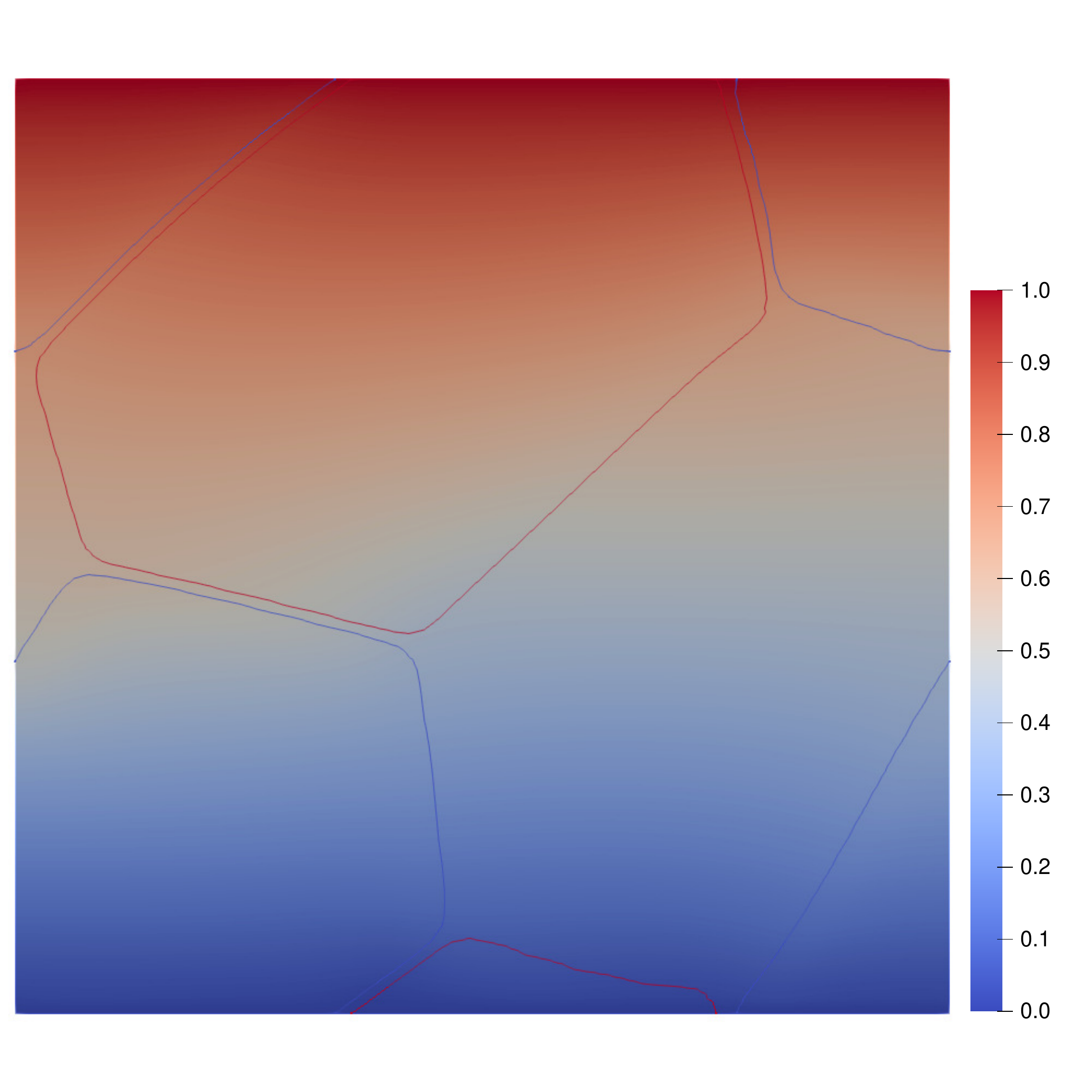}
                \caption{$t=100$}
                \label{fig:87}
            \end{subfigure}
            \caption{Phase field (upper), and electric potential (lower) of the ternary spinodal decomposition with  $Ca_E=0.01$ in 2D.}
            \label{figure4.5.2}
        \end{figure}

\begin{figure}[htbp]
            \centering
                \begin{subfigure}[b]{0.24\linewidth}
                    \includegraphics[width=\linewidth]{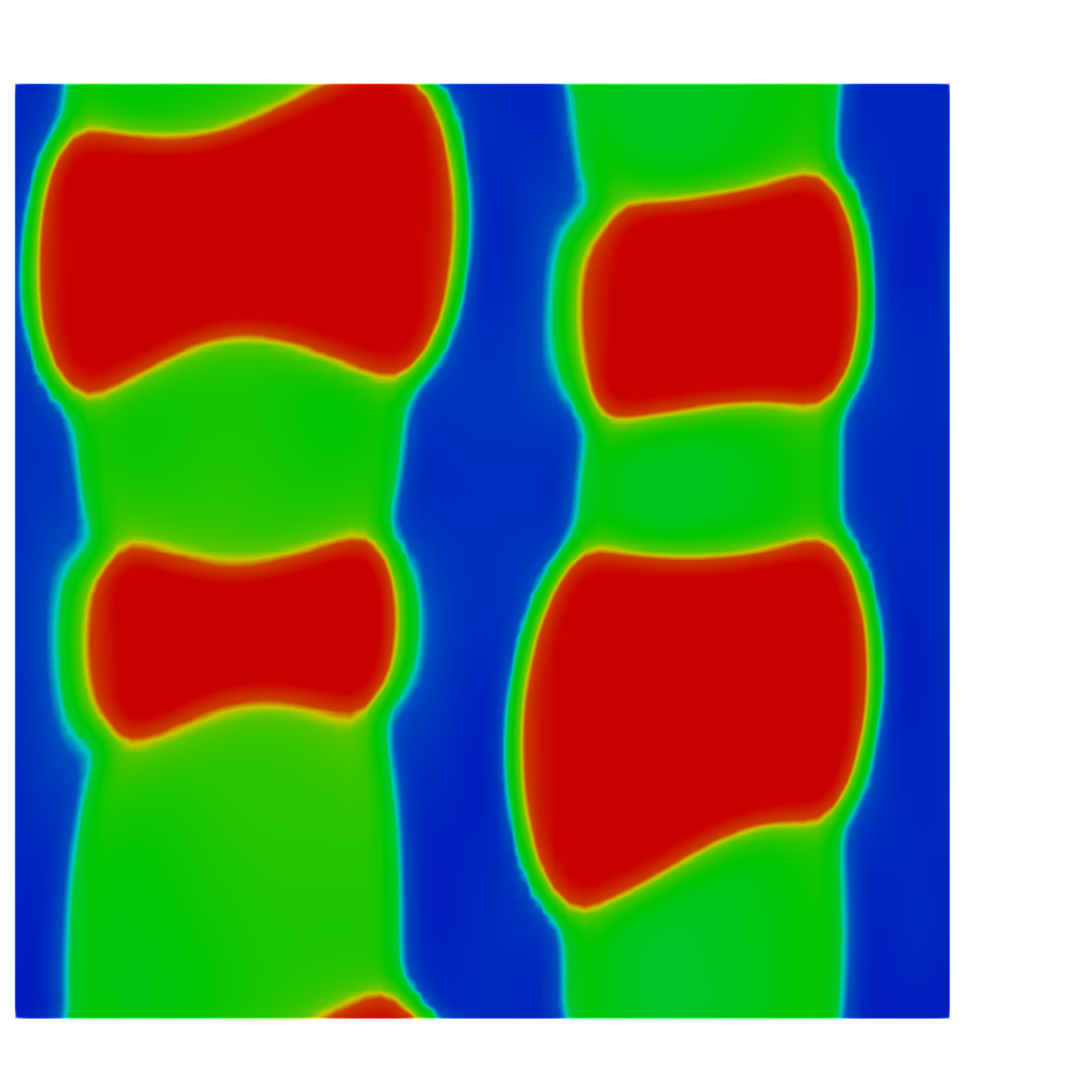}
                    \caption{$t=7.5$}
                    \label{fig:100}
                \end{subfigure}
                \begin{subfigure}[b]{0.24\linewidth}
                    \includegraphics[width=\linewidth]{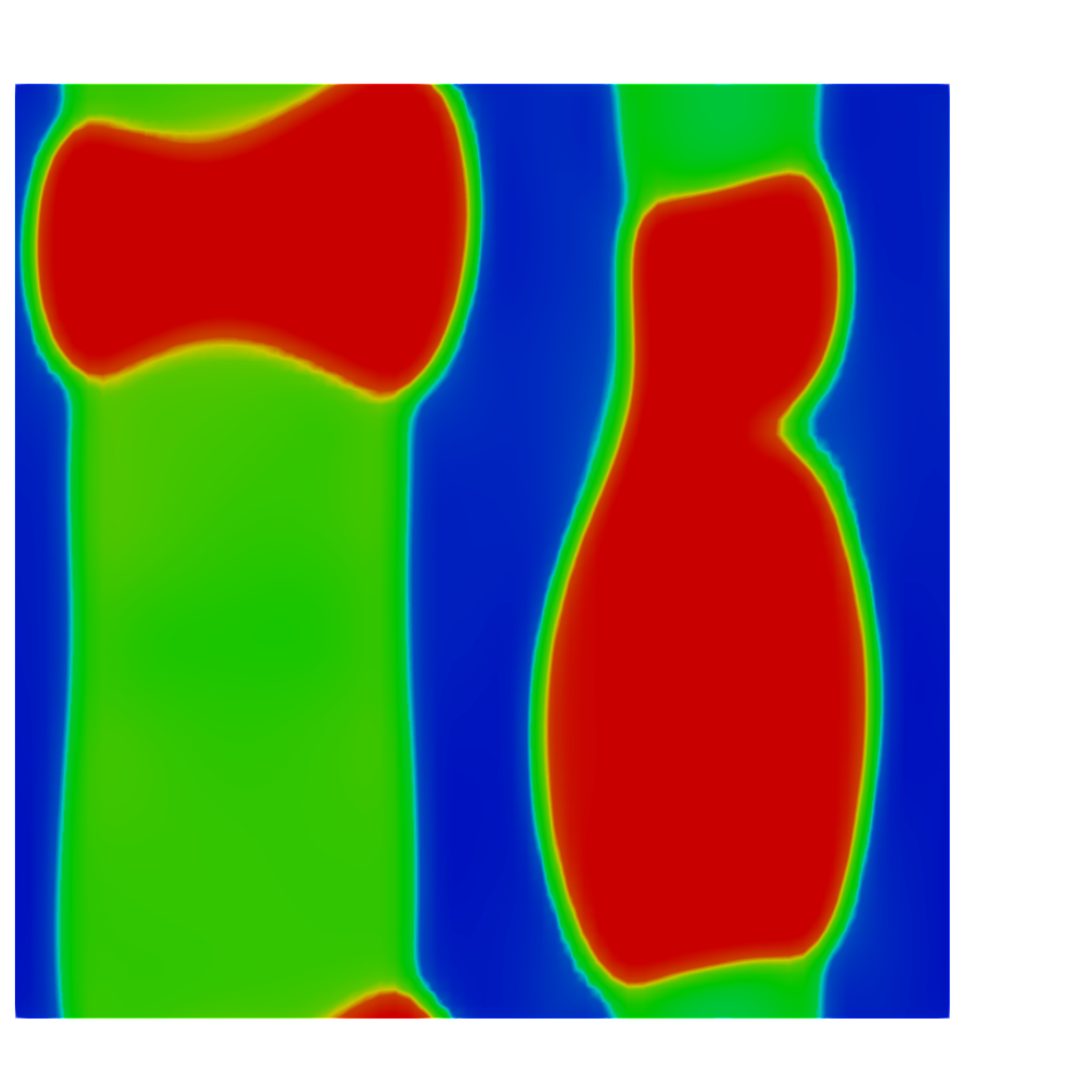}
                    \caption{$t=15$}
                    \label{fig:101}
                \end{subfigure}
                \begin{subfigure}[b]{0.24\linewidth}
                    \includegraphics[width=\linewidth]{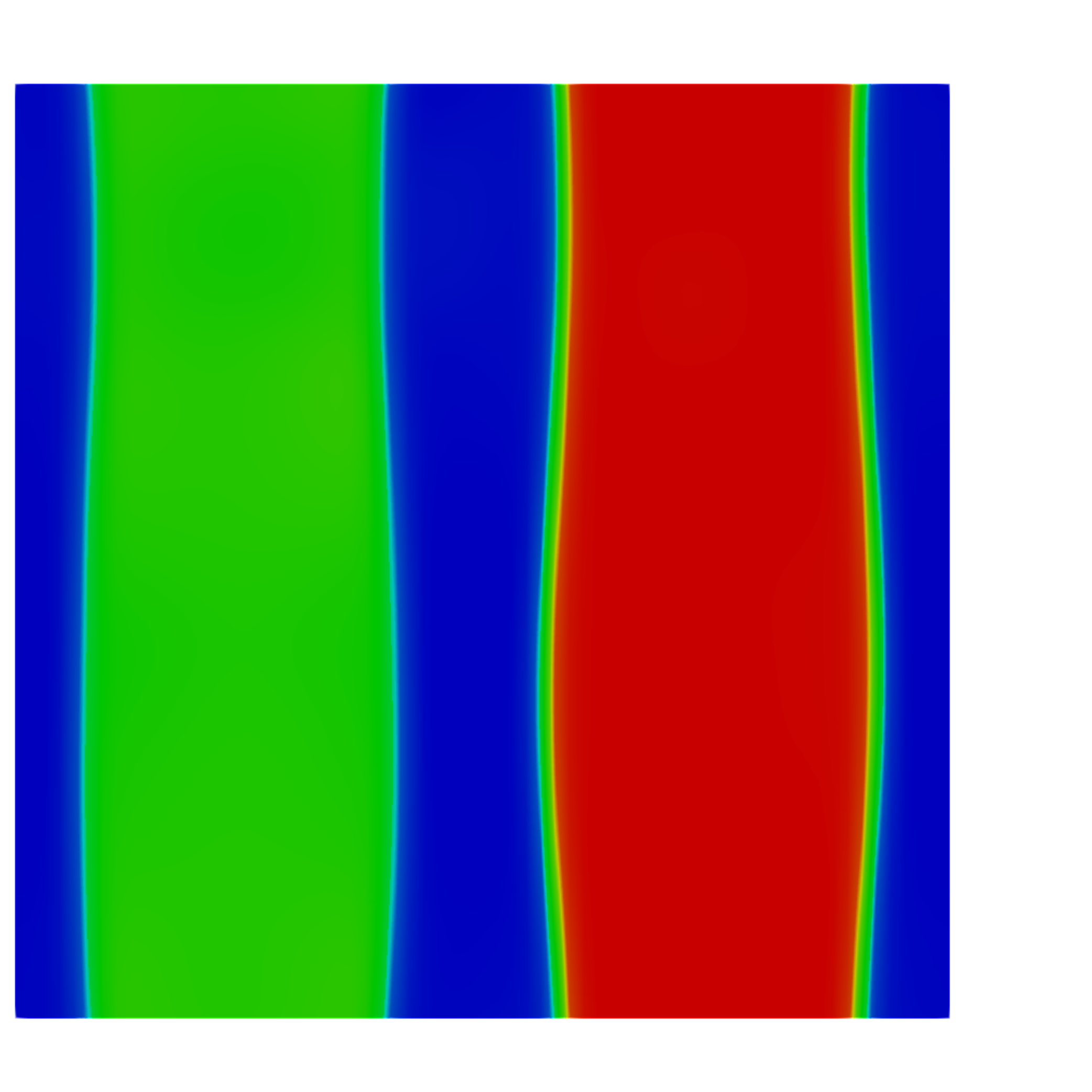}
                    \caption{$t=30$}
                    \label{fig:102}
                \end{subfigure}
                \begin{subfigure}[b]{0.24\linewidth}
                    \includegraphics[width=\linewidth]{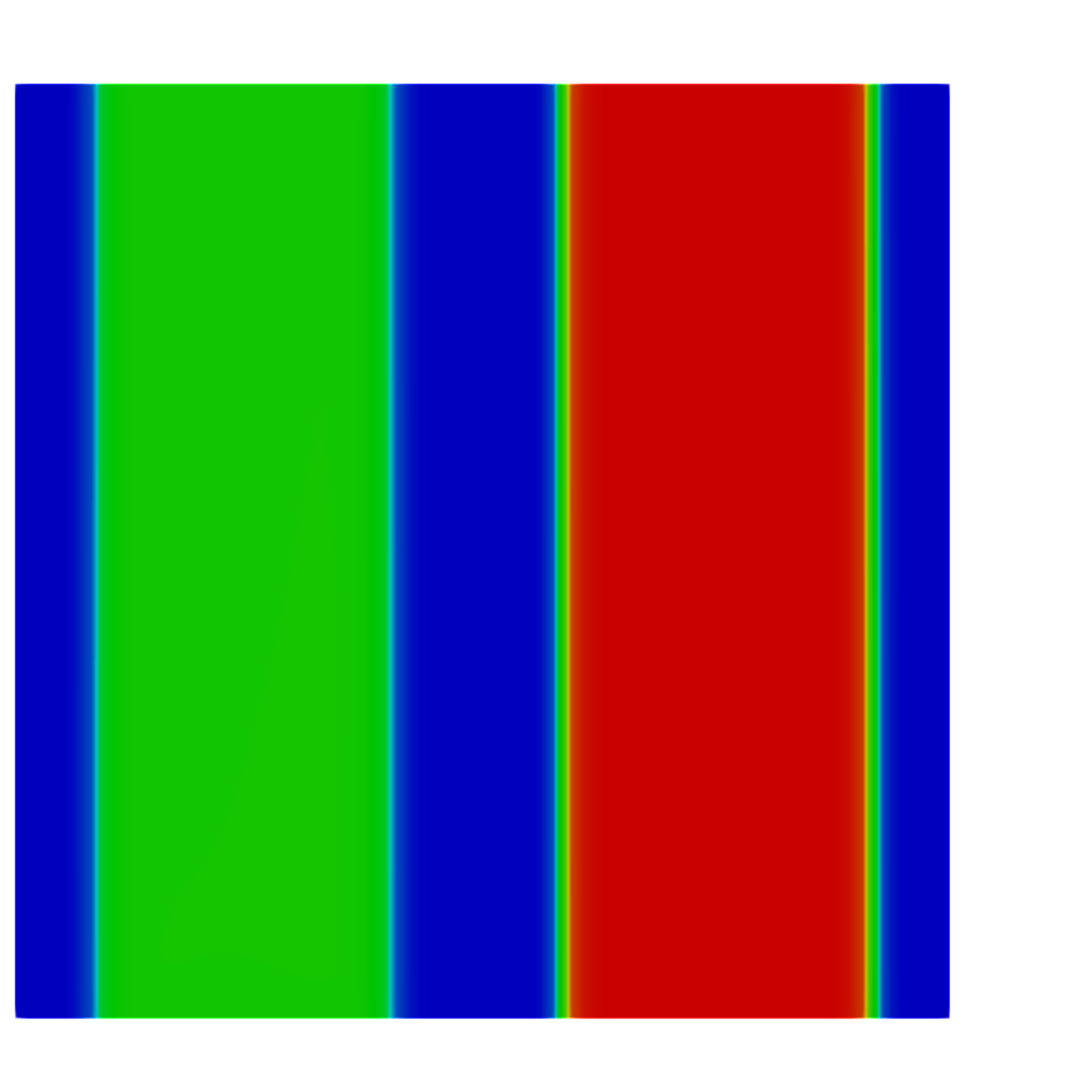}
                    \caption{$t=100$}
                    \label{fig:103}
                \end{subfigure}

                \begin{subfigure}[b]{0.24\linewidth}
                    \includegraphics[width=\linewidth]{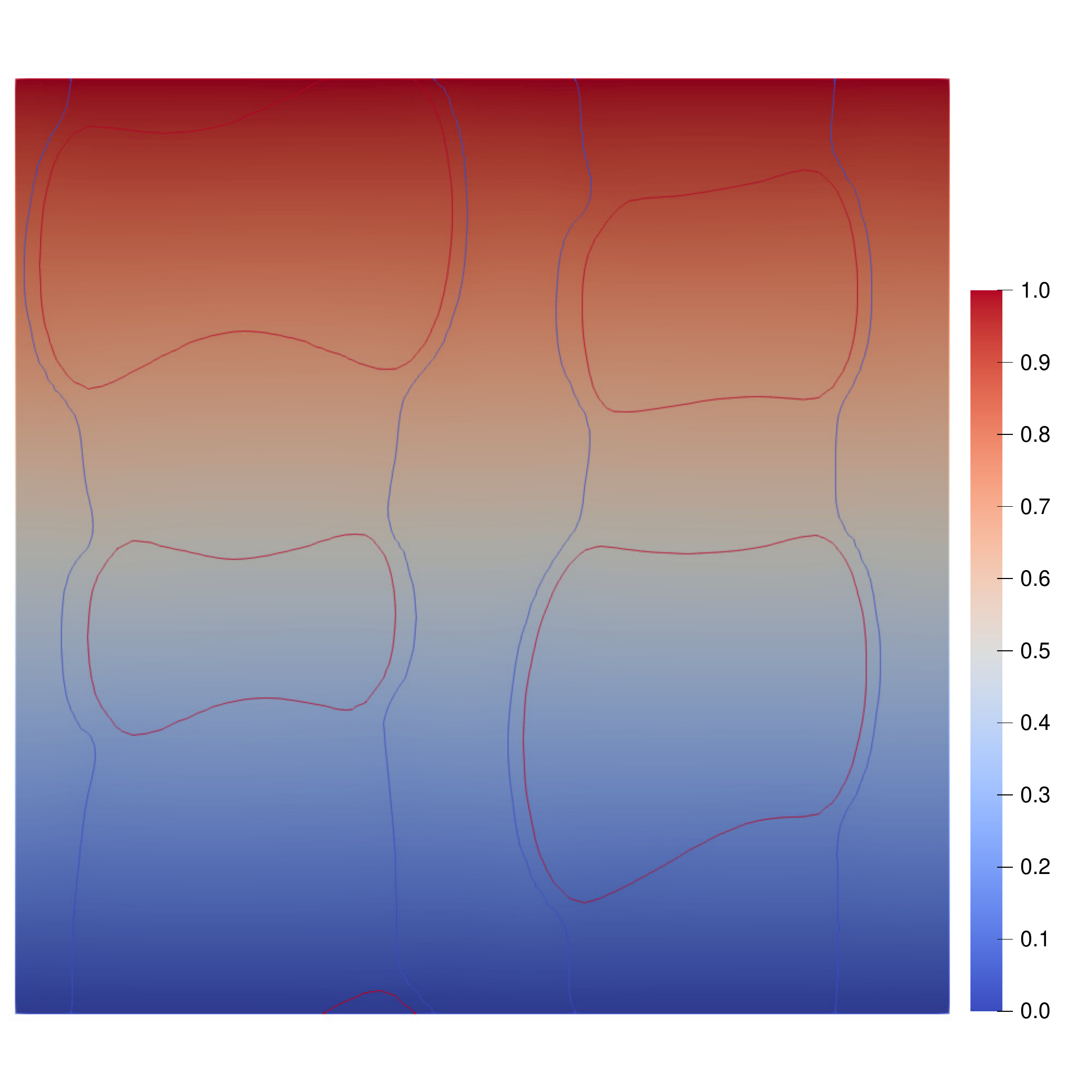}
                    \caption{$t=7.5$}
                    \label{fig:104}
                \end{subfigure}
                \begin{subfigure}[b]{0.24\linewidth}
                    \includegraphics[width=\linewidth]{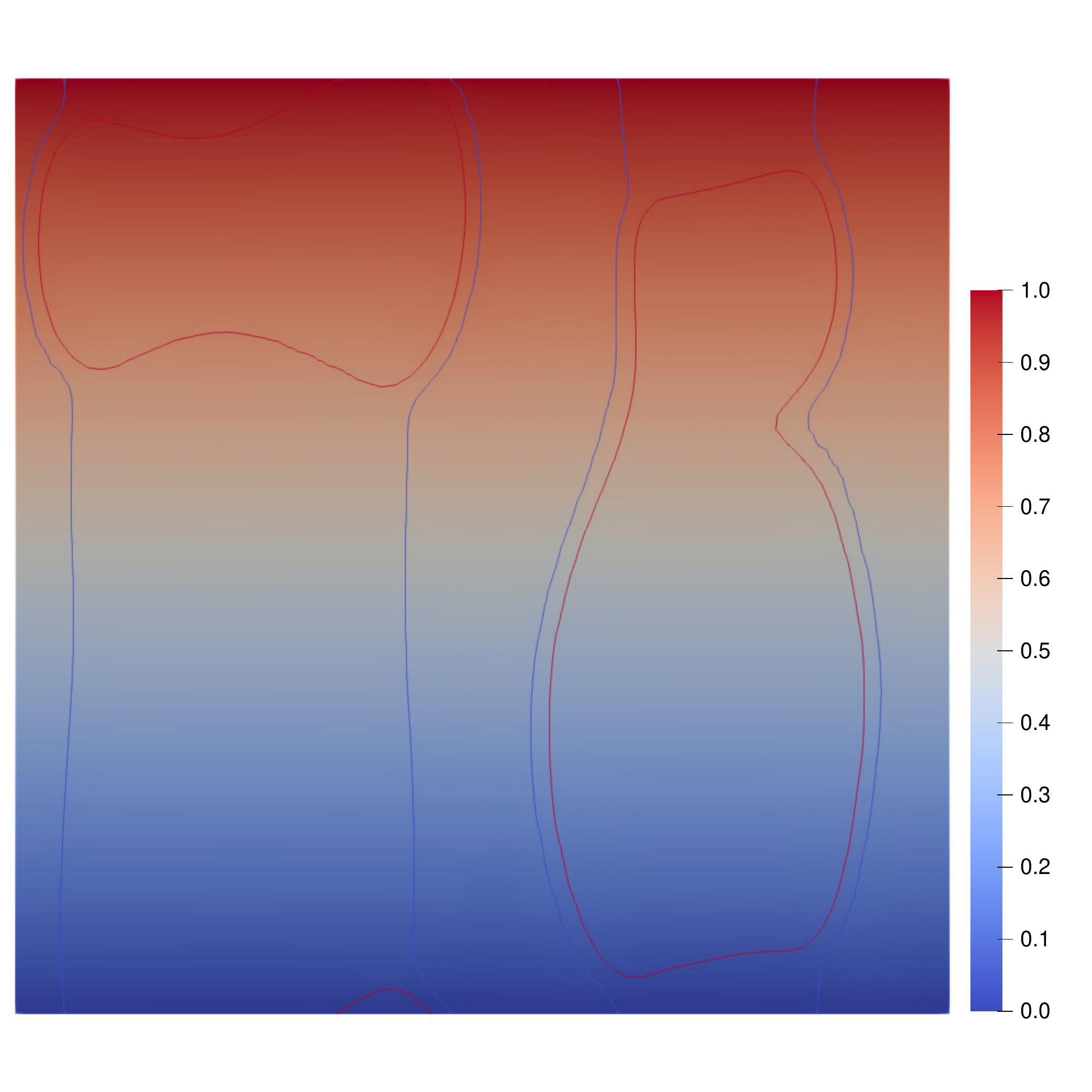}
                    \caption{$t=15$}
                    \label{fig:105}
                \end{subfigure}
                \begin{subfigure}[b]{0.24\linewidth}
                    \includegraphics[width=\linewidth]{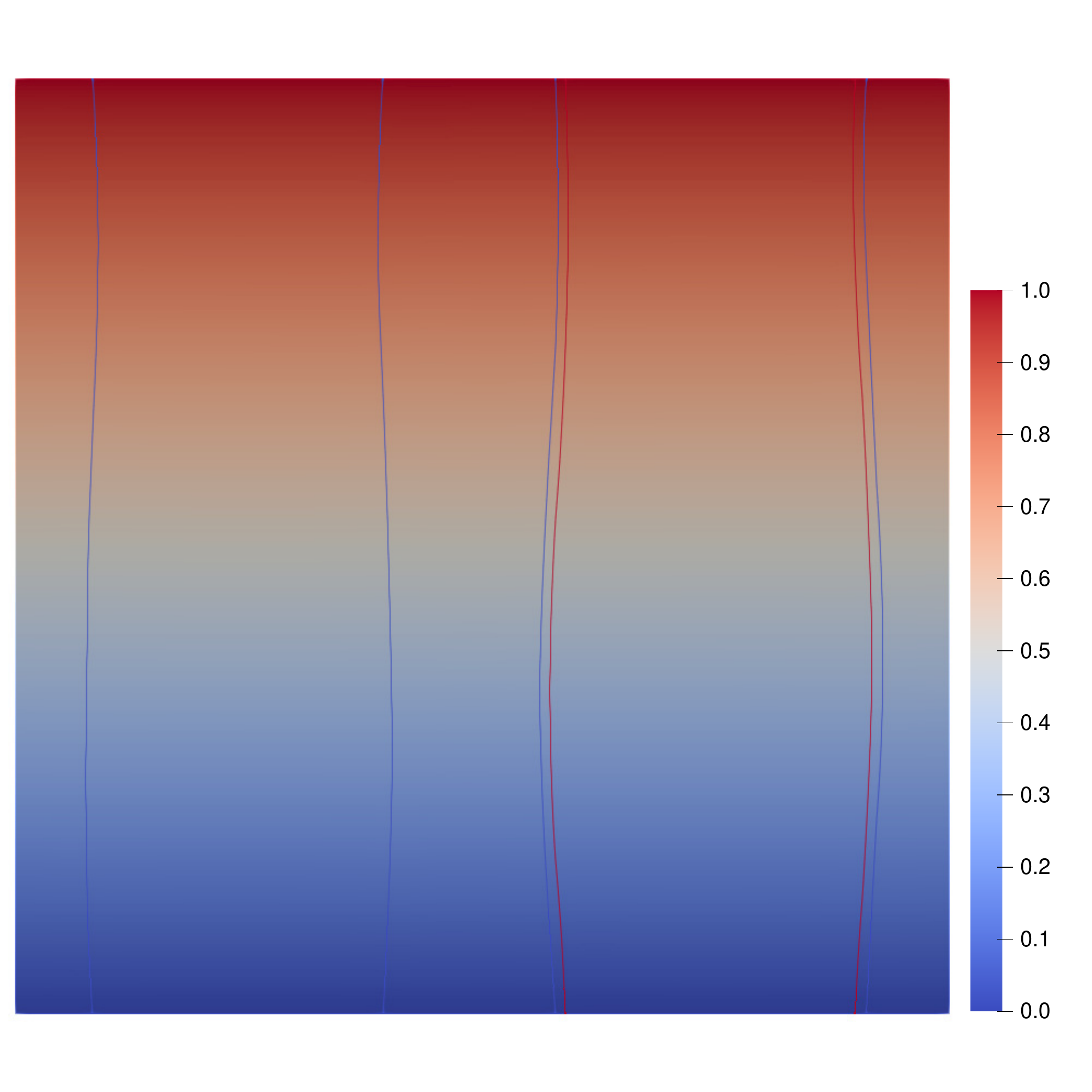}
                    \caption{$t=30$}
                    \label{fig:106}
                \end{subfigure}
                \begin{subfigure}[b]{0.24\linewidth}
                    \includegraphics[width=\linewidth]{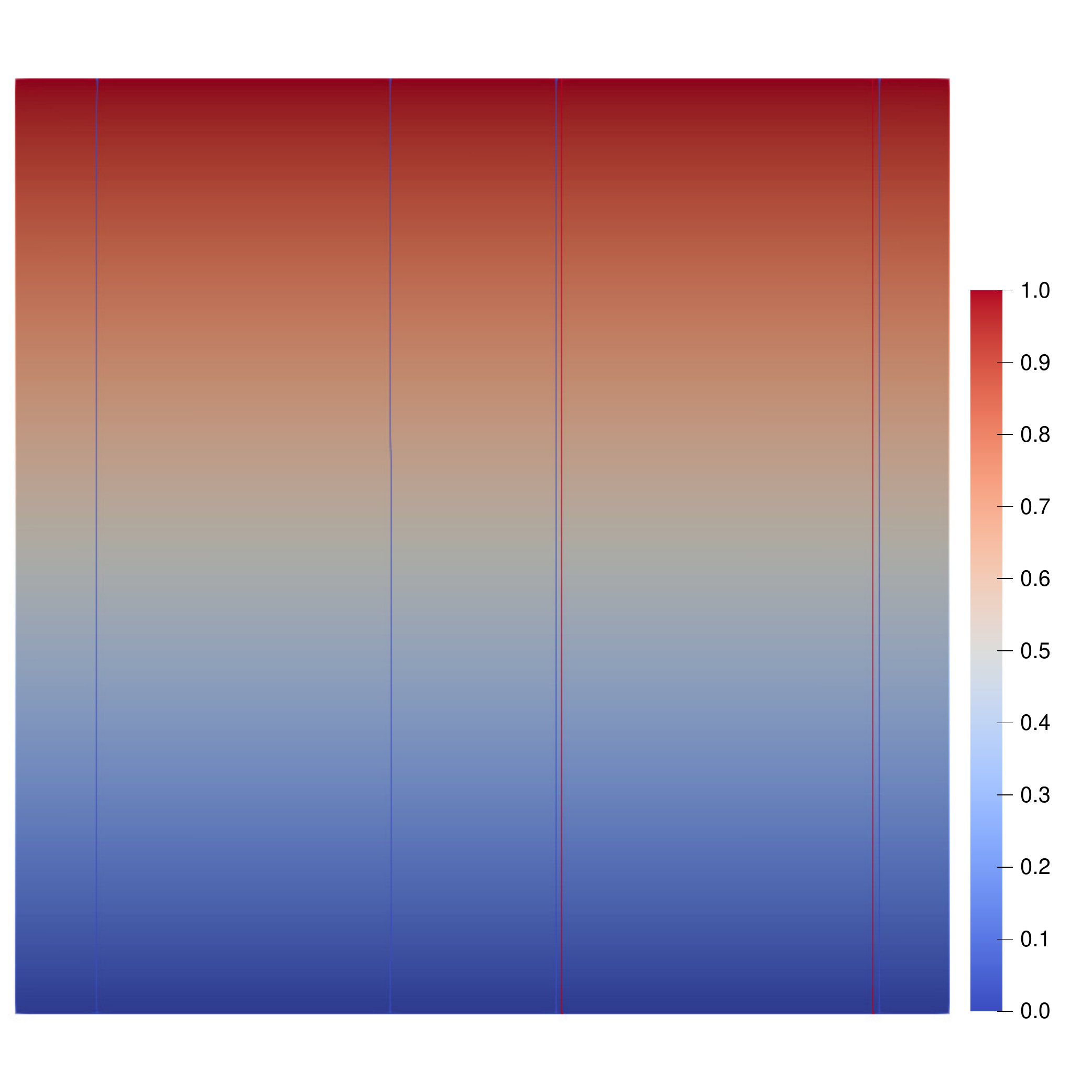}
                    \caption{$t=100$}
                    \label{fig:107}
                \end{subfigure}
                \caption{Phase field (upper), and electric potential (lower) of the ternary spinodal decomposition with  $Ca_E=1$ in 2D.}
                \label{figure4.5.3}
        \end{figure}

\begin{figure}[htbp]
            \centering
                \begin{subfigure}[b]{0.3\linewidth}
                    \includegraphics[width=\linewidth]{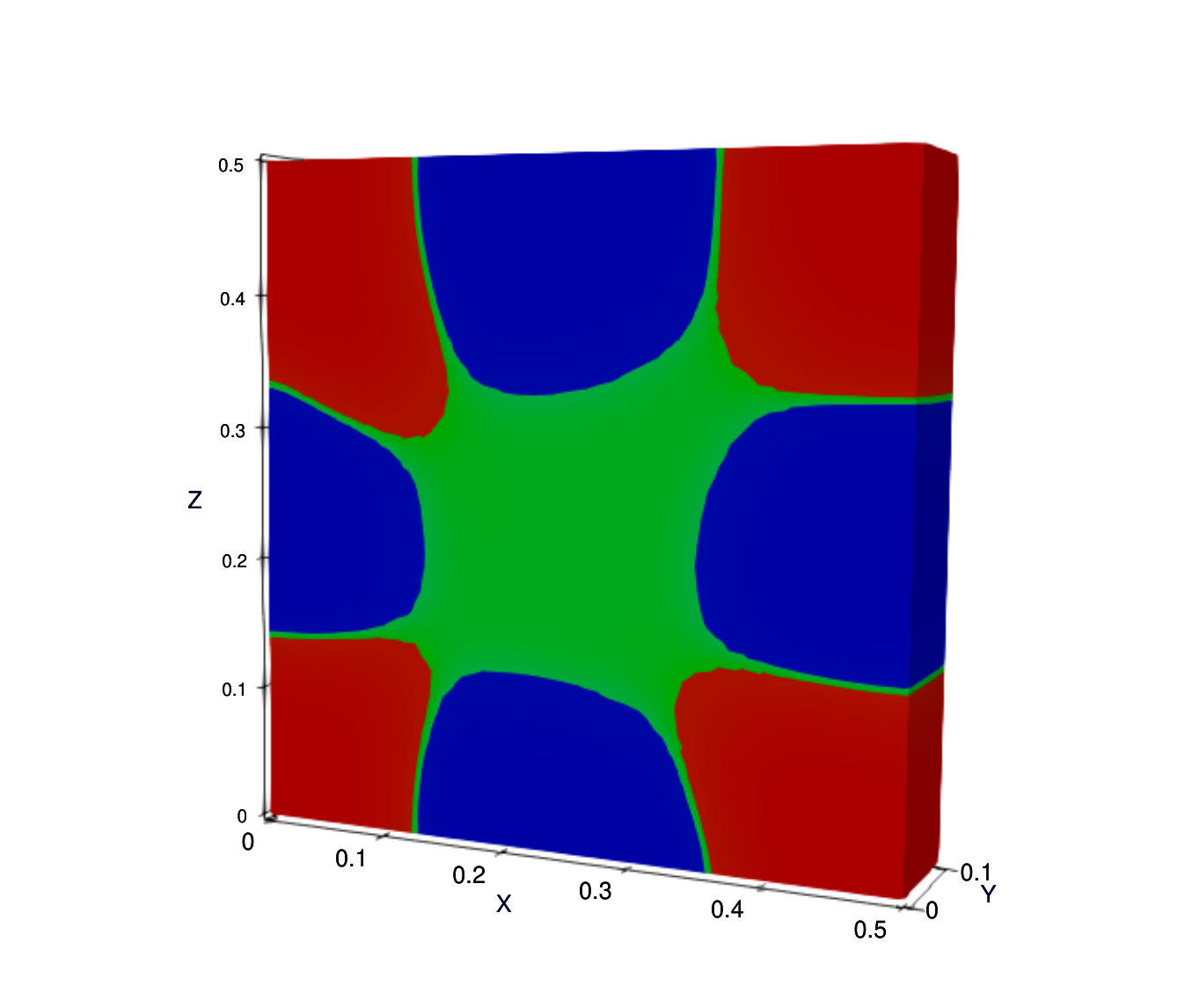}
                    \caption{$t=4$}
                \end{subfigure}
                \begin{subfigure}[b]{0.3\linewidth}
                    \includegraphics[width=\linewidth]{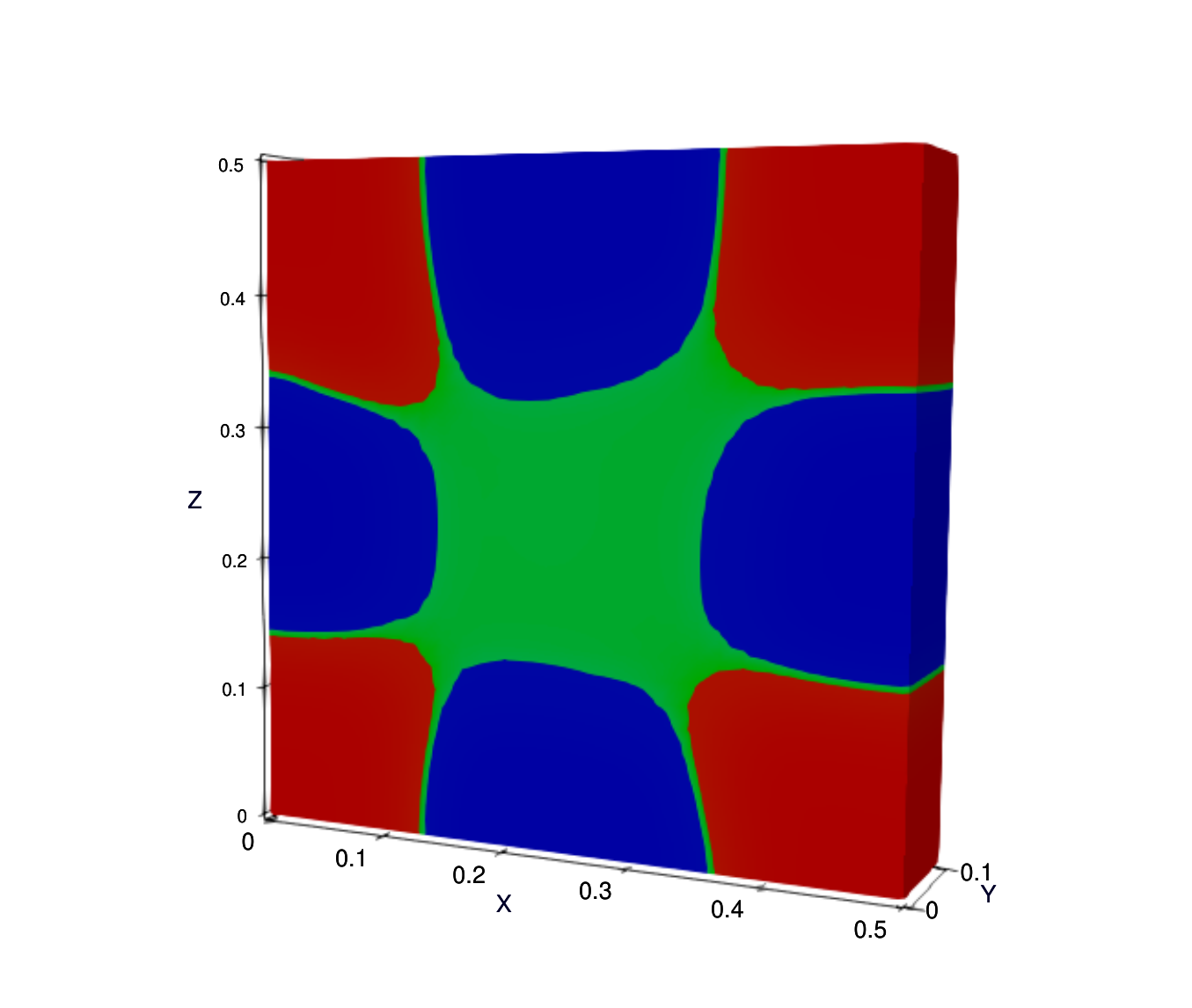}
                    \caption{$t=5$}
                \end{subfigure}
                \begin{subfigure}[b]{0.3\linewidth}
                    \includegraphics[width=\linewidth]{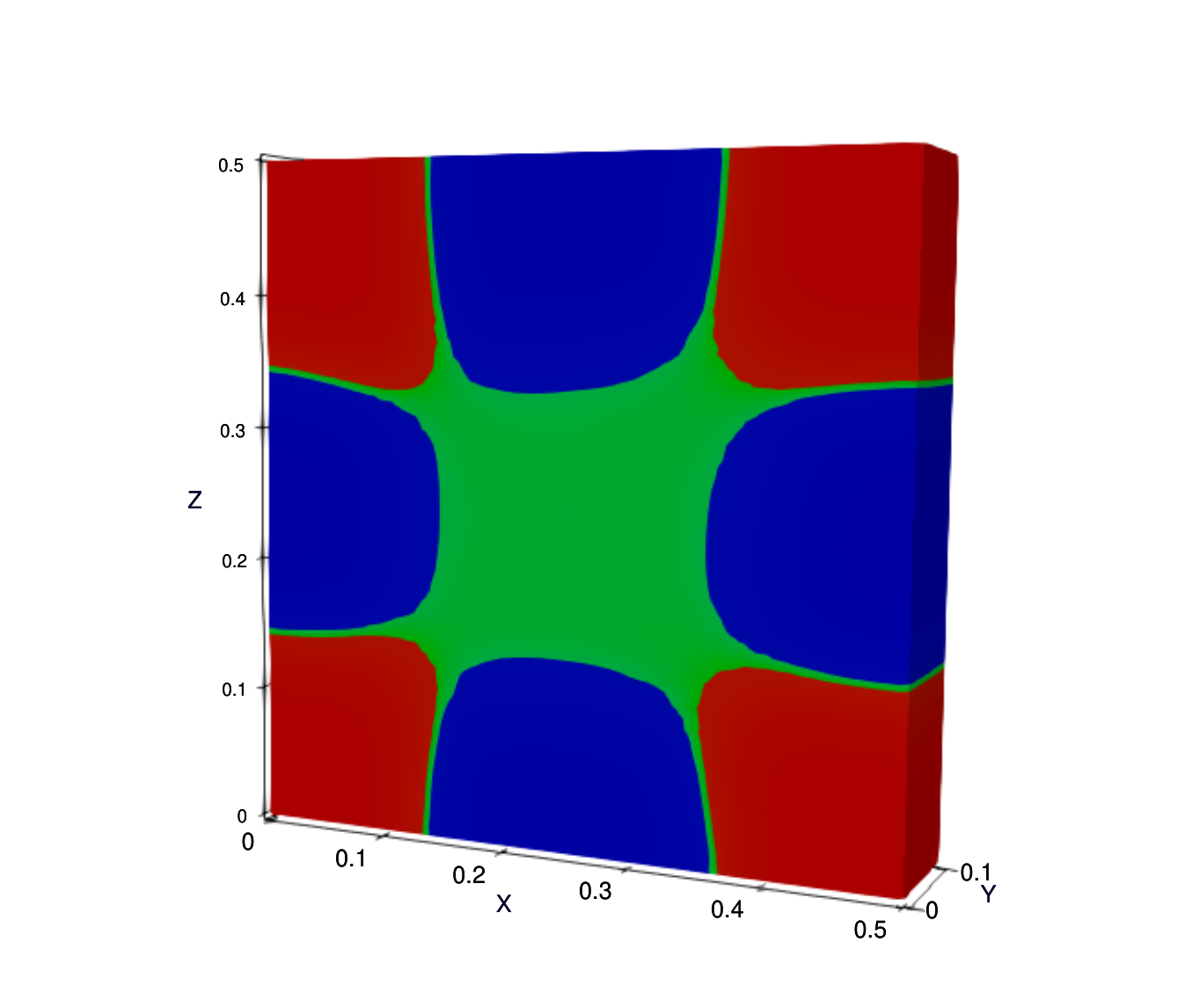}
                    \caption{$t=6$}
                \end{subfigure}

                \begin{subfigure}[b]{0.3\linewidth}
                    \includegraphics[width=\linewidth]{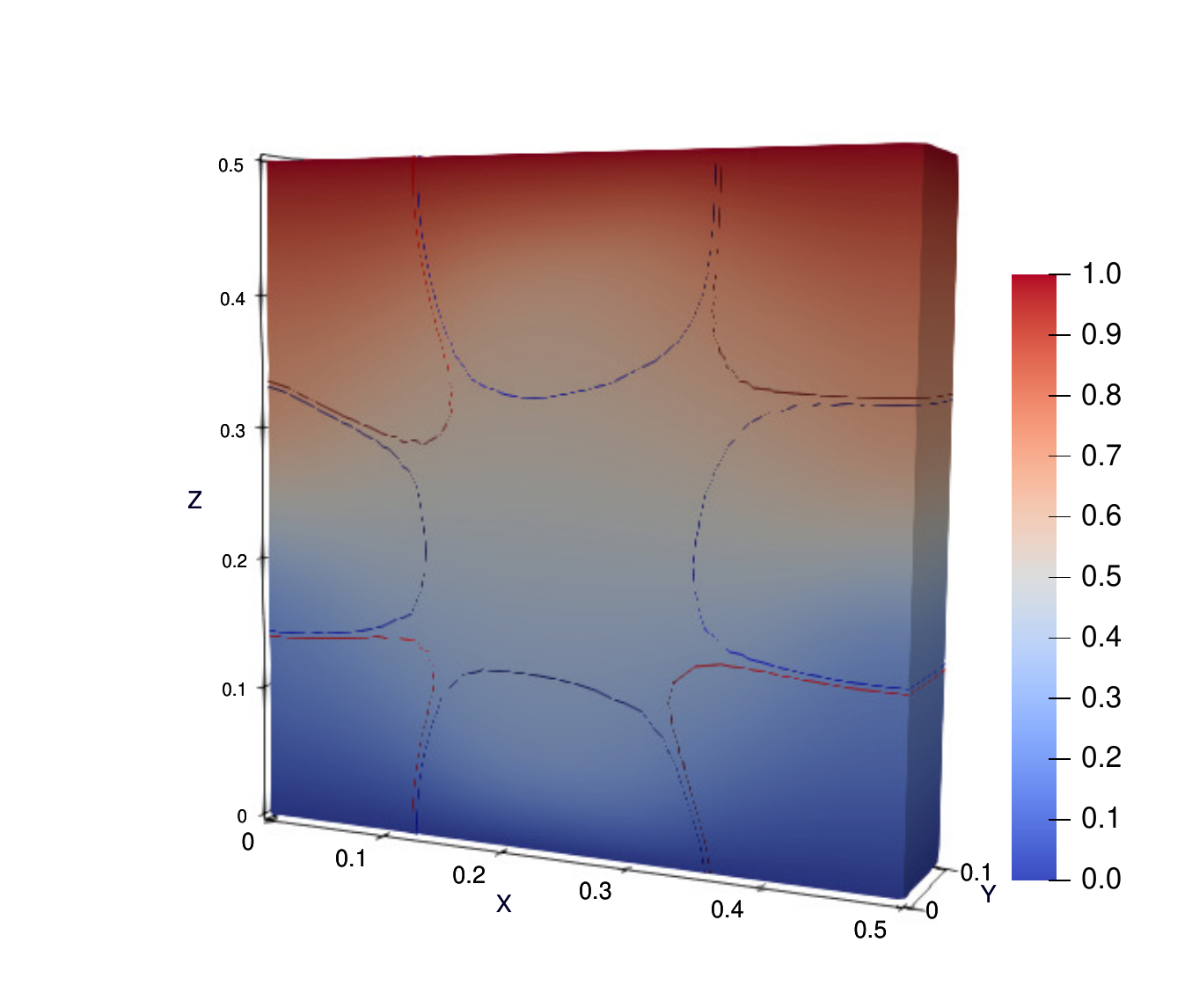}
                    \caption{$t=4$}
                \end{subfigure}
                \begin{subfigure}[b]{0.3\linewidth}
                    \includegraphics[width=\linewidth]{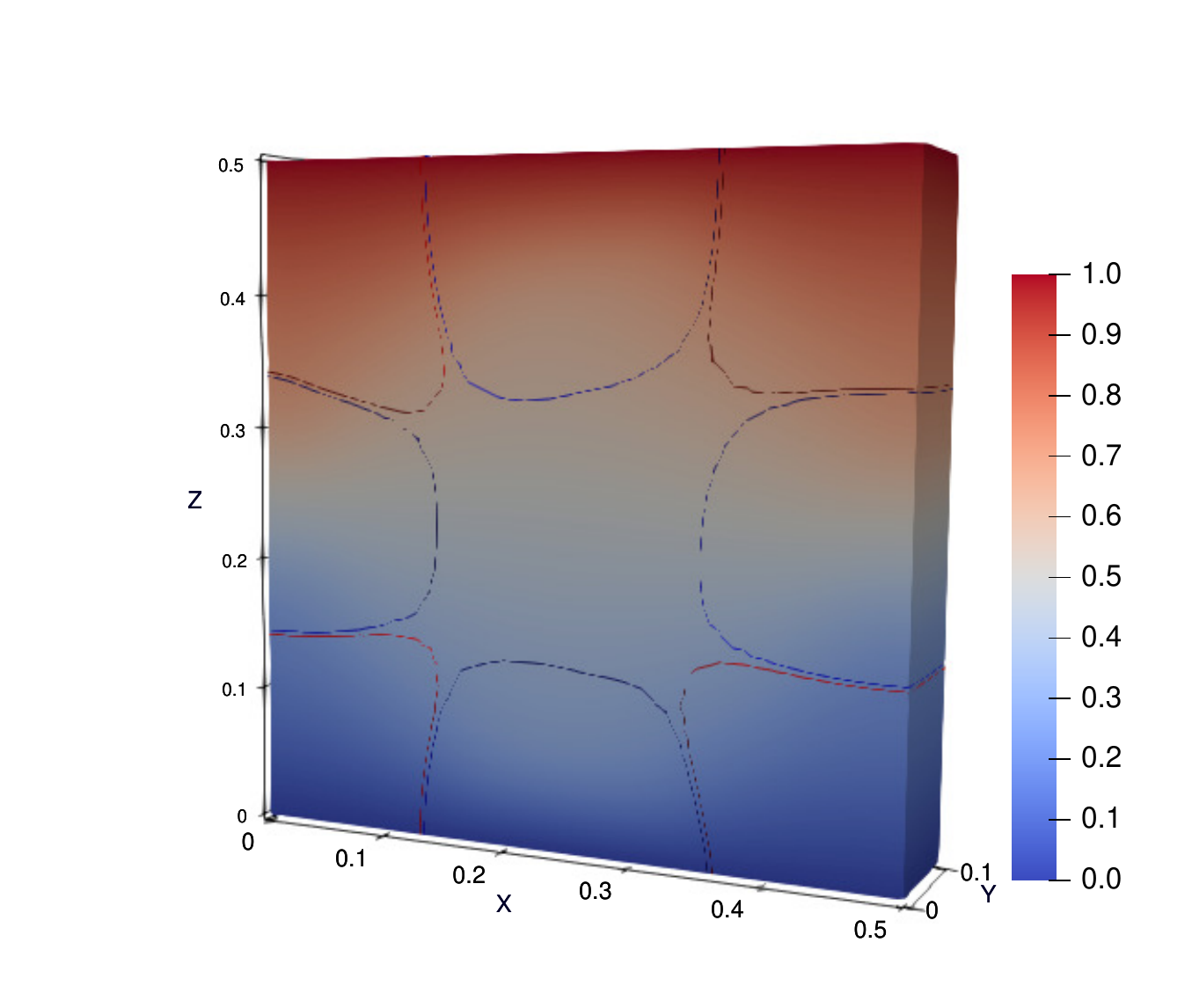}
                    \caption{$t=5$}
                \end{subfigure}
                \begin{subfigure}[b]{0.3\linewidth}
                    \includegraphics[width=\linewidth]{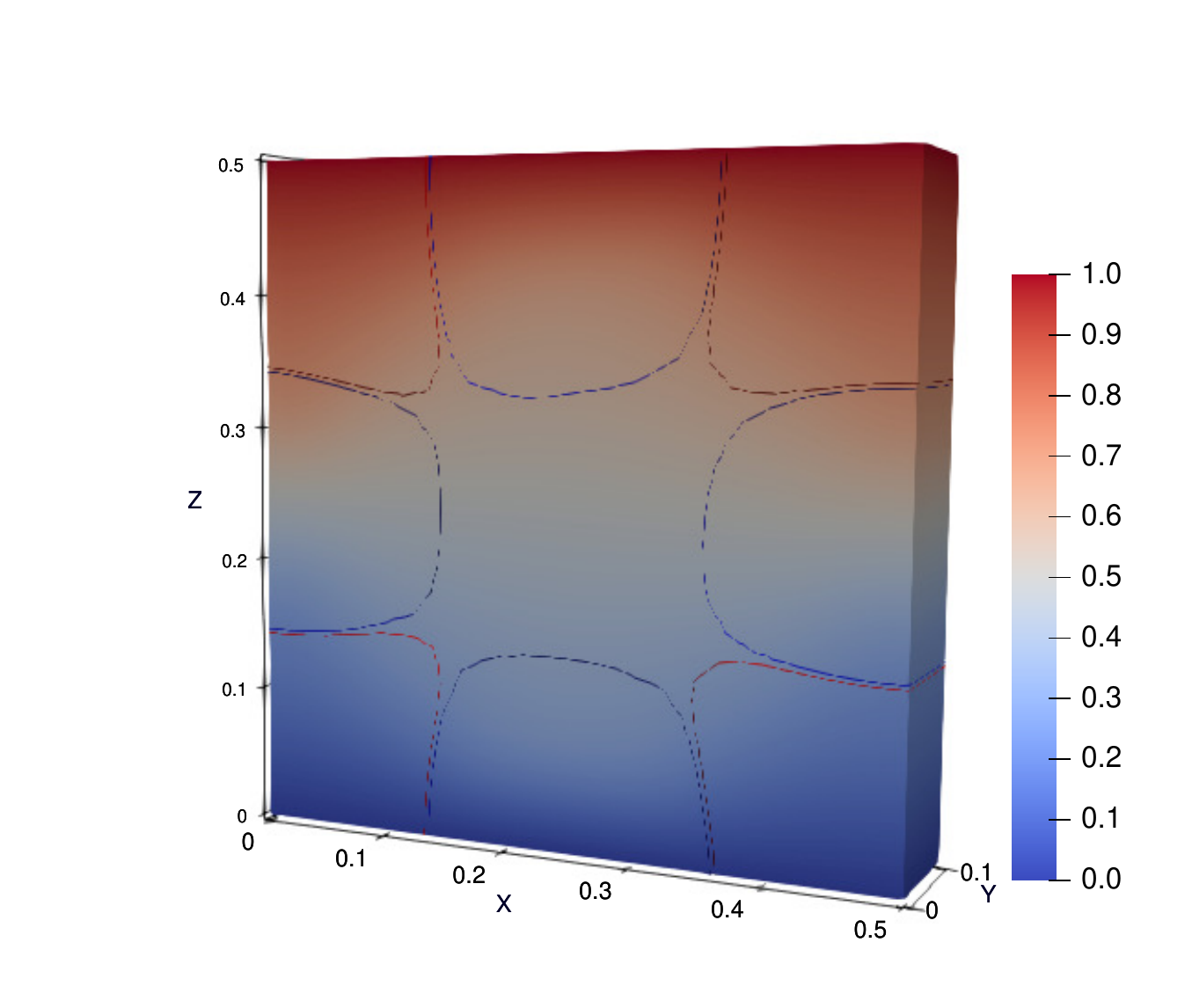}
                    \caption{$t=6$}
                \end{subfigure}
                \caption{Phase field (upper), and electric potential (lower) of the ternary spinodal decomposition with  $Ca_E=0.001$ in 3D.}
                \label{figure4.5.4}
        \end{figure}

\begin{figure}[htbp]
            \centering
                \begin{subfigure}[b]{0.3\linewidth}
                    \includegraphics[width=\linewidth]{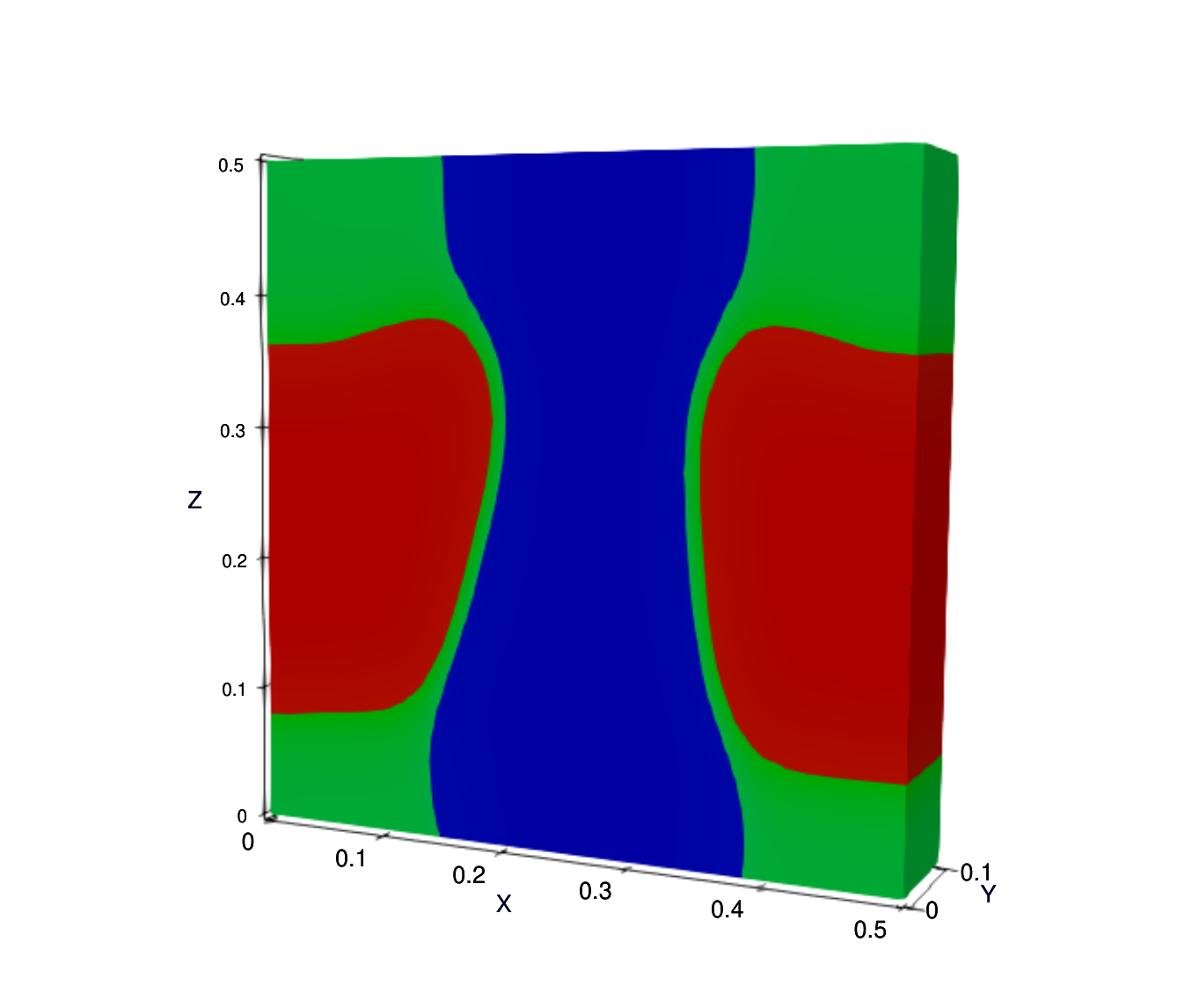}
                    \caption{$t=4$}
                \end{subfigure}
                \begin{subfigure}[b]{0.3\linewidth}
                    \includegraphics[width=\linewidth]{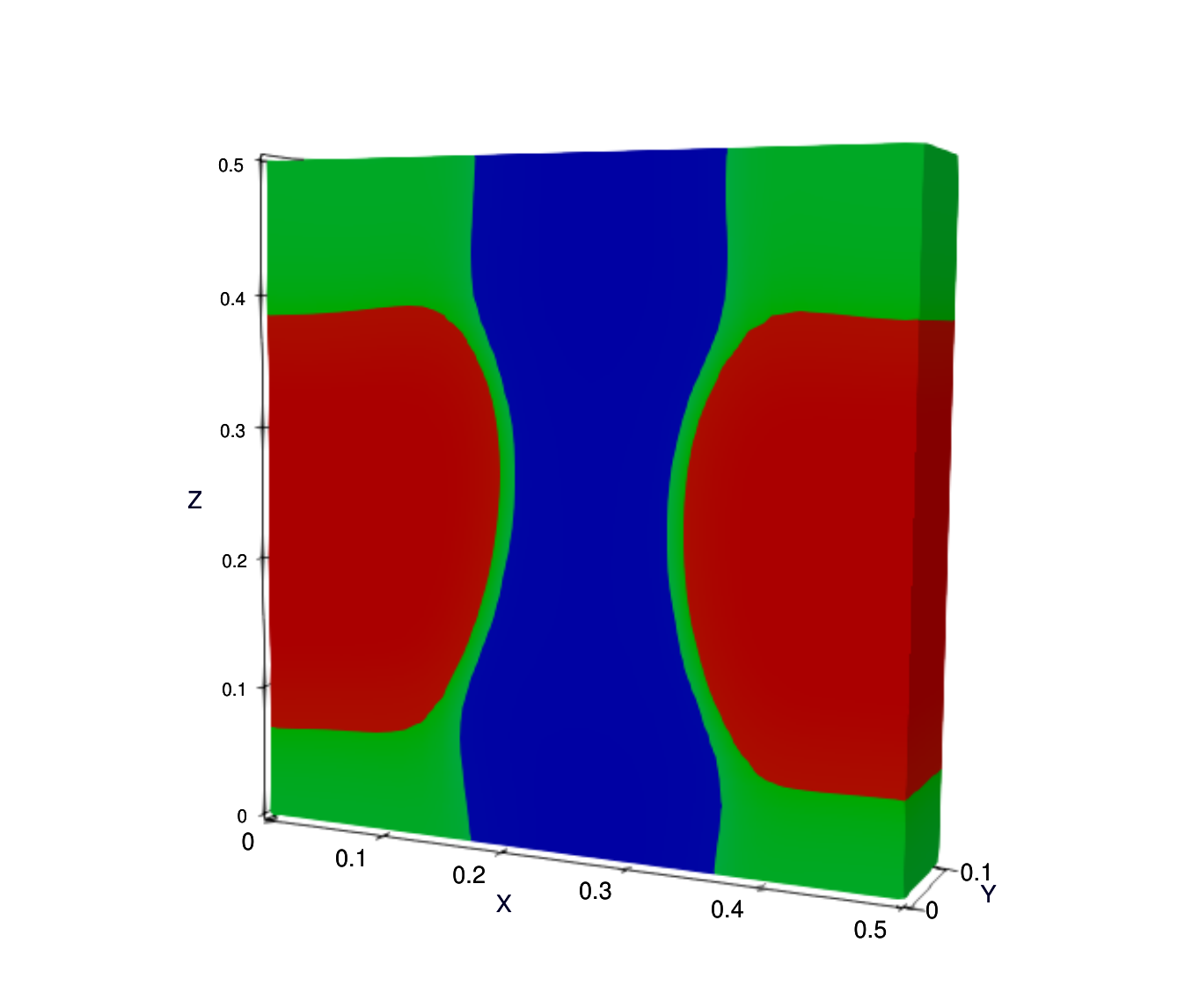}
                    \caption{$t=5$}
                \end{subfigure}
                \begin{subfigure}[b]{0.3\linewidth}
                    \includegraphics[width=\linewidth]{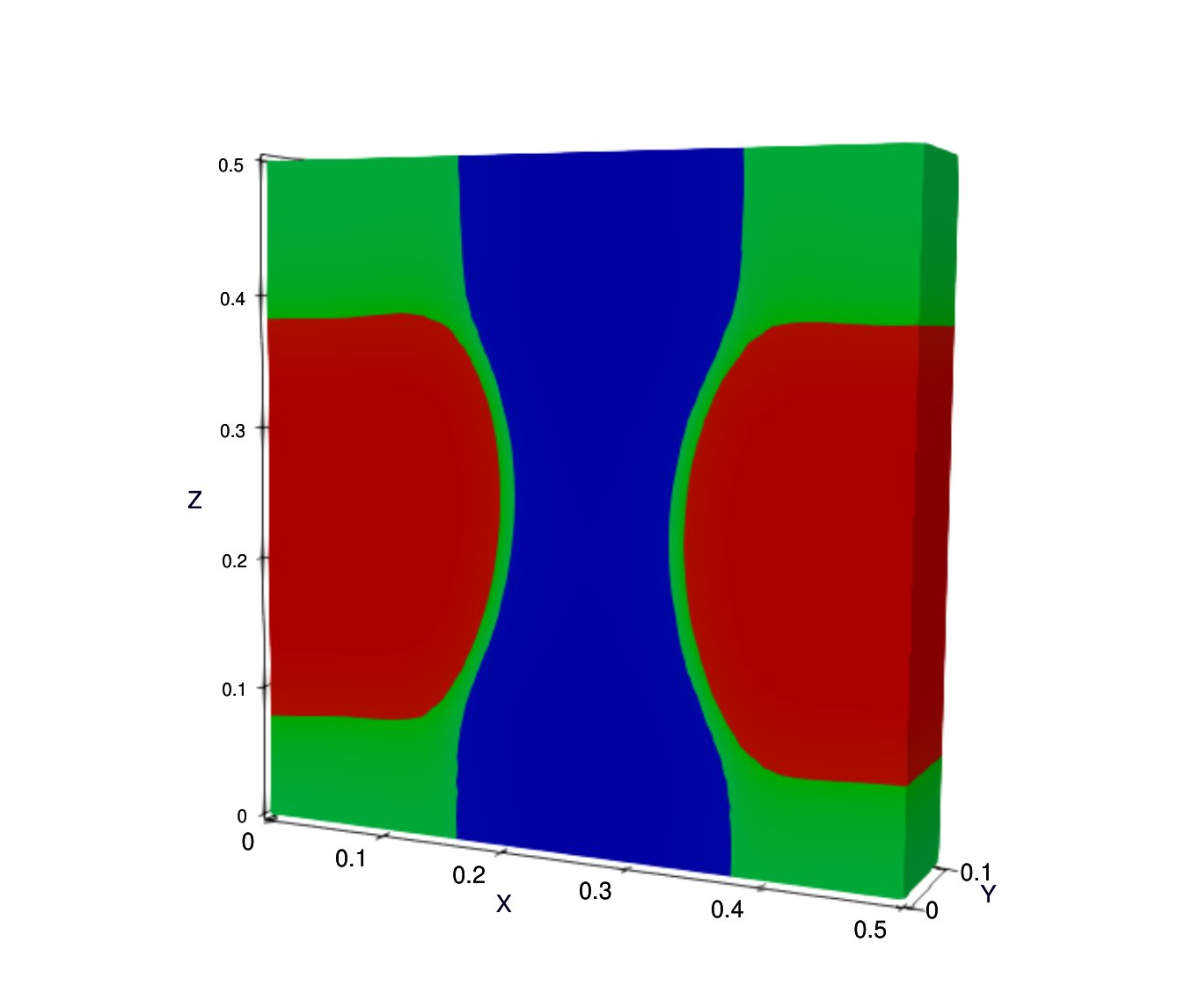}
                    \caption{$t=6$}
                \end{subfigure}

                \begin{subfigure}[b]{0.3\linewidth}
                    \includegraphics[width=\linewidth]{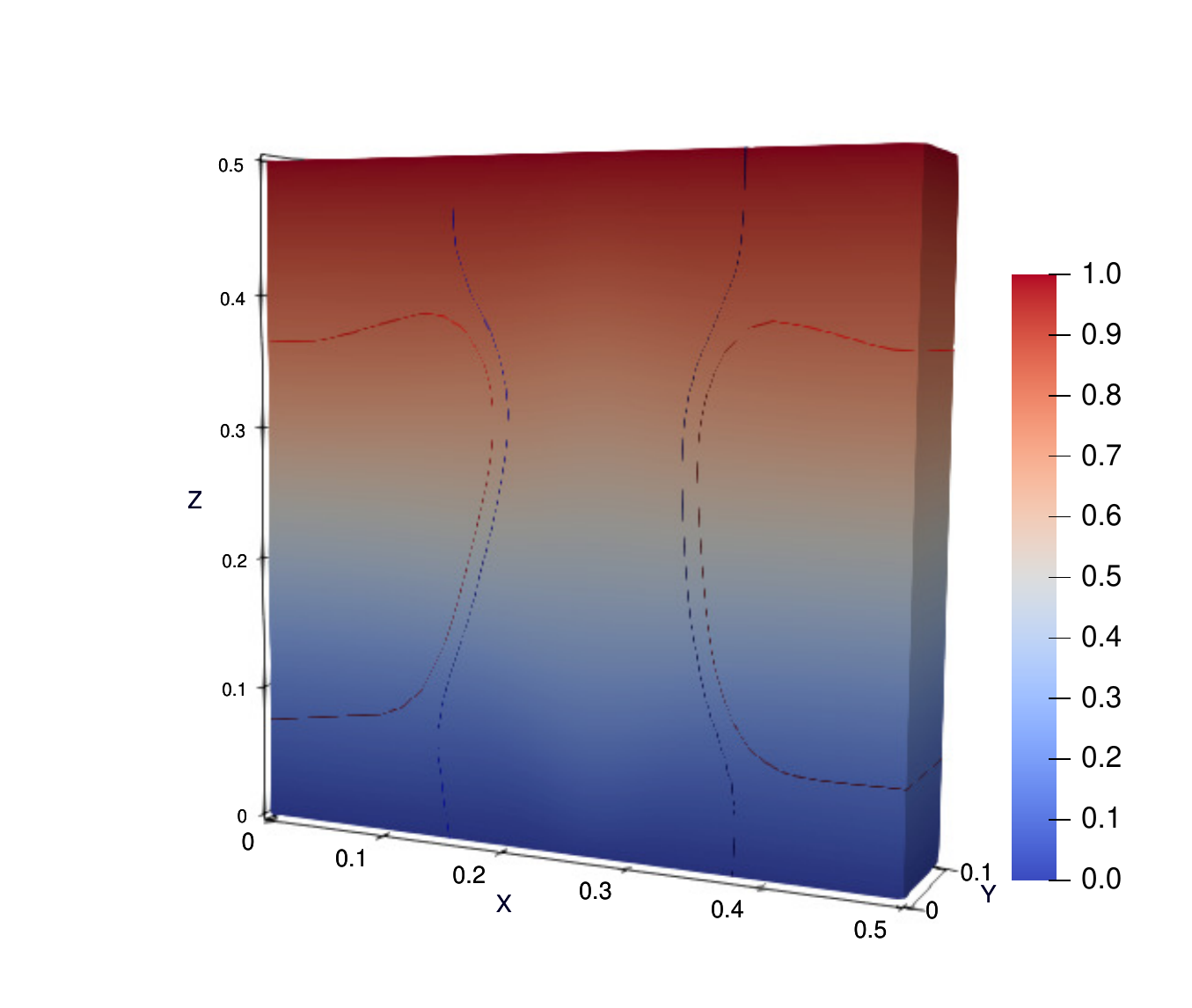}
                    \caption{$t=4$}
                \end{subfigure}
                \begin{subfigure}[b]{0.3\linewidth}
                    \includegraphics[width=\linewidth]{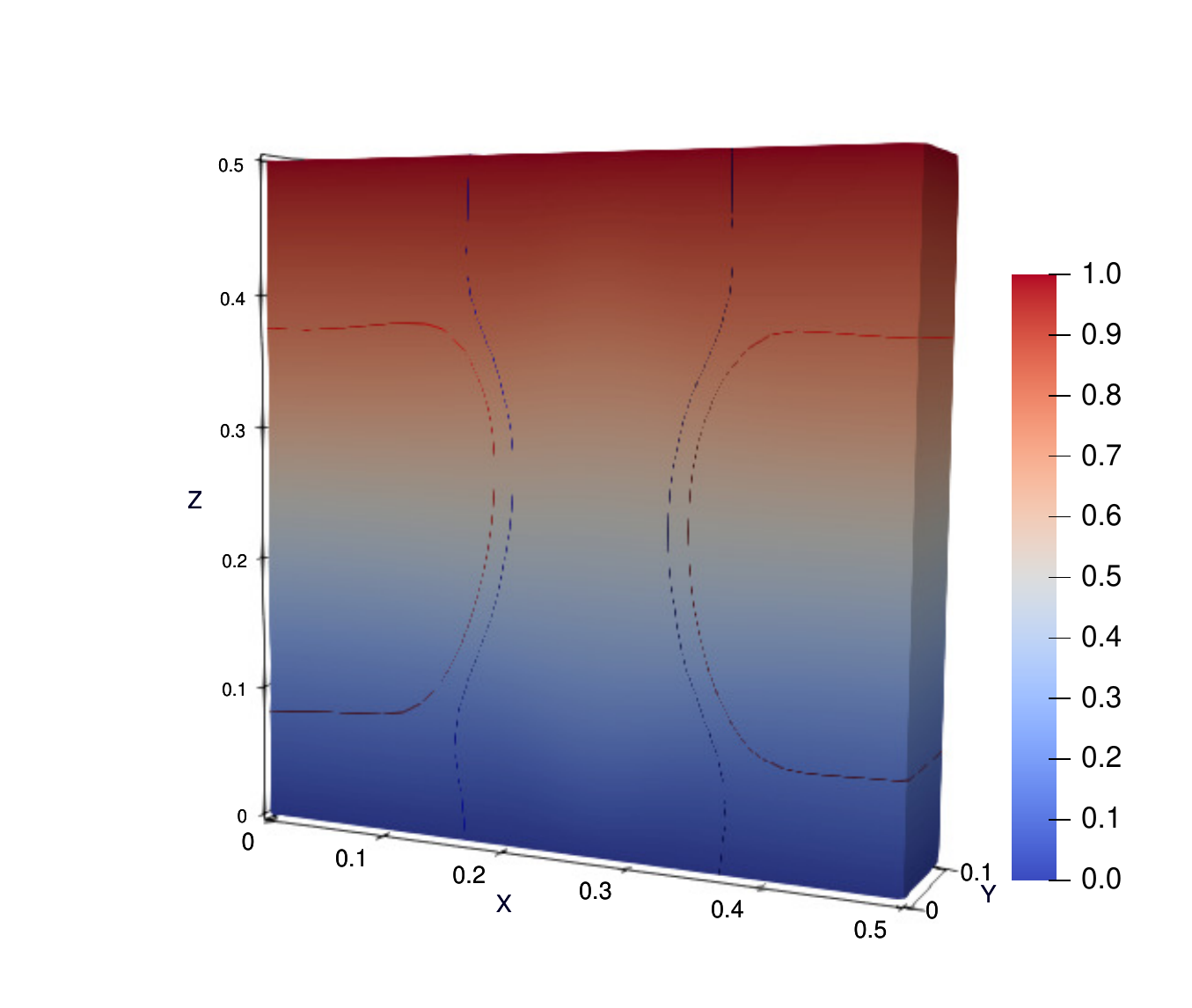}
                    \caption{$t=5$}
                \end{subfigure}
                \begin{subfigure}[b]{0.3\linewidth}
                    \includegraphics[width=\linewidth]{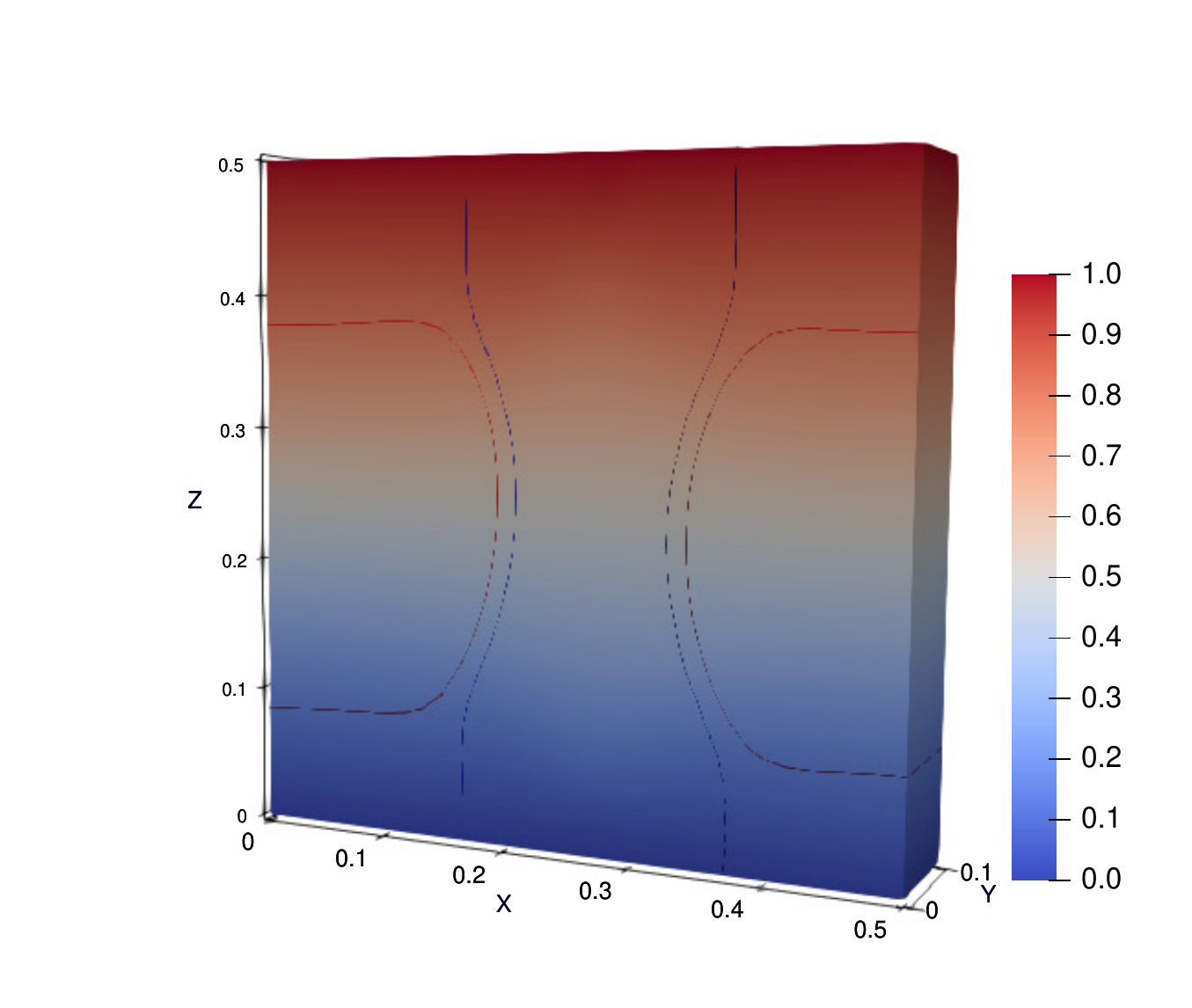}
                    \caption{$t=6$}
                \end{subfigure}
                \caption{Phase field (upper), and electric potential (lower) of the ternary spinodal decomposition with  $Ca_E=0.01$ in 3D.}
                \label{figure4.5.5}
        \end{figure}

\begin{figure}[htbp]
            \centering
                \begin{subfigure}[b]{0.3\linewidth}
                    \includegraphics[width=\linewidth]{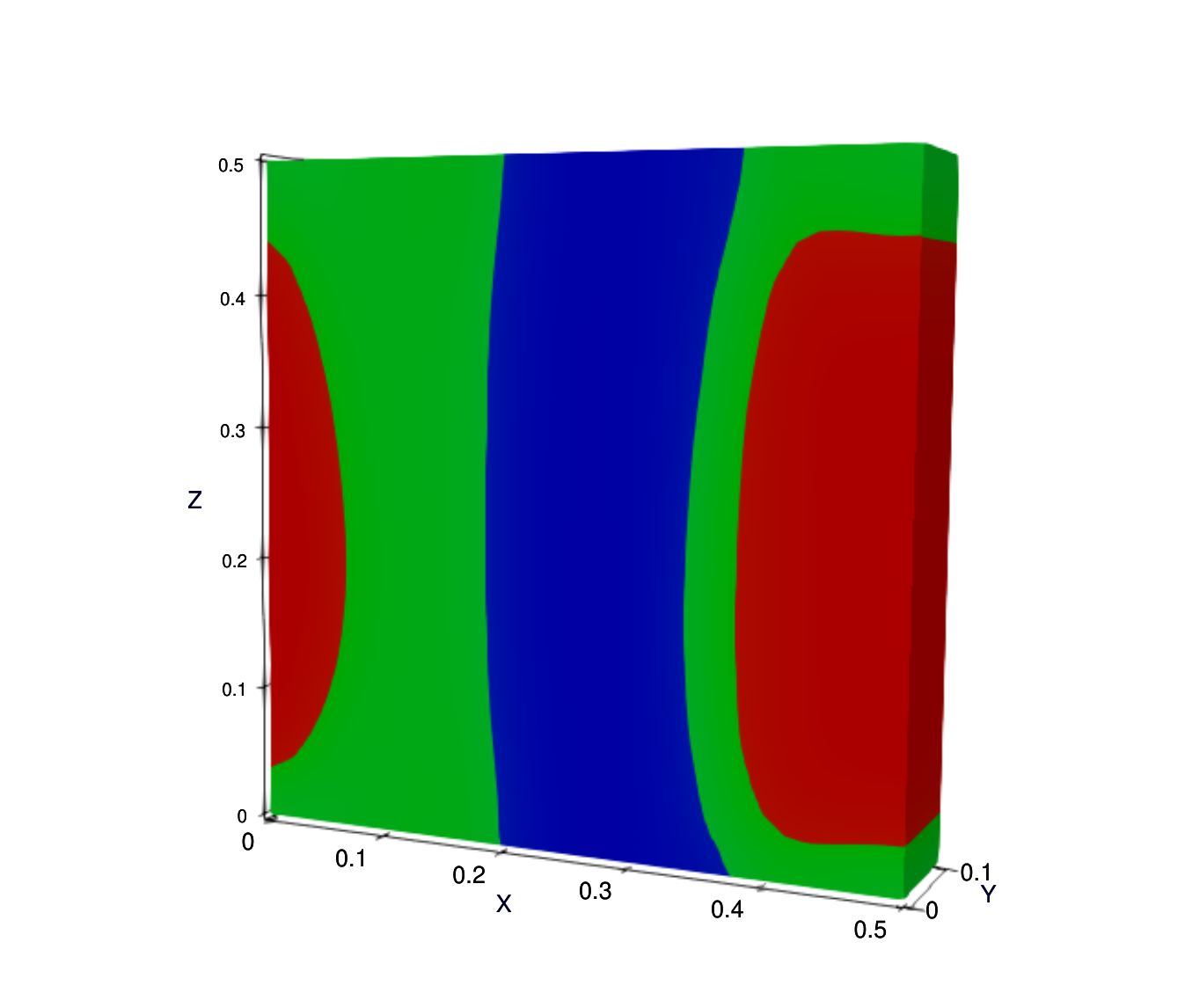}
                    \caption{$t=4$}
                \end{subfigure}
                \begin{subfigure}[b]{0.3\linewidth}
                    \includegraphics[width=\linewidth]{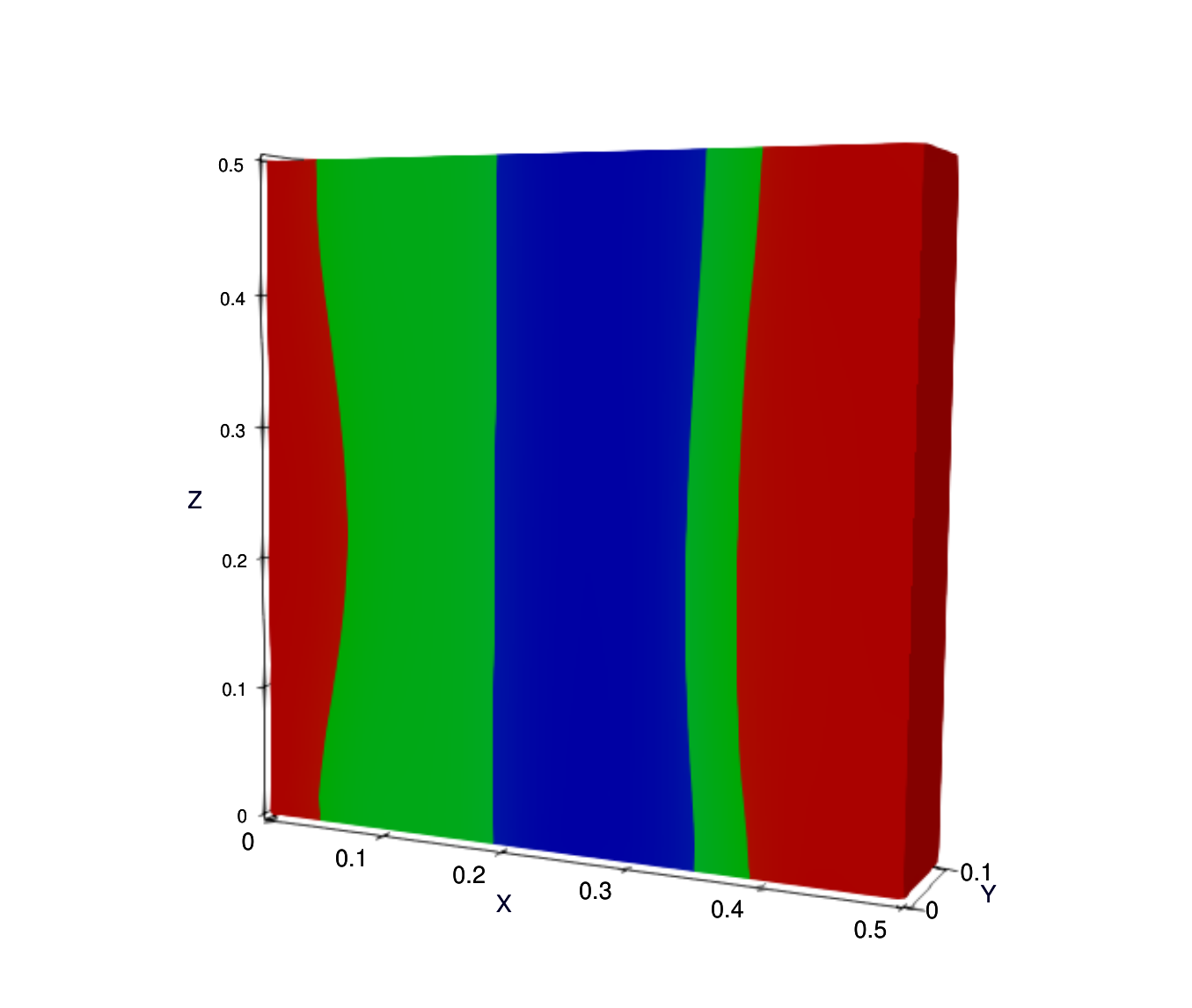}
                    \caption{$t=5$}
                \end{subfigure}
                \begin{subfigure}[b]{0.3\linewidth}
                    \includegraphics[width=\linewidth]{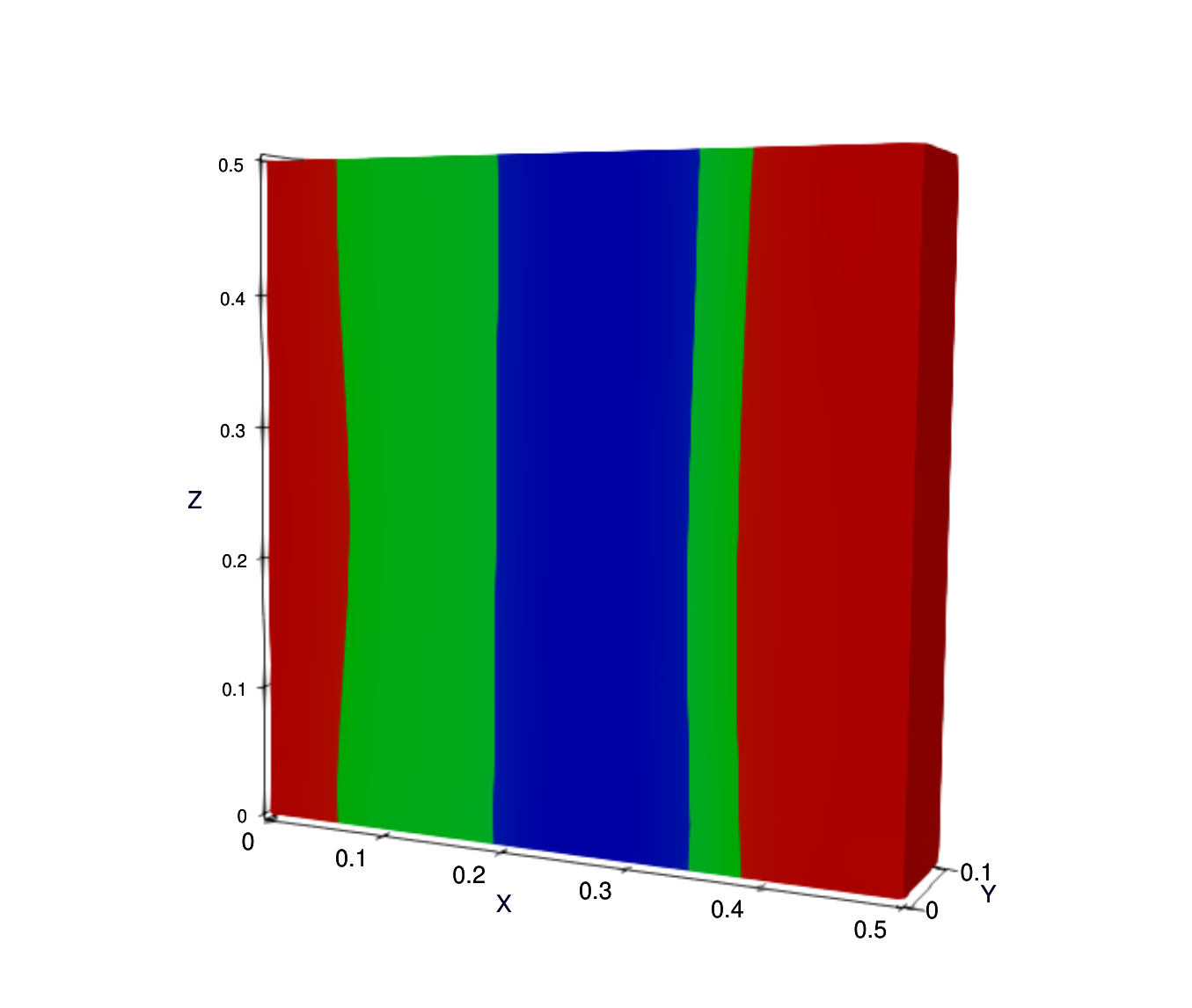}
                    \caption{$t=6$}
                \end{subfigure}

                \begin{subfigure}[b]{0.3\linewidth}
                    \includegraphics[width=\linewidth]{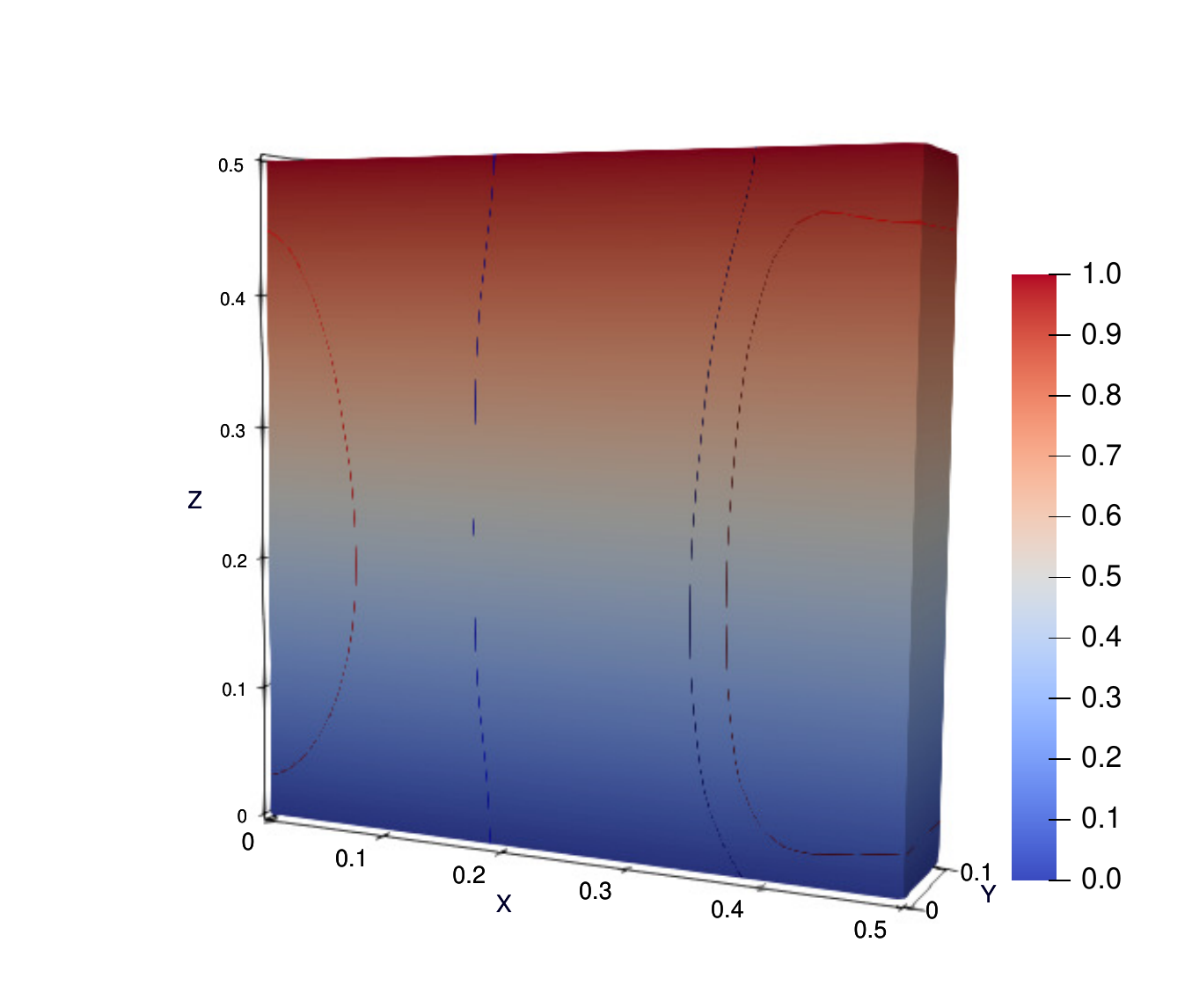}
                    \caption{$t=4$}
                \end{subfigure}
                \begin{subfigure}[b]{0.3\linewidth}
                    \includegraphics[width=\linewidth]{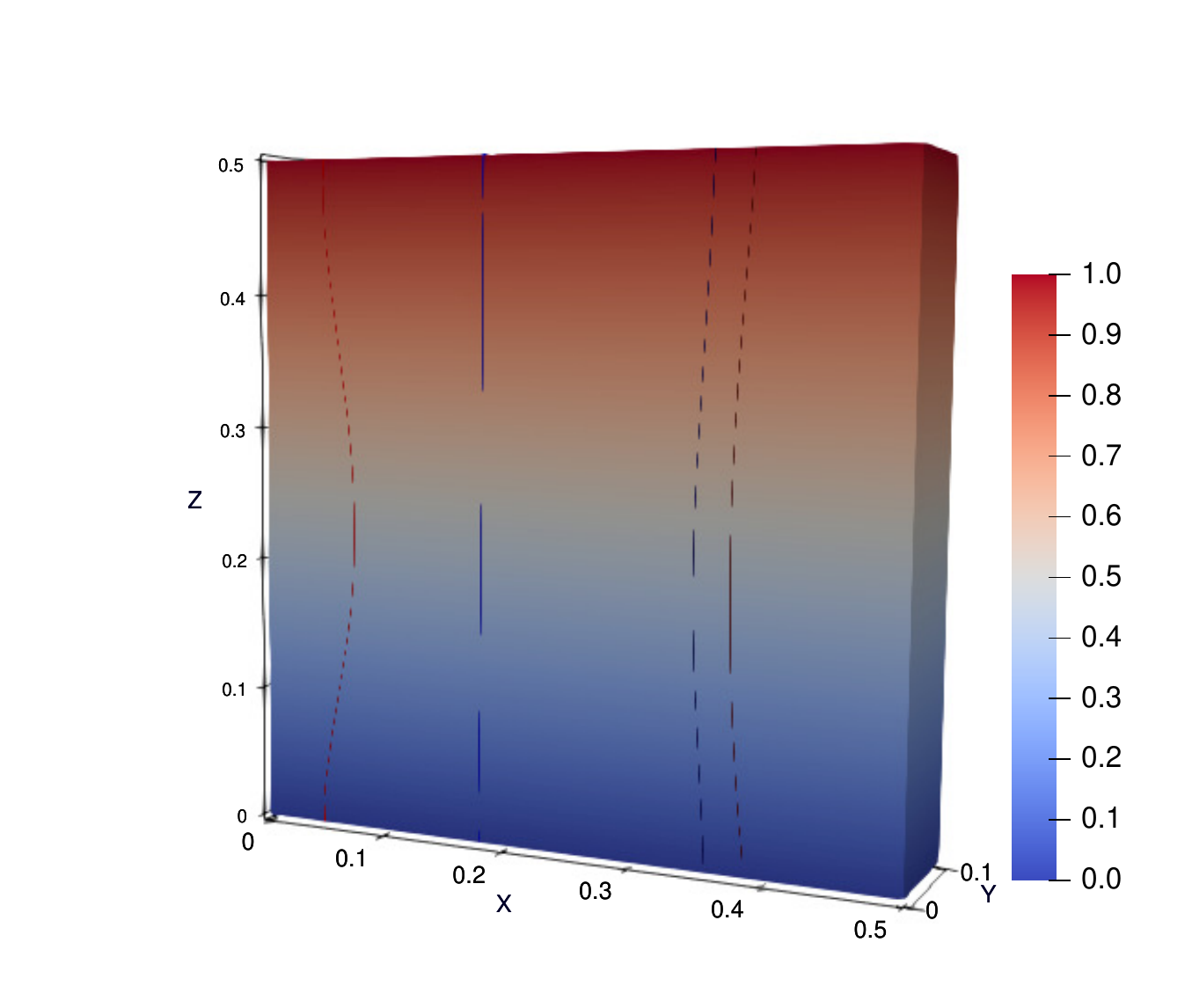}
                    \caption{$t=5$}
                \end{subfigure}
                \begin{subfigure}[b]{0.3\linewidth}
                    \includegraphics[width=\linewidth]{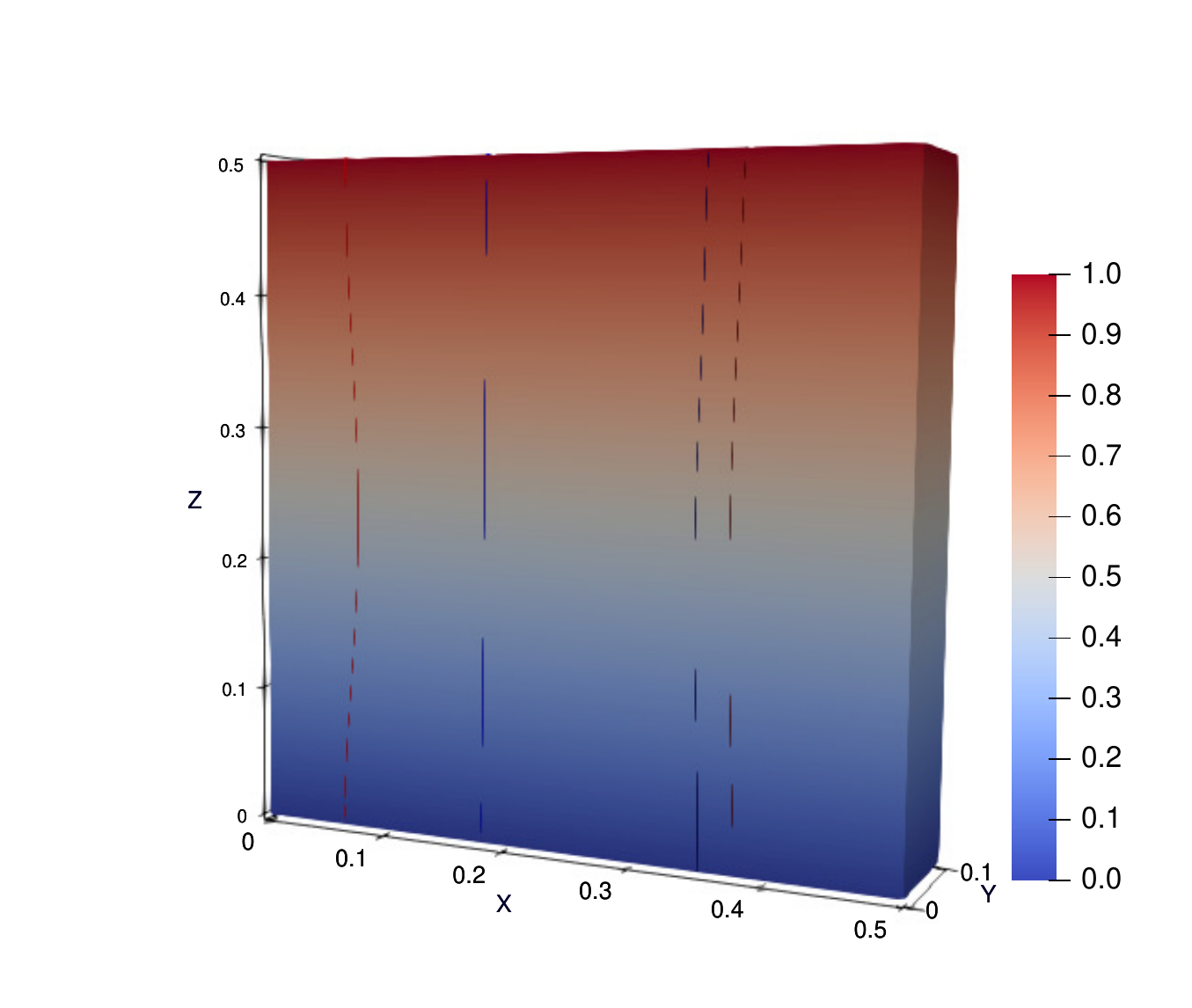}
                    \caption{$t=6$}
                \end{subfigure}
                \caption{Phase field (upper), and electric potential (lower) of the ternary spinodal decomposition with  $Ca_E=1$ in 3D.}
                \label{figure4.5.6}
        \end{figure}

        Set  $\psi_T=1$   and $\psi_B=0$.
        The model parameters are set as follows:
        $\mathcal{M}_0 = 0.01,\, (\kappa_1,\kappa_2,\kappa_3) = 0.01(1,1,1),\, \epsilon=0.02,\, S = 4$,
        the permittivity and conductivity are set to (0.5, 0.25, 0.01) and (0.05, 0.03, 0.01), respectively.
        We first investigate the influence of the electric field on the ternary spinodal decomposition on the 2D domain $\Omega = [0, 2]^2$ with periodic boundary conditions applied on all other boundaries.
{Figs.~\ref{figure4.5.1}--\ref{figure4.5.3} show the evolving ternary morphology at different electrocapillary numbers (green, red, and blue denote $c_1$, $c_2$, and $c_3$, respectively). At the displayed times, the morphology varies with $Ca_E$, suggesting that electrical coupling affects the phase-separation dynamics for the tested parameter sets.} Furthermore, we also consider ternary spinodal decomposition on the three-dimensional domain $\Omega=[0,0.5]\times[0,0.1]\times[0,0.5]$ (see Figs.~\ref{figure4.5.4}--\ref{figure4.5.6}). We can see that similar results to those in 2D are achieved.

    \section{Conclusions}
        \label{section5}

We have developed a first-order, linear, block-decoupled time discretization for the multi-component EHTD model of Zhang, Wang, and Nestler~\cite{zhang2024multi}. At the time-discrete level, we prove component mass conservation and preservation of the pointwise hyperplane-link constraint without a time-step restriction, and a modified energy dissipation law under the additional hypotheses of Theorem~\ref{theorem3.3}. Two- and three-dimensional finite-element experiments illustrate the method for the tested configurations. Fully discrete stability and convergence, extensions to variable permittivity and nonhomogeneous electrical boundary data, higher-order time discretizations, and positivity preservation remain topics for future work.

\end{document}